\documentclass[preprint,pdftex,english,11pt]{imsart}
\usepackage{amsthm,amsmath,amssymb,amsfonts,epic,multirow,ulem}

\usepackage{thmtools}

\usepackage{tgbonum}

\usepackage[numbers]{natbib}
\RequirePackage{natbib}

\usepackage{wrapfig}
\usepackage[english]{babel}
 \usepackage[T1]{fontenc} 

 \usepackage{makeidx}
 \usepackage{fancyhdr}
\usepackage{epsf}
\usepackage[dvips]{epsfig}  
\usepackage{subfig}
 \usepackage{graphicx}
\usepackage[nice]{nicefrac}
\usepackage{dsfont}
\usepackage{calrsfs} 

\usepackage{pifont}
\usepackage{bm}

\usepackage{wasysym}
\usepackage{stmaryrd}
\usepackage{aeguill}
\usepackage{mathrsfs}
\usepackage{enumerate}
\usepackage[shortlabels]{enumitem}
\usepackage{enumitem}
\usepackage[dvipsnames,table,xcdraw]{xcolor}
\usepackage{cancel}
\usepackage{ulem}
\usepackage{caption}
\usepackage{tikz}

\usepackage{hyperref}
\definecolor{linkcolour}{rgb}{0,0.2,0.6}
\hypersetup{colorlinks,breaklinks,urlcolor=linkcolour, linkcolor=linkcolour, citecolor=linkcolour}

\usepackage{geometry}

\usepackage{cancel}

\startlocaldefs

\newtheoremstyle{mytheoremstyle} 
        {\topsep}                    
        {\topsep}                    
        {\itshape\fontfamily{ppl}\selectfont}                   
        {}                           
        {\fontfamily{ppl}\selectfont\bfseries\color{black}}                   
        {.}                          
        {.5em}                       
        {}  
\theoremstyle{mytheoremstyle}

\newtheorem{theo}{Theorem}[section]

\newtheorem{prop}[theo]{Proposition}
\newtheorem{coro}[theo]{Corollary}

\newtheorem{lemm}[theo]{Lemma}

\makeatletter
\renewenvironment{proof}[1][\proofname]{\par
  \pushQED{\qed}%
  \fontfamily{ppl} \topsep6\p@\@plus6\p@\relax
  \trivlist
  \item[\hskip\labelsep\itshape\bfseries#1\@addpunct{.}]\ignorespaces}{%
  \popQED\endtrivlist\@endpefalse
}

\def\R{\mathbb{R}}
\def \N{\mathbb{N}}

\def \P{\mathbb{P}} 

\def \E{\mathbb{E}} 

\newcommand{ \un }{\mathds{1}}

\def\T{\mathbb{T}}

\newenvironment{merci}{\textbf{Acknowledgments.}}{ }
\endlocaldefs

\newtheorem{remark}{Remark}

\newcommand{\Q}{\mathbb{Q}} 

\renewcommand{\T}{\mathbb{T}}

\renewcommand{\P}{\mathbb{P}}

\newtheorem{postita}{Post-it}

\renewcommand{\P}{\mathbb{P}}

\def\T{\mathbb{T}}

\makeatletter
\newcommand*\bigcdot{\mathpalette\bigcdot@{.5}}
\newcommand*\bigcdot@[2]{\mathbin{\vcenter{\hbox{\scalebox{#2}{$\m@th#1\bullet$}}}}}
\makeatother

\DeclareMathAlphabet\mathbfcal{OMS}{cmsy}{b}{n}

\newcommand{\kstar}{k^{\star}}
\newcommand{\underu}{\underline{u}}
\newcommand{\underk}{\underline{k}}
\newcommand{\Spines}{\underline{\bm{\xi}}}
\newcommand{\lstar}{l^{\star}}
\newcommand{\underl}{\underline{l}}

\begin{document}

{\fontfamily{ppl}\selectfont

\begin{frontmatter}


\title{Individuals sampled at constant rate along branches of Galton-Watson trees}

\vspace{0.7cm}

\textbf{Simon C. Harris}, \textbf{Alexis Kagan} and \textbf{Juan Carlos Pardo}

\vspace{0.5cm}



\runtitle{}

\begin{abstract}
We consider a continuous-time Galton-Watson tree and a sampling scheme in which individuals are sampled along lineages at rate $\psi \geq 0$ over a time interval $(0,T)$, each sampled individual being removed from the system immediately after sampling with probability $1-\kappa\in[0,1]$, and additionally at time $T$ with probability $\rho \in [0,1]$. What is the resulting genealogical structure of the sampled individuals?
In this manuscript, we answer this question, deriving explicit formulas for the joint distribution of the genealogical tree, including its topology, split times, and sampling times. Our results extend the classical framework of the birth-death process to a broader Galton-Watson setting.
\end{abstract}



\end{frontmatter}


\section{Introduction}\label{Intro}

Under a probability measure $\mathbb{P}$ (with associated expectation $\mathbb{E}$), we consider a continuous-time Galton-Watson tree describing the evolution of a branching population. The process starts from a single ancestor, the root $\varnothing$, at time $0$. Each individual lives for an exponential time with parameter $r>0$, at the end of which it is replaced by a random number of offspring distributed as $L$, independently of the rest of the population. This mechanism is then repeated independently for each descendant, giving rise to a random genealogical tree evolving in continuous time.

To encode genealogical relationships, we use the standard Ulam-Harris labelling. Initially, at time $0$, the population consists of a single individual, the root $\varnothing$. After an exponential time with parameter $r$, this individual produces $L_{\varnothing}$ offspring, labelled $\varnothing 1,\dots,\varnothing L_{\varnothing}$, where $L_{\varnothing}$ is distributed as $L$. The parent then dies and is immediately replaced by its offspring. Each descendant $u$ evolves independently according to the same mechanism: at rate $r$, it produces $L_u$ offspring, with the same distribution as $L$, labelled $u1,\dots,uL_u$, and is replaced by them. Let $\mathcal{U} := \bigcup_{n\geq 1}\mathbb{N}^n \cup {\varnothing}$ denote the Ulam-Harris tree. For $u,v\in\mathcal{U}$, we write $u\leq v$ if $u$ is an ancestor of $v$, and $u<v$ if $u\leq v$ and $u\neq v$. We also write $u\not\leq v$ if and only if $u$ is not an ancestor of $v$. For $t\geq 0$, let $\mathcal{N}_t$ be the set of individuals alive at time $t$, with cardinality $N_t$, and define $\mathbfcal{N}_t := \bigcup_{s\leq t}\mathcal{N}_s$. We denote by $\mathcal{F}_t$ the $\sigma$-algebra generated by the tree up to time $t$.

We now introduce a sampling procedure on this tree. Fix final time $T>0$, probability parameters $\kappa,\rho\in[0,1]$ and $\psi\geq 0$. Imagine that we observe the population over a fixed time interval $[0,T]$ and record individuals according to two mechanisms:
\begin{itemize}
\item along each lineage, individuals are detected at rate $\psi$ during their lifetime. Each sampled individual is removed  from the system immediately after sampling with probability $1-\kappa$;
\item at the final time $T$, each individual alive is sampled independently with probability $\rho$.
\end{itemize}
The resulting set of sampled individuals will be called a $(\kappa, \psi,\rho)$-sample. This type of sampling naturally appears, for instance, when individuals are observed continuously through time (e.g. fossil records or infection detections) and also at a final survey time. In the context of epidemics, individuals alive during $[0,T]$ represent infected individuals. The interval $(0,T)$ corresponds to the past, while time $T$ represents the present. Individuals sampled along the branches can be interpreted as detected cases in the past (e.g. fossils or earlier diagnoses), whereas individuals sampled at time $T$ correspond to currently observed cases.

Given such a sample, a natural question is: what does the genealogical tree connecting the sampled individuals look like? In other words, if we retain only the sampled individuals and their ancestral relationships, what random tree structure do we obtain?
In this work, we answer this question.

This problem has been extensively studied in the special case of birth-death processes, where explicit descriptions of the sampled genealogy are available, see for instance \cite{SubSamplingBD1}, see also \cite{Stadler2010} for the case $\kappa=1$, while authors of \cite{StadlerEtal2013} have focused on the case $\kappa=0$. However, much less is known for general Galton-Watson trees.

Several related sampling schemes have been considered in the literature. When $k=\psi=0$, sampling only occurs at time $T$ and it corresponds to Bernoulli($\rho$)-sampling. The associated genealogy has been described in particular cases such as binary trees \cite{LambertStadlerBernoulli, LambertBernoulli}.

Another line of work focuses on individuals sampled uniformly from a fixed generation in Galton-Watson trees, starting with two individuals \cite{Athreya_SUPER_CT, Athreya_SUB_CT} and later extended to larger samples and more general settings \cite{Johnston1, HarrisJohnstonRoberts1, HarrisJohnstonPardo}. Variants include trees in varying environments \cite{CoaVaryingEnv}, multi-type branching processes \cite{MultiTypeGWSampling}, and random selection mechanisms \cite{CoaSmallGenAK, CoaCriticalGenAK}.

The main novelty of the present paper is that sampling occurs along the branches of the tree, rather than at a fixed generation, and that the number of sampled individuals is itself random. This leads to a richer and more flexible description of genealogies arising from randomly observed populations. To analyse these genealogies, we introduce in section \ref{ReferenceProba} a new two-type spine construction that extends existing spine techniques to this sampling framework.

\subsection{$(\kappa,\psi,\rho)$-sample}

In this section, we define the $(\kappa,\psi,\rho)$-sample formally. Recall that conditionally on the realisation of the tree up to time $T$, sampling occurs in two independent ways:
\begin{itemize}
\item along the branches, at rate $\psi$, throughout the time interval $(0,T)$. Each sampled individual is removed  from the system immediately after sampling with probability $1-\kappa$, and 
\item at time $T$, where each individual alive is sampled independently with probability $\rho$.
\end{itemize}

Let $K$ denote the number of individuals sampled along the branches, {\it fossil samples}, and $K^\star$ the number of individuals sampled at time $T$, \textit{present time samples}. Then, under $\P$ and conditionally on $\mathcal{F}_T$, these two quantities are independent and satisfy:
\begin{itemize}
\item $K$ is Poisson distributed with parameter $\psi \int_0^T N_s\mathrm{d}s,$
\item $K^\star$ is a Binomial random variable with parameters $(N_T,\rho)$.
\end{itemize}
Equivalently, writing $\underline{K}=(K,K^\star)$ and $\underl=(l,l^\star)$ with $l,l^{\star}$ two non-negative integers, their joint conditional distribution is given by
\begin{align}\label{DefK}
\mathbb{P}(\underline{K}=\underl|\mathcal{F}_T)
= \frac{\psi^l}{l!}\left(\int_0^T N_s\mathrm{d}s\right)^l e^{-\psi\int_0^T N_s\mathrm{d}s} \binom{N_T}{l^\star}\rho^{l^\star}(1-\rho)^{N_T-l^\star},
\end{align}
with the convention $\binom{n}{\lstar}=0$ if $n<\lstar$. Note that $K$ depends on $\psi$ and $T$, and $K^{\star}$ depends on $\rho$ and $T$ but we only write $K$ and $K^{\star}$ in order to simplify the notation.

Fix $k,k^\star$ two non-negative integers and let $\underk=(k,\kstar)$. Conditionally on $\{\underline{K}=\underline{k}\}$, we now describe how the sampled individuals are selected.
The $k$ sampling times along the branches are denoted by $\underline{S}=(S_1,\dots,S_k)$ and are distributed with density proportional to the population size, i.e. uniformly over the "tree length" $\int_0^T N_s\mathrm{d}s$.
Given these times, the corresponding individuals $U_1,\dots,U_k$ are chosen uniformly among those alive at times $S_1,\dots,S_k$.
The $k^\star$ individuals sampled at time $T$, denoted $U_{k+1},\dots,U_{k+k^\star}$, are chosen uniformly without replacement among the $N_T$ individuals alive at time $T$.
To formalise this,  define $\mathcal{U}_{\underline{l}}$ as the set of $(l+l^\star)$-tuples of labels such that the last $l^\star$ individuals are distinct (to reflect sampling without replacement at time $T$), that is, if $\lstar\geq 2$, then 
\[
\mathcal{U}_{\underl}:=\{\underline{u}\in\mathcal{U}^{l+\lstar};\; u_i\not=u_{i'}\;\forall\; l+1\leq i\not=i'\leq l+\lstar\}.
\] 
Moreover $\mathcal{U}_{\underl}=\mathcal{U}^{l+1}$ if $\lstar\in\{0,1\}$. Then for any $\underline{s}=(s_1,\ldots,s_k)\in(0,T)^k$ and $\underu\in\mathcal{U}_{\underline{k}}$
\begin{align}\label{DefUnifSamp}
    \mathbb{P}(\underline{S}\in A,\underline{U}=\underline{u}\mid \mathcal{F}_T, \underline{K}=\underline{k})&=\frac{\mathbb{P}(\underline{S}\in A,\underline{U}=\underline{u}, \underline{K}=\underline{k}\mid \mathcal{F}_T)}{\mathbb{P}( \underline{K}=\underline{k}\mid \mathcal{F}_T)}\nonumber \\ & =\frac{1}{\big(\int_0^T N_s\mathrm{d}s\big)^k N_T^{\lfloor k^\star\rfloor}}\left(\prod_{i=1}^k \mathbf{1}_{\{u_i\in\mathcal{N}_{s_i}\}}\mathrm{d}s_i\right)\prod_{i=k+1}^{k+k^\star} \mathbf{1}_{\{u_i\in\mathcal{N}_T\}},
\end{align}
where $n^{\lfloor j\rfloor}=n(n-1)\cdots(n-j+1)$, if $n\ge j$ and equals 0 otherwise; and with the convention $\prod_{\varnothing}=1$.

It is important to note that  \eqref{DefUnifSamp} can be extended to the case $k=0$ and $\kstar\geq 1$, that is,  let $\underline{0}_{\kstar}:=(0,\kstar)$,  for any $\underu\in\mathcal{U}_{\underline{0}_{\kstar}}$
\begin{align}\label{DefUnifSamp0}
    \P\big(\underline{U}=\underu\big|\mathcal{F}_T, \underline{K}=\underline{0}_{\kstar}\big)=\frac{1}{N_T^{\lfloor\kstar\rfloor}}\prod_{i=1}^{\kstar}\un_{\{u_i\in\mathcal{N}_T\}}.
\end{align}
The  latter is nothing but the law of the uniform sampling of $\kstar$ distinct individuals at time $T$ given $\mathcal{F}_T$, studied in \cite{Johnston1}, \cite{HarrisJohnstonRoberts1} and \cite{HarrisJohnstonPardo}.

Among individuals sampled along the branches in the time interval $(0,T)$, some might not have sampled descendent and some might be ancestors of sampled individuals in time interval $(0,T]$. We denote by $K'$ the number of sampled individuals along the branches in the time interval $(0,T)$ with no sampled descendants. By definition, $K'\leq K$. Fix a non-negative integer $k'$ such that $k'\leq k$. On $\{\underline{K}=\underk, K'=k'\}$, individuals $U_{k-k'+1},\ldots,U_k$ have no sampled descendent and individuals $U_1,\ldots,U_{k-k'}$ are ancestors of sampled individuals in time interval $(0,T]$. To formalise this, define $\mathcal{V}_{\underl}$ the set of $(l+\lstar)$-tuples with no ancestral relationships among individuals. Formally, if $l+\lstar\geq 2$ then
\begin{align}
    \mathcal{V}_{\underline{l}}:=\{\underu\in\mathcal{U}_{\underline{l}};\; u_i\not\leq u_{i'}\;\forall\; 1\leq i\not=i'\leq l+\lstar\}.
\end{align}
Now, let $\{A_i;\; k-k'+1\leq i\leq k+\kstar\}$ be a collection of subsets of $\{1,\ldots,k-k'\}$, with possibly $A_i=\emptyset$, such that $\cup_{i=k-k'+1}^{k+\kstar}A_i=\{1,\ldots,k-k'\}$. For any $k-k'+1\leq i\leq k+\kstar$, introduce $\mathcal{W}_i$, the set of $(k+\kstar)$-tuples of ordered individuals indexed by $A_i\cup\{i\}$
\begin{align*}
    \mathcal{W}_i:=\{\underu\in\mathcal{U}_{\underk};\; u_{\ell}\leq u_q\; \forall\;\ell,q\in A_i\cup\{i\},\; \ell\leq q\}.
\end{align*}
Note that we have chosen an increasing order in $\mathcal{W}_i$ to simplify the notation but one could always chose an arbitrary order by permuting elements of $A_i$. This has no consequence on our results. Let $\underk'=(k',\kstar)$ and define
\begin{align}
    \mathcal{W}:=\bigcap_{i=k-k'+1}^{k+\kstar}\mathcal{W}_i\cap\{\underu\in\mathcal{U}_{\underk};\; (u_{k-k'+1},\ldots,u_{k+\kstar})\in\mathcal{V}_{\underk'}\}.
\end{align}
Saying that $\underline{U}$ belongs to $\mathcal{W}$ means that individuals $U_{k-k'+1},\ldots, U_{k+\kstar}$ have no ancestral relationships and for any $k-k'+1\leq i\leq k+\kstar$ and any $\ell,q\in A_i$ such that $\ell\leq q$, $U_{\ell}$ is an ancestor of $U_q$ which is an ancestor of $U_i$. Note that $\underline{K}=\underk$ and $\underline{U}\in\mathcal{V}_{\underk}$ implies $K'=0$. Moreover, $\underline{K}=\underk$ and $\underline{U}\in\mathcal{W}$ implies $K'=k'$.

Individuals sampled along the branches in the time interval $(0,T)$ might be removed from the system immediately after being sampled, that is becomes non-infectious, and this happens with probability $1-\kappa$. This is valid when considering epidemics in which sampling is followed for instance by effective treatment with probability $1-\kappa$, thus reducing the risk of further transmission significantly. 

Formally, let $\varepsilon_1,\ldots,\varepsilon_k$ be\textrm{ i.i.d }copies of a Bernoulli random variable with parameter $\kappa$. We assume, under $\P$, that $\{\varepsilon_i;\; 1\leq i\leq k\}$ is independent of the $\sigma$-algebra generated by $\mathcal{F}_T$ and $(\underline{K},\underline{S},\underline{U})$. For any $1\leq i\leq k$, the random variable $\varepsilon_i$ is associated to the individual $U_i$ as follows:
\begin{itemize}
    \item if $\varepsilon_i=0$, then $U_i$ is removed from the system immediately after sampling, in the sense that the contribution of $U_i$ to the Galton-Watson tree after time $S_i$ is removed, and 
    \item if $\varepsilon_i=1$, then $U_i$ remains in the system after sampling, in the sense that the contribution of $U_i$ to the Galton-Watson tree after time $S_i$ is remains unchanged.
\end{itemize}
If $\kappa\in(0,1]$ or $\kappa=0$ and $k'=k$, then introduce the probability measure $\P_{\kappa}$ 
\begin{align}\label{DefPkappaE}
    \P_{\kappa}(E):=\frac{\E\Big[\un_E\left(\prod_{i=1}^{k-k'}\varepsilon_i\right)\prod_{i=k-k'+1}^k\Big(\varepsilon_i+(1-\varepsilon_i) e^{\psi\int_{S_i}^TN^{U_i}_s\mathrm{d}s}(1-\rho)^{-N^{U_i}_T}\Big)\Big|\underline{K}=\underk,\;\underline{U}\in\mathcal{W}\Big]}{\E\Big[\left(\prod_{i=1}^{k-k'}\varepsilon_i\right)\prod_{i=k-k'+1}^k\Big(\varepsilon_i+(1-\varepsilon_i) e^{\psi\int_{S_i}^TN^{U_i}_s\mathrm{d}s}(1-\rho)^{-N^{U_i}_T}\Big)\Big|\underline{K}=\underk,\;\underline{U}\in\mathcal{W}\Big]},
\end{align}
and $\P_{\kappa}=0$ if $\kappa=0$ and $k'<k$. The $(\kappa,\psi,\rho)$-sample is the random couple $(\underline{S},\underline{U})$ under the probability measure $\P_{\kappa}$. Note that $\P_{\kappa}$ also depends on the parameters $k,k',\kstar,\psi,\rho$ but we deliberately write $\P_{\kappa}$ to simplift the notation.

Note that the case $\kappa\in\{0,1\}$ can be simplified. When $\kappa=1$, that is each sampled individual remains in the system after sampling, we have
\begin{align*}
    \P_1(E)=\P\big(E|\underline{K}=\underk,\;\underline{U}\in\mathcal{W}\big),
\end{align*}
that is the probability of the event $E$ conditionally given the event $\{\underline{K}=\underk,\;\underline{U}\in\mathcal{W}\}$. When $\kappa=0$ and $k=k'$, we have
\begin{align*}
    \P_0(E)=\frac{\E\Big[\un_E\prod_{i=1}^ke^{\psi\int_{S_i}^TN^{U_i}_s\mathrm{d}s}(1-\rho)^{-N^{U_i}_T}\Big|\underline{K}=\underk,\;\underline{U}\in\mathcal{V}_{\underk}\Big]}{\E\Big[\prod_{i=1}^ke^{\psi\int_{S_i}^TN^{U_i}_s\mathrm{d}s}(1-\rho)^{-N^{U_i}_T}\Big|\underline{K}=\underk,\;\underline{U}\in\mathcal{V}_{\underk}\Big]},
\end{align*}
using that $\mathcal{W}=\mathcal{V}_{\underk}$ when $k=k'$. If $\kappa\in(0,1]$ or if $\kappa=0$ and $k'=k$, then define
\begin{align}
    p_{\kappa}:=\frac{k!\kstar!}{\kappa^{k-k'}\psi^k}\left(\frac{1}{\rho}-1\right)^{\kstar}\E\left[\un_{\{\underline{K}=\underk,\;\underline{U}\in\mathcal{W}\}}\left(\prod_{i=1}^{k-k'}\varepsilon_i\right)\prod_{i=k-k'+1}^k\Big(\varepsilon_i+(1-\varepsilon_i) e^{\psi\int_{S_i}^TN^{U_i}_s\mathrm{d}s}(1-\rho)^{-N^{U_i}_T}\Big)\right].
\end{align}
The expression of $\P_{\kappa}(E)$ in \eqref{DefPkappaE} can be rewritten as follows:
\begin{align}\label{DefPkappaE1}
    \P_{\kappa}(E)=\frac{k!\kstar!}{\kappa^{k-k'}\psi^k}\left(\frac{1}{\rho}-1\right)^{\kstar}\frac{\Lambda_{\kappa}(E)}{p_{\kappa}},
\end{align}
where
\begin{align}\label{DefLambdakappa}
    \Lambda_{\kappa}(E):=\E\left[\un_{E\cap\{\underline{K}=\underk,\;\underline{U}\in\mathcal{W}\}}\left(\prod_{i=1}^{k-k'}\varepsilon_i\right)\prod_{i=k-k'+1}^k\Big(\varepsilon_i+(1-\varepsilon_i) e^{\psi\int_{S_i}^TN^{U_i}_s\mathrm{d}s}(1-\rho)^{-N^{U_i}_T}\Big)\right].
\end{align}
Note that $\Lambda_{\kappa}$ is a finite measure with a mass different of $1$. The term $p_{\kappa}$ can not be computed explicitly in general. We believe this has motivated the authors of the biology papers \cite{Stadler2010}, \cite{StadlerEtal2011}, \cite{StadlerEtal2013} and \cite{SubSamplingBD1} to study, for birth-death processes, the non-normalised measure $\Lambda_{\kappa}$. Corollary \ref{MeasSample} and Corollary \ref{MeasSampleCondi} extend their results to any Galton-Watson processes.

There exists an interesting relationship between $\P_{\kappa}(\underline{S}\in\mathrm{d}\underline{s},\;\underline{U}=\underu)$ for $\kappa\in(0,1]$ or $\kappa=0$ and $k=k'$  and $\P_1(\underline{S}\in\mathrm{d}\underline{s},\;\underline{U}=\underu)$, we refer to equation \eqref{EqPkappa1} for its proof:
\begin{align}\label{EqPkappaP1}
    \P_{\kappa}\big(\underline{S}\in\mathrm{d}\underline{s},\;\underline{U}=\underu\big)=\frac{p_1}{p_{\kappa}}\left(\prod_{i=k-k'+1}^k\Big(\kappa+\frac{1-\kappa}{p(T-s_i)}\Big)\right)\P_1\big(\underline{S}\in\mathrm{d}\underline{s},\;\underline{U}=\underu\big),
\end{align}
where
\begin{align}\label{DefP}
    p(t):=\E\left[e^{-\psi\int_0^tN_s\mathrm{d}s}(1-\rho)^{N_t}\right].
\end{align}
Note that $p(T)=\P(\underline{K}=\underline{0})$, with $\underline{0}:=(0,0)$, that is $p(T)$ is the probability that no individual is sampled in time interval $(0,T]$. 

One can think of the following interpretation for the product $\prod_{i=1}^{k'}(\kappa+\frac{1-\kappa}{p(T-s_i)}\big)$: for any $k-k'+1\leq i\leq k$, let $K_i$ be a Poisson random variable with parameter $\psi\int_0^{T-s_i}N_s\mathrm{d}s$ and $K_i$ be a Binomial random variable with parameter $(N_{T-s_i},\rho)$.
Let $\underline{K}_i:=(K_i,K_i)$, assume that $K_i$ and $K_i$ are independent and that $(\underline{K}_i;\; i\in I)$ is an independent collection of random variables, the collection being independent of $(\varepsilon_i;\; k-k'+1\leq i\leq k)$. On the event $\{\underline{S}\in\mathrm{d}\underline{s}\}$, $K_i$ can then be seen as the number a sample descendants of the individuals $U_i$ in time interval $(s_i,T)$ and $K_i$ can be seen as the number of sampled descendants of $U_i$ at time $T$. Let $\mathcal{D}_{\kappa,i}$ be the event $\{$ The individual $U_i$ remains in the system after being sampled with probability $\kappa$ but has no sampled descendants or the individual $U_i$ is removed from the system immediately after being sampled with probability $1-\kappa$ $\}$, that is
\begin{align*}
    \mathcal{D}_{\kappa,i}=\big\{\varepsilon_i=1,\;\underline{K}_i=\underline{0}\big\}\cup\{\varepsilon_i=0\}.
\end{align*}
One can see that 
\begin{align*}
    \P\left(\bigcap_{i=k-k'+1}^k\mathcal{D}_{\kappa,i}\right)=\prod_{i=k-k'+1}^k\big(\kappa p(T-t_i)+1-\kappa\Big),
\end{align*}
that is
\begin{align*}
    \prod_{i=k-k'+1}^k\Big(\kappa+\frac{1-\kappa}{p(T-s_i)}\Big)=\frac{\P\left(\bigcap_{i=k-k'+1}^k\mathcal{D}_{\kappa,i}\right)}{\P\left(\bigcap_{i=k-k'+1}^k\mathcal{D}_{1,i}\right)}.
\end{align*}

\subsection{Main results}

To describe the genealogy of the sampled individuals $\underline{U}$, we introduce a stochastic process that encodes how their ancestral lineages merge backward in time. By definition, we only need to encode ancestral lineages of sampled individuals with no sampled descendent. More precisely, under the conditioned probability measure $\P(\cdot|\underline{K}=\underk,\;\underline{U}\in\mathcal{W})$
we define a process $\pi=(\pi_t)_{t\in[0,T]}$ taking values in the set of partitions of $[k+k^\star]\setminus[k-k']$ with $[j]:=\{1,\ldots,j\}$. Before proceeding, let us recall some basic definitions. A partition of a set is a decomposition of its elements into non-empty, pairwise disjoint subsets (called blocks) such that each element belongs to exactly one block. 

Let $A\subseteq [k+k^\star]\setminus[k-k']$ with $|A|\geq 2$. An increasing collection of partitions of $A$ is a sequence $\underline{\beta}=(\beta_0,\beta_1,\ldots,\beta_m)$ such that
\begin{itemize}
\item $\beta_0=\{A\}$ (all elements are initially grouped together),
\item $\beta_m=\{\{j\};, j\in A\}$ (all elements are eventually separated into singletons),
\item for each $1\leq i\leq m$, the partition $\beta_i$ is obtained from $\beta_{i-1}$ by splitting a single block into two or more sub-blocks.
\end{itemize}
In other words, the sequence describes a progressive refinement of the set $A$, where blocks are successively broken apart. For any partition $\beta$ of $A$, we denote by $|\beta|$ the number of its blocks, and for any block $B\in\beta$, $|B|$ its  cardinality.

Each index $i\in[k+k^\star]\setminus[k-k']$ corresponds to a sampled individual $U_i$. Assume that there are at least two sampled individuals. At any time $t$, the partition $\pi_t$ groups together those sampled individuals whose ancestral lineages have already coalesced by time $t$.
More precisely, for any $t\in[0,T]$ and any $i\neq j$,
\[
\textrm{$i$ and $j$ belong to the same block of $\pi_t$ if and only if $U_i$ and $U_j$ share a common ancestor at time $t$}
\]
Thus,
\begin{itemize}
\item a block of $\pi_t$ represents a group of sampled individuals sharing a common ancestor at time $t$,
\item a singleton corresponds to a lineage that has not yet merged with any other.
\end{itemize}
In particular, $\P(\cdot|\underline{K}=\underk,\,\underline{U}\in\mathcal{W})$-almost surely, we have 
\[
\pi_0=\{\{k-k'+1,\ldots,k+\kstar\}\}\qquad \textrm{and} \qquad \pi_T=\{\{k-k'+1\},\ldots,\{k+\kstar\}\}.
\]
As time increases, the blocks of $\pi$ successively split. Since only finitely many such splitting events can occur on $[0,T]$, we denote by $1\leq M\leq k'+k^\star-1$ the (random) number of these events. Let 
\[
0=:\tau_0<\tau_1<\cdots<\tau_{M}<\tau_{M+1}:=T,
\]
denote the successive split times, that is, for each $1\leq i\leq M$, $\tau_i$ is the $i$-th discontinuity time of the process $\pi$. The process $\pi$ remains  constant on each interval $[\tau_{i-1},\tau_i)$, and the partition $\pi_{\tau_i}$ is obtained from $\pi_{\tau_{i-1}}$ by splitting a single block of $\pi_{\tau_{i-1}}$ into two or more sub-blocks. In particular, the process $\pi$ is completely characterised by the collection $\{(\tau_i,\pi_{\tau_i});\; 1\leq i\leq M\}$. Define $\mathcal{P}=(\pi_{\tau_1},\ldots,\pi_{\tau_{M}})$. Then  $\mathcal{P}$ forms an increasing sequence of partitions of $[k+\kstar]\setminus[k-k']$.

We introduce additional notation. Recall that $L$ denotes the offspring distribution of the Galton-Watson process. Let 
 \[
 G(s):=\E[s^L], \qquad G^{(n)}(s):=\frac{\partial^{n}}{\partial s^{n}}G(s), \qquad p_{\ell}:=\P(L=\ell)
 \]
and define 
\begin{align}\label{DefP&Q}
    q(w,t):=\E\left[e^{-\psi\int_0^tN_s\mathrm{d}s}(1-\rho)^{N_t}N_w\right].
\end{align}
Let $q(t):=q(t,t)$. Note that $q(t,w)$ can be seen as the average discounted (at time $t$) number of individuals alive at time $w$ in the Galton-Watson tree. Moreover, $q(T)$ is the probability that no individual is sampled in time $(0,T)$ and exactly one individual is sampled at time $T$, that is $q(T)=\P(\underline{K}=\underline{0}_1)$. 

We now state our main result. Assume that $k'+\kstar\geq 2$. The following theorem provides the joint law of the genealogical tree associated with the $(\kappa,\psi,\rho)$-sample, namely the joint distribution, under $\P_{\kappa}$, of the sampling times, the process $\pi$ and the split times. Let us consider $1\leq m\leq k'+\kstar-1$,  $\underline{H}=(H_1,\ldots,H_m)$  a partition of $[k]\setminus[k-k']$ and  $\underline{\beta}=(\beta_0,\ldots,\beta_m)$ an increasing collection of partitions of $[k+\kstar]\setminus[k-k']$ such that, for every $1\leq i\leq m$ and every $j\in H_i$, the singleton $\{j\}$ belongs to $\beta_i$. Define 
\[
g_i:=|\beta_i|-|\beta_{i-1}|+1.
\]
For interpretation, $H_i$ represents the indices of individuals with no sampled descendent sampled between the $i$-th and the $(i+1)$-th split, while  $g_i$ is the number of new blocks created at the $i$-th split.

Also set, for any $1\leq j\leq k-k'$
\begin{align}\label{DefKj}
    K_j:=\{k-k'+1\leq i\leq k+\kstar;\; j\in A_i\}.
\end{align}
On $\{\underline{K}=\underk,\; \underline{U}\in\mathcal{W}\}$, $K_j$ is the set of indices of sampled individuals with no sampled descendent sharing $U_j$ as a common ancestor. For any subset $A$ of $\{k-k'+1,\ldots,k+\kstar\}$ such that $|A|\geq 2$, introduce
\begin{align}
    d_A:=\inf\{0\leq i\leq m;\; \forall\; B\in\beta_i,\; A\not\subset B\}.
\end{align}
On $\{\underline{K}=\underk,\; \underline{U}\in\mathcal{W}\}$, $\tau_{d_A}$ is then the death time of the most recent common ancestor of the vertices $(U_i;\; i\in A)$.

\begin{theo}\label{LawSample}
Let $0=t_0<t_1<\cdots<t_m<t_{m+1}=T$ and $s_1,\ldots,s_k\in(0,T)$. Let $s_i=T$ for any $k+1\leq i\leq k+\kstar$, and assume that for any $1\leq i\leq m$, $s_j\in(t_i,t_{i+1})$ for all $j\in H_i$. If for any $k-k'+1\leq l\leq k+\kstar$, 
$s_{\ell}< s_q$ for any $\ell,q\in A_l\cup\{l\}$ such that $\ell< q$ and for any $1\leq \ell\leq k-k'$, $s_{\ell}<t_{d_{K_{\ell}}}$, then
\begin{align*}
    &\P_{\kappa}\Big(S_1\in\mathrm{d}s_1,\ldots,S_k\in\mathrm{d}s_k,\; \mathcal{D}\big(m,\underline{\beta}\big),\; \tau_1\in\mathrm{d}t_1,\ldots,\tau_m\in\mathrm{d}t_m\Big) \\ & =\frac{q(T)}{p_{\kappa}}\left(\prod_{i=1}^m\mathrm{d}t_i\; rG^{(g_i)}\Big(p(T-t_i)\Big)q(T-t_i)^{g_i-1}\prod_{j\in H_i}\mathrm{d}s_j\frac{q(s_j-t_i,T-t_i)}{q(T-t_i)}\left(\kappa+\frac{1-\kappa}{p(T-s_j)}\right)\right)\prod_{i=1}^{k-k'}\mathrm{d}s_i.
\end{align*}
Otherwise, $\P_{\kappa}(S_1\in\mathrm{d}s_1,\ldots,S_k\in\mathrm{d}s_k,\; \mathcal{D}(m,\underline{\beta}),\; \tau_1\in\mathrm{d}t_1,\ldots,\tau_m\in\mathrm{d}t_m)=0$.
\end{theo}

Note that in the case $k=0$ and $\kstar\geq 2$, the formula does not depend on $\kappa$ and simplifies to
\begin{align*}
    &\P_{\kappa}\Big(\mathcal{D}\big(m,\underline{\beta}\big),\; \tau_1\in\mathrm{d}t_1,\ldots,\tau_m\in\mathrm{d}t_m\Big)= \frac{q(T)}{\E\big[(1-\rho)^{N_T}N_t^{\lfloor\kstar\rfloor}\big]}\prod_{i=1}^m\mathrm{d}t_i\; rG^{(g_i)}\Big(p(T-t_i)\Big)q(T-t_i)^{g_i-1}.
\end{align*}

This corresponds to the sampling at final time $T$ individuals without replacement, see the discussion following  Proposition \ref{ThLawGen1} for further details on this setting. 

In the next result, we provide a formula for the joint measure of $\underline{S}$, the process $\pi$ and the associated split times under $\Lambda_{\kappa}$, thus generalising previous results obtained by biologists for birth-death processes. 
\begin{coro}\label{MeasSample}
Let $0=t_0<t_1<\cdots<t_m<t_{m+1}=T$ and $s_1,\ldots,s_k\in(0,T)$. Let $s_i=T$ for any $k+1\leq i\leq k+\kstar$, and assume that for any $1\leq i\leq m$, $s_j\in(t_i,t_{i+1})$ for all $j\in H_i$. If for any $k-k'+1\leq l\leq k+\kstar$, 
$s_{\ell}< s_q$ for any $\ell,q\in A_l\cup\{l\}$ such that $\ell< q$ and for any $1\leq \ell\leq k-k'$, $s_{\ell}<t_{d_{K_{\ell}}}$, then
\begin{align*}
    &\Lambda_{\kappa}\Big(S_1\in\mathrm{d}s_1,\ldots,S_k\in\mathrm{d}s_k,\; \mathcal{D}\big(m,\underline{\beta}\big),\; \tau_1\in\mathrm{d}t_1,\ldots,\tau_m\in\mathrm{d}t_m\Big) \\ & =\frac{\psi^k\rho^{\kstar}q(T)}{k!\kstar!(1-\rho)^{\kstar}}\left(\prod_{i=1}^m\mathrm{d}t_i\; rG^{(g_i)}\Big(p(T-t_i)\Big)q(T-t_i)^{g_i-1}\prod_{j\in H_i}\mathrm{d}s_j\frac{q(s_j-t_i,T-t_i)}{q(T-t_i)}\left(\kappa+\frac{1-\kappa}{p(T-s_j)}\right)\right) \\ & \times\prod_{i=1}^{k-k'}\kappa\mathrm{d}s_i.
\end{align*}
Otherwise, $\Lambda_{\kappa}(S_1\in\mathrm{d}s_1,\ldots,S_k\in\mathrm{d}s_k,\; \mathcal{D}(m,\underline{\beta}),\; \tau_1\in\mathrm{d}t_1,\ldots,\tau_m\in\mathrm{d}t_m)=0$.
\end{coro}

Define $\mathcal{S}:=\{\max(K,K^{\star})\geq 1\}$, the event that at least one individual is sampled in the time interval $[0,T]$ and introduce
\begin{align*}
    \Lambda_{\kappa}(E|\mathcal{S}):=\frac{\Lambda_{\kappa}(E\cap\mathcal{S})}{\Lambda_{\kappa}(\mathcal{S})},
\end{align*}
the measure $\Lambda_{\kappa}$ conditionally on $\mathcal{S}$.

Our last result is  a formula for the joint measure of $\underline{S}$, the process $\pi$ and the associated split times under $\Lambda_{\kappa}(\cdot|\mathcal{S})$.

\begin{coro}\label{MeasSampleCondi}
Let $0=t_0<t_1<\cdots<t_m<t_{m+1}=T$ and $s_1,\ldots,s_k\in(0,T)$. Let $s_i=T$ for any $k+1\leq i\leq k+\kstar$, and assume that for any $1\leq i\leq m$, $s_j\in(t_i,t_{i+1})$ for all $j\in H_i$. If for any $k-k'+1\leq l\leq k+\kstar$, 
$s_{\ell}< s_q$ for any $\ell,q\in A_l\cup\{l\}$ such that $\ell< q$ and for any $1\leq \ell\leq k-k'$, $s_{\ell}<t_{d_{K_{\ell}}}$, then
\begin{align*}
    &\Lambda_{\kappa}\Big(S_1\in\mathrm{d}s_1,\ldots,S_k\in\mathrm{d}s_k,\; \mathcal{D}\big(m,\underline{\beta}\big),\; \tau_1\in\mathrm{d}t_1,\ldots,\tau_m\in\mathrm{d}t_m\big|\mathcal{S}\Big) \\ & =\frac{\psi^k\rho^{\kstar}q(T)}{k!\kstar!(1-\rho)^{\kstar}}\left(\prod_{i=1}^m\mathrm{d}t_i\; rG^{(g_i)}\Big(p(T-t_i)\Big)q(T-t_i)^{g_i-1}\prod_{j\in H_i}\mathrm{d}s_j\frac{q(s_j-t_i,T-t_i)}{q(T-t_i)}\left(\kappa+\frac{1-\kappa}{p(T-s_j)}\right)\right) \\ & \times\frac{\prod_{i=1}^{k-k'}\kappa\mathrm{d}s_i}{1-p(T)}.
\end{align*}
Otherwise, $\Lambda_{\kappa}(S_1\in\mathrm{d}s_1,\ldots,S_k\in\mathrm{d}s_k,\; \mathcal{D}(m,\underline{\beta}),\; \tau_1\in\mathrm{d}t_1,\ldots,\tau_m\in\mathrm{d}t_m\big|\mathcal{S})=0$. 
\end{coro}

\subsection{A particular case: the birth-death process}\label{BirthDeath}

In this section, we assume  that $N:=(N_s)_{s\geq 0}$ is a birth-death process with birth rate $\mu$ and death rate $\nu$. More precisely, each living individual is replaced at rate $\mu$ by two offspring (i.e., it gives birth and is immediately replaced), while at rate $\nu$ it dies without offspring.
Equivalently,  $N$ can be viewed as a  Galton-Watson processes with offspring distribution $L$ satisfying
\[
p_2=\frac{\mu}{\mu+\nu}, \qquad p_0=\frac{\nu}{\mu+\nu},
\]
and  rate $r=\mu+\nu$. In this setting, we obtain
\begin{align}\label{pBirthDeath}
    p(t)=\frac{1}{2\mu}\left(\mu+\nu+\psi-a\frac{e^{at}(1+b)-(1-b)}{e^{at}(1+b)+(1-b)}\right),
\end{align}
and
\begin{align}\label{qBirthDeath}
    q(t)=\frac{(1-\rho)4e^{at}}{\big(e^{at}(1+b)+(1-b)\big)^2},
\end{align}
where
\begin{align*}
    a=\sqrt{(\mu+\nu+\psi)^2-4\mu\nu}\;\;\textrm{ and }\;\; b=\frac{\mu+\nu+\psi-2\mu(1-\rho)}{a}.
\end{align*}
Identity \eqref{pBirthDeath} can be deduced by applying the Kolmogorov forward equation to $p_t(\psi,\rho)$. Indeed, we have
\begin{align}\label{Kolmo}
    \frac{\partial}{\partial t}p(t)=\nu+\mu p(t)^2-(\mu+\nu+\psi)p(t).
\end{align}
Since $p_0(\psi,\rho)=1-\rho$, one can deduce \eqref{pBirthDeath}. Moreover, we deduce \eqref{qBirthDeath}  by noticing that $-q(t)/(1-\rho)$ is nothing but the derivative in $\rho$ of $p(t)$.

In the birth-death process case, the associated tree is binary. In particular, on $\{\underline{K}=\underk,\;\underline{U}\in\mathcal{W}\}$, the blocks of $\pi$ break $k'+\kstar-1$ times and exactly two new blocks are created at each breaking event, that is $M=k'+\kstar-1$ and $|\pi_{\tau_i}|-|\pi_{\tau_{i-1}}|=1$. Let $\underline{H}=(H_1,\ldots,H_{k'+\kstar-1})$ be a partition of $[k]\setminus[k-k']$ and let $\underline{\beta}=(\beta_1,\ldots,\beta_{k'+\kstar-1})$ be an increasing collection of partitions of $[k+\kstar]\setminus[k-k']$ such that  for any $1\leq i\leq k'+\kstar-1$ and any $j\in H_i$, $\{j\}\in\beta_i$, and that $g_i=2$ for all $1\leq i\leq k'+\kstar-1$. In that case,  $G^{(2)}(s)=2p_2=\frac{2\mu}{r}$ for any $s\in[0,1]$. Moreover, thanks to the branching Markov property under $\P$, for any $w\leq t$
\begin{align*}
    q(w,t)=\E\left[e^{-\psi\int_0^tN_s\mathrm{d}s}(1-\rho)^{N_t}N_w\right]=\E\left[e^{-\psi\int_0^wN_s\mathrm{d}s}p(t-w)^{N_w}N_w\right],
\end{align*}
and in the birth-death process case, this can be simplified into
\begin{align*}
    \E\left[e^{-\psi\int_0^wN_s\mathrm{d}s}p(t-w)^{N_w}N_w\right]=p(t-w)\frac{q(t)}{q(t-w)}.
\end{align*}
Applying Corollary \ref{LawSample} with $m=k+\kstar-1$, we obtain
\begin{align*}
    &\Lambda_{\kappa}\Big(S_1\in\mathrm{d}s_1,\ldots,S_k\in\mathrm{d}s_k,\; \mathcal{D}\big(k'+\kstar-1,\underline{\beta}\big),\; \tau_1\in\mathrm{d}t_1,\ldots,\tau_{k'+\kstar-1}\in\mathrm{d}t_{k'+\kstar-1}\Big) \\ & =\frac{\psi^k\rho^{\kstar}q(T)}{k!\kstar!(1-\rho)^{\kstar}}\left(\prod_{i=1}^{k'+\kstar-1}\mathrm{d}t_i\;2\mu q(T-t_i)\prod_{j\in H_i}\mathrm{d}s_j\frac{q(s_j-t_i,T-t_i)}{q(T-t_i)}\left(\kappa+\frac{1-\kappa}{p(T-s_j)}\right)\right)\prod_{i=1}^{k-k'}\kappa\mathrm{d}s_i \\ & =\frac{\psi^k\rho^{\kstar}\kappa^{k-k'}q(T)}{k!\kstar!(1-\rho)^{\kstar}}\left(\prod_{i=1}^{k'+\kstar-1}2\mu q(T-t_i)\prod_{i=k-k'+1}^k\mathrm{d}s_i\frac{\kappa p(T-s_i)+1-\kappa}{q(T-s_i)}\right)\left(\prod_{i=1}^{k'+\kstar-1}\mathrm{d}t_i\right)\prod_{i=1}^{k-k'}\mathrm{d}s_i,
\end{align*}
where we have used for the second equality that $\underline{H}$ is a partition of $[k]\setminus[k-k']$. Define
\begin{align*}
    \Bar{q}(t):=\frac{q(t)}{1-\rho}=\frac{4e^{at}}{\big(e^{at}(1+b)+(1-b)\big)^2}.
\end{align*}
We finally obtain
\begin{align}\label{MeasBD}
    &\Lambda_{\kappa}\Big(S_1\in\mathrm{d}s_1,\ldots,S_k\in\mathrm{d}s_k,\; \mathcal{D}\big(k'+\kstar-1,\underline{\beta}\big),\; \tau_1\in\mathrm{d}t_1,\ldots,\tau_{k'+\kstar-1}\in\mathrm{d}t_{k'+\kstar-1}\Big)\nonumber \\ & =\frac{1}{k!\kstar!}\psi^k\rho^{\kstar}\kappa^{k-k'}\Bar{q}(T)\left(\prod_{i=1}^{k'+\kstar-1}2\mu\Bar{q}(T-t_i)\prod_{i=k-k'+1}^k\mathrm{d}s_i\frac{\kappa p(T-s_i)+1-\kappa}{\Bar{q}(T-s_i)}\right)\left(\prod_{i=1}^{k'+\kstar-1}\mathrm{d}t_i\right)\prod_{i=1}^{k-k'}\mathrm{d}s_i,
\end{align}
and similarly, Corollary \ref{MeasSampleCondi} yields
\begin{align}\label{MeasBDCondi}
    &\Lambda_{\kappa}\Big(S_1\in\mathrm{d}s_1,\ldots,S_k\in\mathrm{d}s_k,\; \mathcal{D}\big(k'+\kstar-1,\underline{\beta}\big),\; \tau_1\in\mathrm{d}t_1,\ldots,\tau_{k'+\kstar-1}\in\mathrm{d}t_{k'+\kstar-1}\Big)\nonumber \\ & =\frac{1}{k!\kstar!}\psi^k\rho^{\kstar}\kappa^{k-k'}\frac{\Bar{q}(T)}{1-p(T)}\left(\prod_{i=1}^{k'+\kstar-1}2\mu\Bar{q}(T-t_i)\prod_{i=k-k'+1}^k\mathrm{d}s_i\frac{\kappa p(T-s_i)+1-\kappa}{\Bar{q}(T-s_i)}\right)\left(\prod_{i=1}^{k'+\kstar-1}\mathrm{d}t_i\right)\prod_{i=1}^{k-k'}\mathrm{d}s_i
\end{align}

In the birth-death case, the genealogical tree of the $(\kappa,\psi,\rho)$-sample is $\P(\cdot|\underline{K}=\underk;\; \underline{U}\in\mathcal{W})$-almost surely a binary tree with exactly $k'+\kstar-1$ splitting events. In biological applications, one often considers oriented binary trees, where for each internal vertex the two offspring are distinguished as ``left'' and ``right''.
   
We can easily obtain an equivalent of \eqref{MeasBDCondi} for oriented trees. Recall that we sample two types of individuals: $k$ individuals along the branches in time interval $(0,T)$ and $\kstar$ individuals at final time $T$. Therefore, there are $k!\kstar!$ possible labelings of these individuals and  $2^{k'+\kstar-1}$ possible orientations of the $k'+\kstar-1$ leaves. Since the law of the genealogical tree is invariant under labeling and orientation, the corresponding expression for oriented trees is obtained by multiplying \eqref{MeasBDCondi} by $\frac{k!\kstar!}{2^{k'+\kstar-1}}$, yielding
\begin{align}\label{BirthDeathOT}
    \psi^k\rho^{\kstar}\kappa^{k-k'}\frac{\Bar{q}(T)}{1-p(T)}\left(\prod_{i=1}^{k'+\kstar-1}\mu\Bar{q}(T-t_i)\prod_{i=k-k'+1}^k\mathrm{d}s_i\frac{\kappa p(T-s_i)+1-\kappa}{\Bar{q}(T-s_i)}\right)\left(\prod_{i=1}^{k'+\kstar-1}\mathrm{d}t_i\right)\prod_{i=1}^{k-k'}\mathrm{d}s_i.
\end{align}
This matches the results obtained in \cite{StadlerEtal2011}, by replacing $r$ by $1-\kappa$ in their formula. 

\begin{remark}[Asymptotic results when $T\to\infty$]
A natural direction concerns the long-time behaviour 
of the genealogical tree of the $(\kappa,\psi,\rho)$-sample. In the ongoing work \cite{SampleLimit}, we investigate the regime $T\to\infty$ for offspring distributions with a finite variance and for heavy-tailed offspring distributions. This study will require new asymptotic estimates for branching processes which we aim to obtain in the ongoing work entitled \cite{YaglomLimit}.
\end{remark}

The remainder of the paper is organised as follows. In Section \ref{ReferenceProba}, we introduce the two-type spine construction. Section \ref{SpinesConstruc} provides a description of these spines under a reference measure $\P^{(\underl)}$. In Section \ref{MeasureQ}, we define a size-biased and discounted probability measure $\Q^{(\underl)}_{\theta,\lambda,T}$ which is closely related to the probability  measure $\P_{\kappa}$. Section \ref{PropOfQ} is devoted to the main properties of $\Q^{(\underl)}_{\theta,\lambda,T}$, Proposition \ref{ThLawGen1}, a crucial result concerning the genealogy of the spines is proved in section \ref{ProofOfProp}. Finally, Section \ref{PMainRes} is dedicated to the proofs of our main results.

\section{Two-type spines}\label{ReferenceProba}

Let $\underline{l}=(l,l^{\star})$ with $l\geq 1$ and $l^{\star}\geq 1$. To understand the genealogy of the $(\kappa,\psi,\rho)$-sample,  we introduce in this section two fundamental probability measures, $\P^{(\underline{l})}$ and $\Q^{(\underline{l})}_{\theta,\lambda,T}$. Roughly speaking, under $\P^{(\underl)}$, we construct a Galton-Watson process endowed with two distinct types of marked lines of descent, referred to as {\it spines}: $l$ {\it stopped spines} and $\lstar$ $\star$-{\it spines}. 

Under $\Q^{(\underline{l})}_{\theta,\lambda,T}$, we construct  a size-biased and discounted Galton-Watson process carrying the same two types of spines, namely $l$ stopped spines and $\lstar$ $\star$-spines. Single-type spine techniques for describing the genealogy of sampled individuals in Galton-Watson trees have previously been developed in \cite{HarrisJohnstonRoberts1} and \cite{HarrisJohnstonPardo}. 

The links between $\P^{\kappa}$ and this new discounted and size-biased probability measure are explained in section \ref{PMainRes}.

\subsection{The reference measure $\P^{(\underline{l})}$}\label{SpinesConstruc}

We define a probability measure $\P^{(\underl)}$ under which the population process $\mathcal{N}=(\mathcal{N}_t, t\ge 0)$ started from a single ancestor is equipped with two types of distinguished lines of descent or  spines: $l$ stopped spines, denoted by  $(\xi_1,\ldots,\xi_l)$, each of which may stop at an independent exponential time with parameter $\alpha>0$, or terminate upon reaching a leaf; and $\lstar$ $\star$-spines, denoted  by $(\xi_1,\ldots,\xi_{\lstar})$ which never stop voluntarily and terminate only upon reaching a leaf.

Informally, under $\P^{(\underl)}$, the underlying population process evolves as an ordinary continuous-time Galton--Watson process but some of its individuals  are additionally marked specifying distinguished genealogical lines within the population tree.

Each spine is represented by a sequence of Ulam-Harris labels $v_0v_1v_2\cdots$,  starting from the root  $v_0 = \varnothing$, where whenever $v_n$ is not a leaf,  $v_{n+1} = v_n \ell$ for some
$\ell \in \{1,\ldots, L_{v_n}\}$. Here $L_u$ denotes the number of offspring produced by particle $u$, 
with offspring distributed according to $L$.  At every branching event, the spine chooses one of the offspring uniformly. Thus, a spine is either an infinite genealogical line or a finite path terminating at a leaf. In addition, a stopped spine may terminate at an independent exponential stopping time before reaching a leaf. If a particle $u$ has $j$ distinct spines passing through it (i.e. $\mathrm{card}\{i\in [l] : u\in \xi_i\} = j$),  we say that the particle $u$ carries $j$ spines.

The process  under $\mathbb{P}^{(\underline{l})}$  is constructed as an extension of the original Galton-Watson process  under $\mathbb{P}$. More precisely,  particles reproduce according to the same dynamics as under $\mathbb{P}$, but some of them are additionally marked as carrying spines according to the following rules.

\begin{enumerate}
    \item[i)]\label{Spines1} Initially, the population consists of a single particle, the root $\varnothing$, which carries all  $l+\lstar$ spines.
    \item[ii)]\label{Spines2}  Particles evolve independently of one another and independently of the past,  regardless of whether or not they carry spines.
    \item[iii)]\label{Spines3} Each particle  branches independently at rate $r$.
    \item[iv)]\label{Spines4} When a particle $u$ branches, it dies instantaneously and is replaced by $L_u$ offspring.
    \item[v)]\label{StoppedSpines} \textbf{Stopped-spines}: 
    Each stopped spine evolves independently according to the following mechanism. Starting from the root at time $0$, it follows its current particle until one of the following events occurs:

\begin{enumerate}
    \item Independently of the branching process, the spine is equipped with an exponential clock of rate $\alpha>0$. If the clock rings at time $\bm S_i$, the $i$-th spines stops at its current particle: 
    \[
    \xi_i(\bm S_i)\in\mathcal N_{\bm S_i},
    \qquad
    \xi_i(t)=\bar\delta
    \quad\text{for all }t>\bm S_i,
    \]
    where $\bar\delta\notin\bigcup_{t\geq0}\mathcal N_t$, is a cemetery state.

    \item If the current particle branches (at rate $r$) before the stopping clock rings, then:
    
    \begin{itemize}
        \item If no offspring are produced, the current particle is a leaf and the spine terminates there and jumps immediately to $\bar\delta$.
        
        \item If $\ell\geq1$ offspring are produced, one of the $\ell$ offspring is chosen uniformly at random, and the spine continues from that offspring according to the same mechanism.
            \end{itemize}
\end{enumerate}
We write
\[
\underline{\bm S}=(\bm S_1,\ldots,\bm S_l)
\]
for the collection of exponential stopping times associated with the $l$ stopped spines.

\item[vi)]\label{StarSpines} \textbf{$\star$-spines.}: Each $\star$-spine evolves independently as follows. Starting from the root at time $0$, the spine follows its current particle until the first branching event, occurring at rate $r$ then:

\begin{itemize}
    \item If the particle produces no offspring, the spine terminates at that leaf and jumps to the cemetery state $\bar\delta$.
    
    \item If $\ell\geq1$ offspring are produced, one offspring is chosen uniformly at random, and the spine continues recursively according to the same rule.
\end{itemize}

Thus, the essential distinction is that a stopped spine may terminate either through its exponential clock or by reaching a leaf, whereas a $\star$-spine can terminate only by reaching a leaf.
\end{enumerate}

We write
\[
    \Spines(t)=(\bm{\xi}_1(t),\ldots,\bm{\xi}_l(t),\bm{\xi}_{l+1}(t),\ldots,\bm{\xi}_{l+\lstar}(t))
\]    
for the collection  of all $k+k^*$ spines at time $t$, where
  \[
   (\bm{\xi}_1(t),\ldots,\bm{\xi}_l(t),\bm{\xi}_{l+1}(t),\ldots,\bm{\xi}_{l+\lstar}(t)) :=(\xi_1(t),\ldots,\xi_l(t),\xi_1^{\star}(t),\ldots,\xi_{\lstar}^{\star}(t)).
\]
Here $\bm{\xi}_i(t)$ denotes the label of the particle carrying the  $i$-th spine at time $t$. We also introduce the notation
\[
    \Spines_t=(\bm{\xi}_1,\ldots,\bm{\xi}_l,\bm{\xi}_{l+1}(t),\ldots,\bm{\xi}_{l+\lstar}(t))
    \]
    where
    \[
   (\bm{\xi}_1,\ldots,\bm{\xi}_k,\bm{\xi}_{l+1}(t),\ldots,\bm{\xi}_{l+\lstar}(t)) :=(\xi_1(\bm{S}_1),\ldots,\xi_k(\bm{S}_l),\xi_1^{\star}(t),\ldots,\xi_{\lstar}^{\star}(t)).
\]
Thus, in the notation $\Spines_t$, the first $l$ coordinates correspond to the stopped spines frozen at the stopping locations, while the remaining $\lstar$ coordinates represent the positions of the $\star$-spines at time $t$.

Let $\mathcal N_t^{\lstar}$ denote the collection of $l^\star$-tuples of particles alive at time $t$, and let $\mathbfcal{N}_t^l$ denote the collection of $l$-tuples of particles that have appeared in the genealogical history of the process up to time $t$. Thus, $\mathbfcal N_t^{(l)}\times \mathcal N_t^{(l^\star)}$
represents the set of possible configurations consisting of $l$ stopped-spine locations together with $l^\star$ active $\star$-spine locations at time $t$.

Recall that, conditional on the genealogical tree, each spine selects its descendants independently and uniformly at each branching event. Thus, whenever the current particle produces $\ell$ offspring, the spine chooses each offspring with probability $1/\ell$. Consequently, conditionally on  $\mathcal{F}_t$, the probability that a spine follows a prescribed genealogical line to a particle $u$ is given by the product 
\[\prod_{v<u}\frac{1}{L_v}
\]
where the product is taken over all strict ancestors $v$ of $u$.

For stopped spines, one must additionally account for the independent exponential stopping clocks. In particular, if the $i$-th stopped spine stops at time $s_i$, then its contribution contains the density $\alpha e^{-\alpha s_i}\,\mathrm ds_i.$ Therefore, for any $s_1,\ldots,s_l\in(0,t)$ and any
$\underline u=(u_1,\ldots,u_{l+l^\star})
\in
\mathbfcal N_t^{(l)}\times \mathcal N_t^{(l^\star)},$
we have
\begin{align}\label{FormulaProbaPk1}
    \mathbb{P}^{(\underline{l})}\big(\underline{\bm{S}}\in\mathrm{d}\underline{s},\;\Spines_t=\underu\big|\mathcal{F}_t\big)=\left(\prod_{i=1}^l\alpha e^{-\alpha s_i}\mathrm{d}s_i\prod_{v<u_i}\frac{1}{L_v} \right)\prod_{i=l+1}^{l+\lstar}\prod_{z<u_{i}}\frac{1}{L_z},
\end{align}
where $\mathrm{d}\underline{s}=(\mathrm{d}s_1,\ldots,\mathrm{d}s_l)$.

Similarly, if none of the stopped spines has stopped before time $t$, namely if $s_1,\ldots,s_l>t$, then all spines are still alive at time $t$. Hence, for any
$\underline u\in\mathcal N_t^{(l+l^\star)},$
we obtain
\begin{align}\label{FormulaProbaPk2}
\mathbb P^{(\underline l)}
\Big(
\underline{\bm S}\in \mathrm d\underline s,
\;
\Spines(t)=\underline u
\,\Big|\,
\mathcal F_t
\Big)
=
\left(
\prod_{i=1}^l
\alpha e^{-\alpha s_i}\mathrm ds_i
\prod_{v<u_i}\frac1{L_v}
\right)
\prod_{i^\star=l+1}^{l+l^\star}
\prod_{z<u_{i^\star}}
\frac1{L_z}.
\end{align}
In both expressions, the first product corresponds to the $l$ stopped spines, while the second product accounts for the $l^\star$ $\star$-spines, whose paths are selected recursively and independently along the branches of the tree. Note that under $\P^{\underl}$, the underlying population evolves exactly as the original Galton-Watson process under $\mathbb P$. In particular
\[
\mathbb P^{(\underl)}\big|_{\mathcal F_t}
=
\mathbb P\big|_{\mathcal F_t},
\]
for any $t\geq 0$. The additional structure only concerns the random selection of spine trajectories along the genealogical tree. We have so far defined the two-type spine construction in the case $l\geq1$ and $l^\star\geq1$. We now introduce the corresponding one-type spine measures. 

Recall that $\underline 0_{l^\star}=(0,l^\star)$ and $\underline 0^l=(l,0).$ The probability measure $\mathbb P^{(\underline 0^l)}$ is obtained by retaining only the rules i) to iv) together with the stopped-spine mechanism described in v). Similarly, the measure $\mathbb P^{(\underline 0_{k^\star})}$ is obtained by keeping only i) to iv) together with the $\star$-spine mechanism described in vi).

Under $\mathbb P^{(\underline 0^l)}$, the stopped spines evolve independently, each choosing uniformly one offspring at every branching event until either its exponential clock rings or the spine reaches a leaf. Consequently, for any $s_1,\ldots,s_l\in(0,t)$ and any $\underline u=(u_1,\ldots,u_l)\in \mathbfcal N_t^{(l)},$
we have
\begin{align}\label{FormulaProbaPk1StoppedOnly}
\mathbb P^{(\underline 0^l)}
\Big(
\underline{\bm S}\in \mathrm d\underline s,
\;
\Spines_t=\underline u
\,\Big|\,
\mathcal F_t
\Big)
=
\prod_{i=1}^l
\left(
\alpha e^{-\alpha s_i}\mathrm ds_i
\prod_{v<u_i}\frac1{L_v}
\right).
\end{align}
Similarly, if all random  times $\underline{\bm S}$ occur strictly after $t$,  namely $s_1,\ldots,s_l>t$, then all stopped spines are still active at time $t$, and for any
$\underline u\in\mathcal N_t^{(l)},$
we obtain
\begin{align}\label{FormulaProbaPk2StoppedOnly}
\mathbb P^{(\underline 0^l)}
\Big(
\underline{\bm S}\in \mathrm d\underline s,
\;
\Spines(t)=\underline u
\,\Big|\,
\mathcal F_t
\Big)
=
\prod_{i=1}^l
\left(
\alpha e^{-\alpha s_i}\mathrm ds_i
\prod_{v<u_i}\frac1{L_v}
\right).
\end{align}
Moreover, for any $\underu\in\mathcal{N}_t^{\lstar}$, we have
\begin{align}\label{FormulaProbaPk2StarOnly}
    \mathbb{P}^{(\underline{0}_{\lstar})}\big(\underline{\bm{S}}\in\mathrm{d}\underline{s},\;\Spines(t)=\underu\big|\mathcal{F}_t\big)=\prod_{i=1}^{\lstar}\prod_{z<u_{i}}\frac{1}{L_z}.
\end{align}

Let $\mathcal G_t^{(\underline l)}$ denote the $\sigma$-algebra generated by the genealogical tree up to time $t$ together with the trajectories of the $l+l^\star$ spines up to time $t$. If $l\geq1$, define
\[
\mathcal K_t
:=
\{1\leq i\leq l:\bm S_i>t\} \qquad
\textrm{and}\qquad \mathcal K_t^{\mathrm c}
:=
\{1,\ldots,l\}\setminus \mathcal K_t
=
\{1\leq i\leq l:\bm S_i\leq t\}.
\]
Thus, $\mathcal K_t$ corresponds to the set of stopped spines whose clocks have not yet rung by time $t$, whereas $\mathcal K_t^{\mathrm c}$ corresponds to those already stopped before time $t$. We then define
\[
\mathcal F_t^{(\underline l)}
:=
\sigma\Big(
\mathcal G_t^{(\underline l)},
\{\bm S_i:\,i\in\mathcal K_t^{\mathrm c}\}
\Big),
\]
namely the $\sigma$-algebra generated by the tree, the spine trajectories, and the random times  of all stopped spines that have already stopped before time $t$.

\subsection{A new measure $\Q^{(\underl)}_{\theta,\lambda,T}$}\label{MeasureQ}

Let $\underline{j}=(j,j^{\star})$ and introduce
\begin{align}\label{DefIkT}
    I_{\underline{j},t}:=\sum_{\underu\in\mathcal{V}_{\underline{j}}}\left(\prod_{i=1}^j\int_0^t\un_{\{u_i\in\mathcal{N}_{s_i}\}}\mathrm{d}s_i\right)\prod_{i=j+1}^{j+j^{\star}}\un_{\{u_i\in\mathcal{N}_t\}}.
\end{align}
Note that
\begin{align*}
    \P\big(\underline{U}\in\mathcal{V}_{\underk}\big|\mathcal{F}_T, \underline{K}=\underk\big)=\frac{I_{\underk,T}}{\Big(\int_0^TN_s\mathrm{d}s\Big)^kN_T^{\lfloor\kstar\rfloor}}.
\end{align*}
Also define 
\begin{align*}
    q^{(\underline{j})}_{\theta,\lambda}(T):=\E\left[e^{-\theta\int_0^TN_s\mathrm{d}s}\lambda^{N_T}I_{\underline{j},T}\right],
\end{align*}
the discounted mean of $I_{\underline{j},T}$ at time $t$.

Assume that $l\geq 1$ and $\lstar\geq 1$. We define the following change of measure:
\begin{align}\label{DefQ1}
    \frac{\mathrm{d}\Q^{(\underl)}_{\theta,\lambda,T}}{\mathrm{d}\P^{(\underline{l})}}\Bigg|_{\mathcal{F}^{(\underline{l})}_T} :=\frac{e^{-\theta\int_0^TN_s\mathrm{d}s}\lambda^{N_T}}{q^{(\underl)}_{\theta,\lambda}(T)}\un_{\{\Spines_T\in\mathcal{V}_{\underl}\}}\left(\prod_{i=1}^l\un_{\mathcal{A}_{i,T}}\frac{e^{\alpha \bm{S}_i}}{\alpha}\prod_{z<\bm{\xi}_i}L_z\right)\prod_{i=l+1}^{l+\lstar}\un_{\{\bm{\xi}_{i}(T)\in\mathcal{N}_T\}}\prod_{z<\bm{\xi}_{i}(T)}L_z,
\end{align}
where for any $1\leq i\leq l$, $\mathcal{A}_{i,T}:=\{\bm{S}_i\leq T,\; \bm{\xi}_i\in\mathcal{N}_{\bm{S}_i}\}$. If $l\geq 1$ and $\lstar=0$, then
\begin{align}
    &\frac{\mathrm{d}\Q^{(\underline{0}^l)}_{\theta,\lambda,T}}{\mathrm{d}\P^{(\underline{0}^l)}}\Bigg|_{\mathcal{F}^{(\underline{0}^l)}_T}:=\frac{e^{-\theta\int_0^TN_s\mathrm{d}s}\lambda^{N_T}}{q^{(\underline{0}^l)}_{\theta,\lambda}(T)}\un_{\{\Spines_T\in\mathcal{V}_{\underline{0}^l}\}}\prod_{i=1}^l\un_{\mathcal{A}_{i,T}}\frac{e^{\alpha \bm{S}_i}}{\alpha}\prod_{z<\bm{\xi}_i}L_z.
\end{align}
If $l=0$ and $\lstar\geq 1$, then
\begin{align}
    &\frac{\mathrm{d}\Q^{(\underline{0}_{\lstar})}_{\theta,\lambda,T}}{\mathrm{d}\P^{(\underline{0}_{\lstar})}}\Bigg|_{\mathcal{F}^{(\underline{0}_{\lstar})}_T}:=\frac{e^{-\theta\int_0^TN_s\mathrm{d}s}\lambda^{N_T}}{\E\Big[e^{-\theta\int_0^TN_s\mathrm{d}s}\lambda^{N_T}N_T^{(\lstar)}\Big]}\un_{\{\Spines_T\in\mathcal{V}_{\underline{0}_{\lstar}}\}}\prod_{i=1}^{\lstar}\un_{\{\bm{\xi}_{i}(T)\in\mathcal{N}_T\}}\prod_{z<\bm{\xi}_{i}(T)}L_z,
\end{align}
and finally, if $l=\lstar=0$, then 
\begin{align}
    &\frac{\mathrm{d}\Q^{(\underline{0})}_{\theta,\lambda,T}}{\mathrm{d}\P^{(\underline{0})}}\Bigg|_{\mathcal{F}_T}:=\frac{e^{-\theta\int_0^TN_s\mathrm{d}s}\lambda^{N_T}}{\E\Big[e^{-\theta\int_0^TN_s\mathrm{d}s}\lambda^{N_T}\Big]}.
\end{align}

One can see that $\Q^{(\underl)}_{\theta,\lambda,T}$ is well defined when $\theta>0$ and $\lambda<1$ (which is the most interesting case). However, when $\theta=0$ or $\lambda=1$, we need moments conditions to ensure that the denominator is finite. For instance, when $l\geq 1$, $\lstar\geq 1$, $\theta=0$ and $\lambda=1$, $\E[L^{l+\lstar}]<\infty$ implies $\E[I_{\underl,T}]<\infty$ and $\Q^{(\underl)}_{0,1,T}$ is well defined. 

Note that $\Q^{(\underline{l})}_{\theta,\lambda,T}$ is a probability measure. Indeed, assume that $l\geq 1$ and $\lstar\geq 1$. We have
\begin{align*}
    &\E^{(\underl)}\left[\un_{\{\Spines_T\in\mathcal{V}_{\underl}\}}\left(\prod_{i=1}^l\un_{\mathcal{A}_{i,T}}\frac{e^{\alpha \bm{S}_i}}{\alpha}\prod_{z<\bm{\xi}_i}L_z\right)\prod_{i=l+1}^{l+\lstar}\un_{\{\bm{\xi}_{i}(T)\in\mathcal{N}_T\}}\prod_{z<\bm{\xi}_{i}(T)}L_z\Bigg|\mathcal{F}_T\right] \\ & =\sum_{\underu\in\mathcal{V}_{\underl}}\un_{\{\underu\in\mathbfcal{N}_T^l\times\mathcal{N}_T^{\lstar}\}}\E^{(\underl)}\left[\un_{\{\;\Spines_T=\underline{u}\}}\prod_{i=1}^l\un_{\{\underline{\bm{S}}_i\leq T,\;\bm{\xi}_i\in\mathcal{N}_{\bm{S}_i}\}}\frac{e^{\alpha\bm{S}_i}}{\alpha}\Bigg|\mathcal{F}_T\right]\prod_{i=1}^{l+\lstar}\prod_{z<u_i}L_z \\ & 
    =\sum_{\underu\in\mathcal{V}_{\underl}}\un_{\{\underu\in\mathbfcal{N}_T^l\times\mathcal{N}_T^{\lstar}\}}\left(\prod_{i=1}^l\int_0^T\un_{\{u_i\in\mathcal{N}_{s_i}\}}\mathrm{d}s_i\right)\frac{1}{\prod_{i=1}^{l+\lstar}\prod_{z<u_i}L_z}\prod_{i=1}^{l+\lstar}\prod_{z<u_i}L_z,
\end{align*}
where we have used \eqref{FormulaProbaPk1} for the last equality, thus giving (recalling that $\P^{(\underl)}$ and $\P$ coincide on $\mathcal{F}_T$)
\begin{align*}
    &\E^{(\underl)}\left[e^{-\theta\int_0^TN_s\mathrm{d}s}\lambda^{N_T}\un_{\{\Spines_T\in\mathcal{V}_{\underl}\}}\left(\prod_{i=1}^l\un_{\mathcal{A}_{i,T}}\frac{e^{\alpha \bm{S}_i}}{\alpha}\prod_{z<\bm{\xi}_i}L_z\right)\prod_{i=l+1}^{l+\lstar}\un_{\{\bm{\xi}_{i}(T)\in\mathcal{N}_T\}}\prod_{z<\bm{\xi}_{i}(T)}L_z\right] \\ & =\E\left[e^{-\theta\int_0^TN_s\mathrm{d}s}\lambda^{N_T}\sum_{\underu\in\mathcal{V}_{\underl}}\un_{\{\underu\in\mathbfcal{N}_T^l\times\mathcal{N}_T^{\lstar}\}}\prod_{i=1}^l\int_0^T\un_{\{u_i\in\mathcal{N}_{s_i}\}}\mathrm{d}s_i\right] \\ & =\E\left[e^{-\theta\int_0^TN_s\mathrm{d}s}\lambda^{N_T}\sum_{\underu\in\mathcal{V}_{\underl}}\left(\prod_{i=1}^l\int_0^T\un_{\{u_i\in\mathcal{N}_{s_i}\}}\mathrm{d}s_i\right)\prod_{i=l+1}^{l+\lstar}\un_{\{u_{i}\in\mathcal{N}_T\}}\right],
\end{align*}
which  is nothing but $q^{(\underl)}_T(\theta,\lambda)$ and $\Q_{\theta,\lambda,T}^{(\underline{l})}$ is a probability measure. 

The main result of this section concerns the genealogy of the spines under the probability measure $\Q^{(\underl)}_{\theta,\lambda,T}$. we define the partition process associated with the $l+l^\star$ spines. Assume that $l+l^\star\geq2$. Let  $1\leq \bm{M} \leq l+l^\star-1$ denote the number of splitting events of the spine system, and $\bm{\tau}_1<\cdots<\bm{\tau_{\bm{M}}}$
denote the corresponding split times, with the conventions
$\bm{\tau}_0=0$ and $\bm{\tau}_{M+1}=T.$ We define the partition process
\[
\mathbfcal{P}
=
\bigl(
\mathbfcal{P}_0,
\ldots,
\mathbfcal{P}_{M}
\bigr)
\]
as the sequence of partitions of $[l+l^\star]$ such that, for every
$0\leq i\leq\bm{M},$
two indices $j\neq j'$ belong to the same block $B\in\mathbfcal{P}_i$ if and only if the corresponding spines share a common ancestor at time $\bm{\tau}_i$, that is, $\Spines_j(\bm{\tau}_i)$ and $\Spines_{j'}(\bm{\tau}_i)$
descend from the same particle alive at time $\bm{\tau}_i$. Singleton blocks correspond to spines that do not share a common ancestor with any other spine at time $\bm{\tau}_i$. Observe that $\mathbfcal{P}$ forms an increasing sequence of partitions of $[l+l^\star]$.

Let $m\geq 1$, let $\underline{H}=(H_1,\ldots,H_m)$ be a partition of $[l]$ and let $\underline{\beta}=(\beta_1,\ldots,\beta_m)$ be an increasing collection of partitions of $[l+\lstar]$ such that  for any $1\leq i\leq m$ and any $j\in H_i$, $\{j\}\in\beta_i$. Recall that $g_i=|\beta_i|-|\beta_{i-1}|+1$.

For any $t\geq 0$ and any $w\leq t$, introduce
\begin{align}
    p_{\theta,\lambda}(t):=\E\left[e^{-\theta\int_0^tN_s\mathrm{d}s}\lambda^{N_t}\right]\;\;\textrm{ and }\;\;q_{\theta,\lambda}(w,t):=\E\left[e^{-\theta\int_0^tN_s\mathrm{d}s}\lambda^{N_t}N_w\right],
\end{align}
and let $q_{\theta,\lambda}(t):=q_{\theta,\lambda}(t,t)$.

\begin{prop}[The genealogy of $\Spines$ under $\Q_{\theta,\lambda,T}^{(\underline{l})}$]\label{ThLawGen1}
Let $0=t_0<t_1<\cdots<t_m<t_{m+1}=T$. Let $s_1,\ldots,s_l\in(0,T)$ such that for any $1\leq i\leq k$ and all $j\in H_i$, $s_j\in(t_i,t_{i+1})$. We have
\begin{align*}
    &\Q_{\theta,\lambda,T}^{(\underline{l})}\Big(\bm{S}_1\in\mathrm{d}s_1,\ldots,\bm{S}_l\in\mathrm{d}s_l,\; \mathbfcal{D}\big(m,\underline{\beta}\big),\; \bm{\tau}_1\in\mathrm{d}t_1,\ldots,\bm{\tau}_m\in\mathrm{d}t_m\Big) \\ & =\frac{q_{\theta,\lambda}(T)}{q^{(\underl)}_{\theta,\lambda}(T)}\prod_{i=1}^m\left(\mathrm{d}t_i\; rG^{(g_i)}\Big(p_{\theta,\lambda}(T-t_i)\Big)q_{\theta,\lambda}(T-t_i)^{g_i-1}\prod_{j\in H_i}\mathrm{d}s_j\frac{q_{\theta,\lambda}(s_j-t_i,T-t_i)}{q_{\theta,\lambda}(T-t_i)}\right).
\end{align*}
\end{prop}

We postpone the proof of Proposition \ref{ThLawGen1} to Section \ref{ProofOfProp}

\noindent When $l=0$, which corresponds to the case of no individual sampled in time interval $(0,T)$, the formula in Proposition \ref{ThLawGen1} with $\lstar\geq 2$ can be simplified
\begin{align*}
    &\Q_{\theta,\lambda,T}^{(\underline{0}_{\lstar})}\Big( \mathbfcal{D}\big(m,\underline{\beta}\big),\; \bm{\tau}_1\in\mathrm{d}t_1,\ldots,\bm{\tau}_m\in\mathrm{d}t_m\Big) \\ & =\frac{q_{\theta,\lambda}(T)}{\E\big[e^{-\theta\int_0^TN_s\mathrm{d}s}\lambda^{N_T}N^{\lfloor\lstar\rfloor}_T\big]}\prod_{i=1}^m\mathrm{d}t_i\; rG^{(g_i)}\Big(p_{\theta,\lambda}(T-t_i)\Big)q_{\theta,\lambda}(T-t_i)^{g_i-1}.
\end{align*}
Taking $\theta=0$, that is $\Q_{0,\lambda,T}^{(\underline{0}_{\lstar})}$ is not discounted by the total length of the tree up to time $T$, in the formula above yields an expression that matches the formula of lemma 3.8 in \cite{HarrisJohnstonPardo}.

\begin{remark}[Links with the sampling at multiple fixed times]
Assume that $\theta=0$ and $\lambda=1$. In that case, recall that we require $\E[L^{l+\lstar}]<\infty$ and we have $p_{\theta,\lambda}(t)=q_{\theta,\lambda}(t)=1$ for all $t\geq 0$. In particular, if $s_j\in(t_i,t_{i+1})$ for all $j\in H_i$, $1\leq i\leq k$, then
\begin{align*}
    &\Q_{0,1,T}^{(\underline{l})}\Big(\bm{S}_1\in\mathrm{d}s_1,\ldots,\bm{S}_l\in\mathrm{d}s_l,\; \mathbfcal{D}\big(m,\underline{\beta}\big),\; \bm{\tau}_1\in\mathrm{d}t_1,\ldots,\bm{\tau}_m\in\mathrm{d}t_m\Big)=\frac{\prod_{j=1}^l\mathrm{d}s_j}{\E\left[I_{\underl,T}\right]}\prod_{i=1}^mr\E\big[L^{(g_i)}\big]\mathrm{d}t_i,
\end{align*}
and a direct consequence of the definition consequence of $\Q^{(\underl)}_{0,1,T}$ in \eqref{DefQ1} and equation \eqref{FormulaProbaPk1StoppedOnly} give
\begin{align*}
    \Q_{0,1,T}^{(\underline{l})}\Big(\bm{S}_1\in\mathrm{d}s_1,\ldots,\bm{S}_l\in\mathrm{d}s_l\Big)=\frac{\E\big[N_T(\underline{s})\big]}{\E\left[I_{\underl,T}\right]}\prod_{j=1}^l\mathrm{d}s_j,
\end{align*}
with $N_T(\underline{s}):=\sum_{\underu\in\mathcal{V}_{\underl}}(\prod_{i=1}^l\un_{\{u_i\in\mathcal{N}_{s_i}\}})\prod_{i=l+1}^{l+l^{\star}}\un_{\{u_i\in\mathcal{N}_T\}}$, thus giving
\begin{align*}
    &\Q_{0,1,T}^{(\underline{l})}\Big( \mathbfcal{D}\big(m,\underline{\beta}\big),\; \bm{\tau}_1\in\mathrm{d}t_1,\ldots,\bm{\tau}_m\in\mathrm{d}t_m\big|\bm{S}_1\in\mathrm{d}s_1,\ldots,\bm{S}_l\in\mathrm{d}s_l\Big)=\frac{1}{\E[N_T(\underline{s})]}\prod_{i=1}^mr\E\big[L^{(g_i)}\big]\mathrm{d}t_i,
\end{align*}
where
\begin{align*}
    \Q^{(\underl)}_{\theta,\lambda,T}(E|\bm{S}_1\in\mathrm{d}s_1,\ldots,\bm{S}_l\in\mathrm{d}s_l):=\frac{\Q^{(\underl)}_{\theta,\lambda,T}(E,\;\bm{S}_1\in\mathrm{d}s_1,\ldots,\bm{S}_l\in\mathrm{d}s_l)}{\Q^{(\underl)}_{\theta,\lambda,T}(\bm{S}_1\in\mathrm{d}s_1,\ldots,\bm{S}_l\in\mathrm{d}s_l)}.
\end{align*}

In the construction of the spines section \ref{SpinesConstruc}, point v), assume that instead of stopping at rate $\alpha$, the $i$-th stopped-spine stops at time $s_i$. We then define the following change of measure:
\begin{align*}
    \frac{\mathrm{d}\Q^{(\underl)}_{\underline{s},T}}{\mathrm{d}\P^{(\underline{l})}}\Bigg|_{\mathcal{G}^{(\underline{l})}_T}:=\frac{\un_{\{\Spines_T\in\mathcal{V}_{\underl}\}}}{\E\big[N_T(\underline{s})\big]}\left(\prod_{i=1}^l\un_{\{\bm{\xi}_i\in\mathcal{N}_{s_i}\}}\prod_{z<\bm{\xi}_i(s_i)}L_z\right)\prod_{i=l+1}^{l+\lstar}\un_{\{\bm{\xi}_{i}(T)\in\mathcal{N}_T\}}\prod_{z<\bm{\xi}_{i}(T)}L_z.
\end{align*}
One can see that 
\begin{align*}
    \Q_{\underline{s},T}^{(\underl)}\Big( \mathbfcal{D}\big(m,\underline{\beta}\big),\; \tau_1\in\mathrm{d}t_1,\ldots,\tau_m\in\mathrm{d}t_m\Big)=\frac{1}{\E\big[N_T(\underline{s})\big]}\prod_{i=1}^mr\E\big[L^{(g_i)}\big]\mathrm{d}t_i,
\end{align*}
that is
\begin{align*}
    &\Q_{0,1,T}^{(\underl)}\Big( \mathbfcal{D}\big(m,\underline{\beta}\big),\; \tau_1\in\mathrm{d}t_1,\ldots,\tau_m\in\mathrm{d}t_m\big|\bm{S}_1\in\mathrm{d}s_1,\ldots,\bm{S}_k\in\mathrm{d}s_k\Big) \\ & =\Q_{\underline{s},T}^{(\underl)}\Big( \mathbfcal{D}\big(m,\underline{\beta}\big),\; \tau_1\in\mathrm{d}t_1,\ldots,\tau_m\in\mathrm{d}t_m\Big).
\end{align*}
The probability measure $\Q^{(\underl)}_{\underline{s},T}$ plays a key role in the problem of sampling $l$ individuals at fixed times $s_1,\ldots,s_l$ and $\lstar$ individuals at time $T$ under the moment condition $\E[L^{l+\lstar}]<\infty$. We refer to the work currently in progress on \cite{SamplingMultiFixed} for further details about sampling at multiple fixed times.
\end{remark}

\subsection{Main properties of $\Q^{(\underl)}_{\theta,\lambda,T}$}\label{PropOfQ}

This section is dedicated to the main technical properties of $\Q^{(\underl)}_{\theta,\lambda,T}$, together with their proofs.

Given $\mathcal{F}^{(\underline{l})}_t$, let $u\in\mathcal{N}_t$, and we say that $u$ carries a stopped-spines at time $t$ if and only if there exists $1\leq i\leq l$ such that $\bm{\xi}_i(t)=u$. We say that $u$ carries a $\star$-spines at time $t$ if and only if there exists $l+1\leq i\leq l+\lstar$ such that $\bm{\xi}_i(t)=u$. Denote by $\mathcal{Q}^u_t$ the set of indices of stopped-spines carried by $u$ at time $t$ and $\mathcal{Q}^{u,\star}_t$ the set of indices of $\star$-spines carried by $u$ at time $t$. Let $K^u_t$ be the cardinal of $\mathcal{Q}^u_t$ and $K^{\star,u}_t$ be the number of $\mathcal{Q}^{u,\star}_t$.

We also introduce some additional notation related to the branching structure of the spines. For any $u\in\mathcal U$, let $\mathcal C^u$ denote the set of children of $u$. If $u$ branches at time $t$ and carries the $i$-th spine immediately before branching, for some $1\leq i\leq l+l^\star$, we denote by
$\bm{\rho}_i^u$
the child of $u$ selected by the $i$-th spine after the branching event.

We further define $\mathcal C_{\mathrm{spines}}^u$
as the set of children of $u$ carrying at least one spine, and
$\mathcal C_{\mathrm{spines}}^{u,\mathrm c}
:=
\mathcal C^u\setminus \mathcal C_{\mathrm{spines}}^u$
as the set of children carrying no spine.

Define $\mathcal{T}^u_t$, the subtree rooted at $u$ consisting of $u$ and all its descendants after time $t$, including the collection of times $\{S_i;\; i\in\mathcal{Q}^u_t\}$ and the collection of spines $((\bm{\xi}_i(s))_{s\in[t,T]};\; i\in\mathcal{Q}^u_t\cup\mathcal{Q}^{u,\star}_t)$. We denote by $\T$ the set of such marked trees.

Finally, denote by $D_{\mathcal{U}}([0,T])$ the set of $\mathcal{U}$-valued càdlàg functions on the interval $[0,T]$.  The following result expresses the  branching Markov property under $\Q^{(\underline{l})}_{\theta,\lambda,T}$.

\begin{lemm}[Branching Markov property under $\Q^{(\underline{l})}_{\theta,\lambda,T}$]\label{LemmaMarkovBranching}
Let $(\underk_u)_{u\in\mathcal{U}}$ be a collection of elements of $\N\times\N$, with the notation $\underk_u=(k_u,\kstar_u)$. Let $t\in[0,T]$. Given $\mathcal{F}^{(\underline{l})}_{t}$, for any particle $z\in\mathcal{N}_{t}$ such that $\underline{K}^z_{t}=\underline{k}_z$, the tree $\mathcal{T}^z_{t}$ is, under $\Q^{(\underline{l})}_{\theta,\lambda,T}$, independent of $\mathcal{T}^v_{t}$ for any $v\not=u$ with $v\in\mathcal{N}_{t}$ and is distributed as $\mathcal{T}^{\varnothing}_0$, under $\Q^{(\underline{k}_u)}_{\theta,\lambda,T-t}$. In other words, for any collection of bounded and measurable functions $\{f_u:(\T\times[0,\infty)^l\times D_{\mathcal{U}}([0,T])^{l+\lstar})\times(\N\times\N)\longrightarrow\R;\; u\in\mathcal{U}\}$, we have, on the event $\bigcap_{u\in\mathcal{N}_{t}}\{\underline{K}^u_{t}=\underline{k}_u\}$
\begin{align*}
    \Q^{(\underline{l})}_{\theta,\lambda,T}\left[\prod_{u\in\mathcal{N}_{t}}f_u\big(\mathcal{T}^u_{t},\underline{k}_u\big)\bigg|\mathcal{F}^{(\underline{l})}_{t}\right]=\prod_{u\in\mathcal{N}_{t}}\Q^{(\underline{k}_u)}_{\theta,\lambda,T-t}\big[f_u\big(\mathcal{T}^{\varnothing}_0,\underline{k}_u\big)\big]\;\;\;\;\Q^{(\underl)}_{\theta,\lambda,T}-\textrm{almost surely}.
\end{align*}
\end{lemm}

\begin{proof}
Assume that for any $u\in\mathcal{N}_{t}$, $\underline{K}^u_{t}=\underk_u$. First note that from Lemma 13 in \cite{HarrisJohnstonRoberts1}, we have
\begin{align*}
    &\Q^{(\underl)}_{\theta,\lambda,T}\left[\prod_{u\in\mathcal{N}_{t}}f_u\big(\mathcal{T}^u_{t},\underline{k}_u\big)\bigg|\mathcal{F}^{(\underl)}_{t}\right]=\frac{\E^{(\underl)}\Big[X_T(\underline{\bm{S}},\Spines)\prod_{u\in\mathcal{N}_{t}}f_u\big(\mathcal{T}^u_{t},\underline{k}_u\big)\big|\mathcal{F}^{(\underl)}_{t}\Big]}{\E^{(\underl)}\Big[X_T(\underline{\bm{S}},\Spines)\big|\mathcal{F}^{(\underl)}_{t}\Big]},
\end{align*}
where 
\begin{align*}
    X_T(\underline{\bm{S}},\Spines):=e^{-\theta\int_0^TN_s\mathrm{d}s}\lambda^{N_T}\un_{\{\Spines_T\in\mathcal{V}_{\underl}\}}\left(\prod_{i=1}^l\un_{\mathcal{A}_{i,T}}\frac{e^{\alpha \bm{S}_i}}{\alpha}\prod_{z<\bm{\xi}_i}L_z\right)\prod_{i=l+1}^{l+\lstar}\un_{\{\bm{\xi}_{i}(T)\in\mathcal{N}_T\}}\prod_{z<\bm{\xi}_{i}(T)}L_z.
\end{align*}
Recall that for any $s\in[t,T]$ and any $u\in\mathcal{N}_t$, $N_s^{u}$ the contribution of particle $u$ to $N_s$, that is, the number of particles alive at time $s$ that descend  from $u$. In particular, $N_s=\sum_{u\in\mathcal{N}_{t}}N_s^{u}$ and implicitly we can rewrite 
\[ 
\qquad e^{-\theta\int_0^TN_s\mathrm{d}s}=e^{-\theta\int_0^{t}N_s\mathrm{d}s}\prod_{u\in\mathcal{N}_{t}}e^{-\theta\int_{t}^TN^u_s\mathrm{d}s}\textrm{and}\qquad \lambda^{N_T}=\prod_{u\in\mathcal{N}_{t}}\lambda^{N^u_s}.\] 
We now decompose the event $\{\Spines_T\in\mathcal{V}_{\underl}\}$. By definition,  $\Spines_T$ belongs to $\mathcal{V}_{\underl}$ if and only if the following three conditions hold
\begin{itemize}
   \item[i)] for all $1\leq i\not=i'\leq l,\;\bm{\xi}_i\not\leq\bm{\xi}_{i'}$
   \item[ii)] for all $1\leq i\leq k$ and all $l+1\leq i\leq l+\lstar,\; \bm{\xi}_i\not\leq\bm{\xi}_{i}(T)$,
   \item[iii)] and for all $l+1\leq i\not=i'\leq l+\lstar,\; \bm{\xi}_{i}(T)\not=\bm{\xi}_{i'}(T).$
\end{itemize}

We first consider condition (i). Splitting the indices according to $\mathcal K_t^{\mathrm c}$ and $\mathcal K_t$, it can be written as
\begin{align*}
    \forall\; i\not=i'\in\mathcal{K}_{t}^{\mathrm{c}},\;\bm{\xi}_i\not\leq\bm{\xi}_{i'}\;\textrm{ and }\;\forall\; i\not=i'\in\mathcal{K}_t,\;\bm{\xi}_i\not\leq\bm{\xi}_{i'}\;\textrm{ and }\;\forall\; i\in\mathcal{K}_{t}^{\mathrm{c}}\;\forall\; i'\in\mathcal{K}_{t},\;\bm{\xi}_i\not\leq\bm{\xi}_{i'}(t),
\end{align*}
Since the elements of $\mathcal K_t$ are partitioned according to their common ancestor at time $t$, the second condition above can in turn be expressed as for all $u\in\mathcal N_t$ and all  $i\neq i'\in\mathcal Q^u_t,
\bm{\xi}_i\not\leq\bm{\xi}_{i'}.$
Hence, condition  (i) is equivalent to
\begin{align*}
 \forall\; i\not=i'\in\mathcal{K}_{t}^{\mathrm{c}},\;\bm{\xi}_i\not\leq\bm{\xi}_{i'}\;\textrm{ and }\forall u\in\mathcal N_t,\, \forall \,i\neq i'\in\mathcal Q^u_t\,\,
\bm{\xi}_i\not\leq\bm{\xi}_{i'}\; \textrm{ and }\;\forall\; i\in\mathcal{K}_{t}^{\mathrm{c}}\;\forall\; i'\in\mathcal{K}_{t},\;\bm{\xi}_i\not\leq\bm{\xi}_{i'}(t).
\end{align*}
Similarly, splitting the indices in  condition (ii) according to $\mathcal K_t^{\mathrm c}$ and $\mathcal K_t$, we obtain
\begin{align*}
    \forall\; i\in\mathcal{K}_{t}^{\mathrm{c}},\;\;\forall\; k+1\leq i\leq k+\kstar,\; \bm{\xi}_i\not\leq\bm{\xi}_{i}(t)\;\textrm{ and }\;\forall\; u\in\mathcal{N}_{t},\;\forall\; i\not=i'\in\mathcal{Q}^u_t,\; \bm{\xi}_i\not\leq\bm{\xi}_{i'}(T).
\end{align*}
Finally,  condition (iii) involves only indices belonging to the descendant sets $\mathcal D_u$. Thus, it is equivalent to
\begin{align*}
    \forall\; u\in\mathcal{N}_t,\;\forall\; i\not=i'\in\mathcal{Q}^u_t,\; \bm{\xi}_i(T)\not=\bm{\xi}_{i'}(T).
\end{align*}
We now decompose $\prod_{i=1}^l\un_{\mathcal{A}_{i,T}}\frac{e^{\alpha \bm{S}_i}}{\alpha}\prod_{z<\bm{\xi}_i}L_z$. Note that
\begin{align*}
    \prod_{i=1}^l\un_{\mathcal{A}_{i,T}}\frac{e^{\alpha \bm{S}_i}}{\alpha}\prod_{z<\bm{\xi}_i}L_z=\left(\prod_{i\in\mathcal{K}_{t}^{\mathrm{c}}}\un_{\{\bm{\xi}_i\in\mathcal{N}_{\bm{S}_i}\}}\frac{e^{\alpha \bm{S}_i}}{\alpha}\prod_{z<\bm{\xi}_i}L_z\right)\prod_{i\in\mathcal{K}_t}\un_{\mathcal{A}_{i,T}}\frac{e^{\alpha \bm{S}_i}}{\alpha}\prod_{z<\bm{\xi}_i}L_z,
\end{align*}
and for any $i\in\mathcal{K}_t$, $\bm{\xi}_i$ has a unique ancestor $u$ alive at time $t$ carrying the spine, that is
\begin{align*}
    \prod_{i\in\mathcal{K}_{t}}\un_{\mathcal{A}_{i,T}}\frac{e^{\alpha \bm{S}_i}}{\alpha}\prod_{z<\bm{\xi}_i}L_z&=\prod_{i\in\mathcal{K}_{t}}\un_{\mathcal{A}_{i,T}}\frac{e^{\alpha \bm{S}_i}}{\alpha}\left(\prod_{z<\bm{\xi}_i(t)}L_z\right)\prod_{\bm{\xi}_i(t)\leq z<\bm{\xi}_i}L_z \\ & =\left(\prod_{i\in\mathcal{K}_{t}}\prod_{z<\bm{\xi}_i(t)}L_z\right)\prod_{u\in\mathcal{N}_{t}}\prod_{i\in\mathcal{D}^u_t}\un_{\{t<\bm{S}_i\leq T,\; \bm{\xi}_i\in\mathcal{N}_{\bm{S}_i}\}}\frac{e^{\alpha \bm{S}_i}}{\alpha}\prod_{\bm{\xi}_i(t)\leq z<\bm{\xi}_i}L_z.
\end{align*}
We finally decompose $\prod_{i=l+1}^{l+\lstar}\un_{\{\bm{\xi}_{i}(T)\in\mathcal{N}_T\}}\prod_{z<\bm{\xi}_{i}(T)}L_z$. Similarly, one can see that
\begin{align*}
    \prod_{i=l+1}^{k+\lstar}\un_{\{\bm{\xi}_{i}(T)\in\mathcal{N}_T\}}\prod_{z<\bm{\xi}_{i}(T)}L_z=\left(\prod_{i=l+1}^{l+\lstar}\prod_{z<\bm{\xi}_{i}(t)}L_z\right)\prod_{u\in\mathcal{N}_{t}}\;\prod_{i\in\mathcal{D}^{u,\star}_t}\;\prod_{\bm{\xi}_{i}(t)\leq z<\bm{\xi}_{i}(T)}L_z.
\end{align*}
Collecting all these decompositions, we have
\begin{align*}
    X_T(\underline{\bm{S}},\Spines)=Y_{t}(\underline{\bm{S}},\Spines)\prod_{u\in\mathcal{N}_{t}}Z^u_{t,T}(\underline{\bm{S}},\Spines),
\end{align*}
where
\begin{align*}
    Y_{t}(\underline{\bm{S}},\Spines):=&e^{-\theta\int_0^{t}N_s\mathrm{d}s}\un_{\{\forall\; i\not=i'\in\mathcal{K}_{t}^{\mathrm{c}},\;\bm{\xi}_i\not\leq\bm{\xi}_{i'},\; \forall\; i\in\mathcal{K}_t^{\mathrm{c}}\;\forall\; i'\in\mathcal{K}_{t},\;\bm{\xi}_i\not\leq\bm{\xi}_{i'}(t),\;\forall\; i\in\mathcal{K}_{t}^{\mathrm{c}}\;\forall\; l+1\leq i\leq l+\lstar,\; \bm{\xi}_i\not\leq\bm{\xi}_{i}(t)\}} \\ & \times\left(\prod_{i\in\mathcal{K}_{t}}\un_{\{\bm{S}_i\leq T,\;\bm{\xi}_i\in\mathcal{N}_{\bm{S}_i}\}}\frac{e^{\alpha\bm{S}_i}}{\alpha}\prod_{z<\bm{\xi}_i(t)}L_z\right)\prod_{i=l+1}^{l+\lstar}\prod_{z<\bm{\xi}_{i}(t)}L_z,
\end{align*}
and
\begin{align*}
    Z_{t,T}^u(\underline{\bm{S}},\Spines):=&e^{-\theta\int_{t}^TN^u_s\mathrm{d}s}\lambda^{N^u_T}\un_{\{\forall\; i\not=i'\in\mathcal{Q}^u_t, \;\bm{\xi}_i\not\leq\bm{\xi}_{i'},\;\forall\; i\not=i'\in\mathcal{Q}^u_t,\; \bm{\xi}_i\not\leq\bm{\xi}_{i'}(T),\;\forall\; i\not=i'\in\mathcal{Q}^u_t,\; \bm{\xi}_i(T)\not=\bm{\xi}_{i'}(T)\}} \\ & \times\left(\prod_{i\in\mathcal{Q}^u_t}\un_{\{t<\bm{S}_i\leq T,\; \bm{\xi}_i\in\mathcal{N}_{\bm{S}_i}\}}\frac{e^{\alpha \bm{S}_i}}{\alpha}\prod_{\bm{\xi}_i(t)\leq z<\bm{\xi}_i}L_z\right)\prod_{i\in\mathcal{Q}^{u,\star}_t}\;\prod_{\bm{\xi}_{i}(t)\leq z<\bm{\xi}_{i}(T)}L_z.
\end{align*}
Moreover, since $Y_t(\underline{\bm{S}},\Spines)$ is $\mathcal{F}^{(\underk)}_{t}$-measurable, we have
\begin{align*}
    \Q^{(\underl)}_{\theta,\lambda,T}\left[\prod_{u\in\mathcal{N}_{t}}f_u\big(\mathcal{T}^u_{t},\underline{k}_u\big)\bigg|\mathcal{F}^{(\underl)}_{t}\right]&=\frac{\E^{(\underl)}\Big[\prod_{u\in\mathcal{N}_{t}}Z^u_{t,T}(\underline{\bm{S}},\Spines)f_u\big(\mathcal{T}^u_{t},\underline{k}_u\big)\big|\mathcal{F}^{(\underl)}_{t}\Big]}{\E^{(\underl)}\Big[\prod_{u\in\mathcal{N}_{t}}Z^u_{t,T}(\underline{\bm{S}},\Spines)\big|\mathcal{F}^{(\underl)}_{t}\Big]}.
\end{align*}
Now, thanks to the branching Markov property under $\P^{(\underl)}$, together with the fact that $\underline{\bm{S}}$ is independent of the sigma-algebra generated by $\cup_{t\geq 0}\mathcal{G}^{(\underk)}_t$ and is a vector of\textrm{ i.i.d }copies of an exponential random variable of parameter $\alpha$, $\E^{(\underl)}[\prod_{u\in\mathcal{N}_{t}}Z^u_{t,T}(\underline{\bm{S}},\Spines)f_u(\mathcal{T}^u_{t},\underline{k}_u)|\mathcal{F}^{(\underl)}_{t}]$ is equal to
\begin{align*}
    &\prod_{u\in\mathcal{N}_{t}}\E^{(\underk_u)}\Bigg[e^{-\theta\int_0^{T-t}N_s\mathrm{d}s}\lambda^{N_{T-t}}\un_{\{\Spines_{T-t}\in\mathcal{V}_{\underl}\}}\Bigg(\prod_{i=1}^{k_u}\int_t^T\un_{\{\bm{\xi}_i\in\mathcal{N}_{s_i-t}\}}\frac{e^{\alpha s_i}}{\alpha}\alpha e^{-\alpha s_i}\mathrm{d}s_i\prod_{z<\bm{\xi}_i}L_z\Bigg) \\ & \times\Bigg(\prod_{i=k+1}^{k+\kstar}\un_{\{\bm{\xi}_{i}(T-t)\in\mathcal{N}_{T-t}\}}\prod_{z<\bm{\xi}_{i}(T)}L_z\Bigg)f_u\big(\mathcal{T}^u_{t},\underline{k}_u\big)\Bigg] \\ & =\prod_{u\in\mathcal{N}_t}\E^{(\underk_u)}\Big[Z^{\varnothing}_{0,T-t}(\underline{\bm{S}}, \Spines)f_u(\mathcal{T}^{\varnothing}_0,\underline{k}_u)\Big]
\end{align*}

where the latter follows from a  change a variables. Similarly, we have
\begin{align*}
    \E^{(\underl)}\left[\prod_{u\in\mathcal{N}_{t}}Z^u_{t,T}(\underline{\bm{S}},\Spines)\bigg|\mathcal{F}^{(\underl)}_{t}\right]=\prod_{u\in\mathcal{N}_t}\E^{(\underk_u)}\Big[Z^{\varnothing}_{0,T-t}\big(\underline{\bm{S}}, ,\Spines\big)\Big]=\prod_{u\in\mathcal{N}_t}\E\left[e^{-\theta\int_0^{T-t}N_s\mathrm{d}s}\lambda^{N_{T-t}}I_{\underk_u,T-t}\right],
\end{align*}
thus giving
\begin{align*}
    \Q^{(\underl)}_{\theta,\lambda,T}\left[\prod_{u\in\mathcal{N}_{t}}f_u\big(\mathcal{T}^u_{t},\underline{k}_u\big)\Big|\mathcal{F}^{(k)}_{t}\right]=\prod_{u\in\mathcal{N}_t}\frac{\E^{(\underk_u)}\big[Z^{\varnothing}_{0,T-t}\big(\underline{\bm{S}}\big)f_u\big(\mathcal{T}^{\varnothing}_0,\underline{k}_u\big)\big]}{\E\big[e^{-\theta\int_0^{T-t}N_s\mathrm{d}s}\lambda^{N_{T-t}}I_{\underk_u,T-t}\big]}=\prod_{u\in\mathcal{N}_t}\Q^{(\underline{k}_u)}_{\theta,\lambda,T-t}\big[f_u\big(\mathcal{T}^{\varnothing}_0,\underline{k}_u\big)\big],
\end{align*}
as expected.
\end{proof}

Denote by $D([0,T])$ denotes the set of real-valued càdlàg functions on the interval $[0,T]$. For any $\underline{s}=(s_1,\ldots,s_j)\in(0,T)^j$ and any $t\in[0,T]$, introduce, under $\Q^{(\underline{j})}_{\theta,\lambda,t}$ with $\underline{j}=(j,j^{\star})$
\begin{align*}
    \Spines(\underline{s}):=((\bm{\xi}_1(s))_{s\in[0,s_1]},\ldots,(\bm{\xi}_j(s))_{s\in[0,s_j]},(\bm{\xi}_{j+1}(s))_{s\in[0,t]},\ldots,(\bm{\xi}_{j+j^{\star}}(s))_{s\in[0,t]}).
\end{align*}

Our next result is another branching Markov property under $\Q^{(\underl)}_{\theta,\lambda,T}$. It can be seen as an extension of Lemma \ref{LemmaMarkovBranching} for the random line $(S_1,\ldots,S_l)$ and is somewhat reminiscent of the branching property for stopping lines introduced in \cite{StoppingLinesPaper}.
\begin{lemm}\label{BranchingMarkovBis}
For any measurable subset $\mathcal{E}\subset D_{\mathcal{U}}([0,T])^{l+\lstar}$, for any collection of bounded and measurable functions $\{F_i:D([0,T])\rightarrow\R;\; 1\leq i\leq l\}$, for any $\underline{s}=(s_1,\ldots,s_l)\in(0,T)^l$, we have
\begin{align*}
    \Q^{(\underl)}_{\theta,\lambda,T}\left[\prod_{i=1}^lF_i\Big(\big(N^{\bm{\xi}_i}_s\big)_{s\in[\bm{S}_i,T]}\Big)\bigg|\bm{\underline{S}}\in\mathrm{d}\underline{s},\;\Spines(\underline{s})\in\mathcal{E}\right]=\prod_{i=1}^l\Q^{(\underline{0})}_{\psi,\theta,T-s_i}\left[F_i\Big(\big(N_s\big)_{s\in[0,T-s_i]}\Big)\right].
\end{align*}
\end{lemm}

\begin{proof}

For any $1\leq i\leq l$, let $n_i\geq 1$ and for any $1\leq j\leq i$, let $1\leq n_{i,j}\leq n_i$ such that $\sum_{j=1}^in_{i,j}=n_i$. Let $r_{i,1},\ldots,r_{i,n_i}\in[0,s_i]$ such that for any $1\leq j\leq i-1$, $s_{j-1}\leq r_{i,n_{i,j-1}+1}<\ldots<r_{i,n_{i,j}}<s_j$ with the convention $s_0=n_{i,0}=0$, and $s_{i-1}\leq r_{i,n_{i-1}+1}<\cdots<r_{i,n_i}\leq s_i$. For any $1\leq q\leq n_i$, let $v_{i,q}\in\mathcal{U}$. For any $1\leq j\leq i$, introduce the set $\mathcal{E}_{i,j}:=\{f\in D_{\mathcal{U}}([0,T]);\; f(r_{i,q})=v_{i,q}\;\forall\; n_{i,j-1}+1\leq q\leq n_{i,j}\}$ and define $\mathcal{E}_i:=\cap_{j=1}^i\mathcal{E}_{i,j}$. \\
For any $l+1\leq i\leq l+\lstar$, let $n_i\geq 1$ and for any $1\leq j\leq l$, let $1\leq n_{i,j}\leq n_i$ such that $\sum_{j=1}^ln_{i,j}=n_i$. Let $r_{i,1},\ldots,r_{i,n_l}\in[0,s_l)$ such that for any $1\leq j\leq l$, $s_{j-1}\leq r_{i,n_{i,j-1}+1}<\ldots<r_{i,n_{i,j}}<s_j$. Moreover, let $n^{\star}_i\geq 1$ and $r_{i,n_l+1},\ldots,r_{i,n_l+n^{\star}_i}\in[s_l,T]$ such that $s_l\leq r_{i,n_l+1}<\cdots<r_{i,n_l+n^{\star}_i}\leq T$. For any $1\leq j\leq l$, introduce the set $\mathcal{E}_{i,j}:=\{f\in D_{\mathcal{U}}([0,T]);\; f(r_{i,q})=v_{i,q}\;\forall\; n_{i,j-1}+1\leq q\leq n_{i,j}\}$ and the set of functions $\mathcal{E}^{\star}_i:=\{f\in D_{\mathcal{U}}([0,T]);\; f(r_{i,q})=v_{i,q}\;\forall\; n_l+1\leq q\leq n_l+n^{\star}_i\}$ and define $\mathcal{E}_i:=\cap_{j=1}^l\mathcal{E}_{i,j}\cap\mathcal{E}^{\star}_i$. \\
Without loss of generality, assume that $s_1<\cdots<s_l$. It is enough to prove
\begin{align*}
    &\frac{\lim_{h_1,,\ldots,h_l\to 0}\frac{1}{h_1\times\cdots\times h_l}\Q^{(\underl)}_{\theta,\lambda,T}\left[\un_{\{\bm{S}_i\in(s_i,s_i+h_i)\;\forall\; 1\leq i\leq l,\;\Spines(\underline{s})\in\prod_{i=1}^{l+\lstar}\mathcal{E}_i\}}\prod_{i=1}^lF_i\Big(\big(N^{\bm{\xi}_i}_s\big)_{s\in[\bm{S}_i,T]}\Big)\right]}{\lim_{h_1,,\ldots,h_l\to 0}\frac{1}{h_1\times\cdots\times h_l}\Q^{(\underl)}_{\theta,\lambda,T}\left(\bm{S}_i\in(s_i,s_i+h_i)\;\forall\; 1\leq i\leq l,\;\Spines(\underline{s})\in\prod_{i=1}^{l+\lstar}\mathcal{E}_i\right)} \\ & =\prod_{i=1}^l\Q^{(\underline{0})}_{\psi,\theta,T-s_i}\left[G_i\Big(\big(N_s\big)_{s\in[0,T-s_i]}\Big)\right].
\end{align*}
Let $\{G_i:D([0,T])\rightarrow\R;\; 1\leq i\leq l\}$ be a collection of bounded and measurable functions. Let $h_1,\ldots,h_l\in(0,\infty)$ such that $s_i+h_i<s_{i+1}$ for any $1\leq i\leq l-1$. We first prove by induction on the number of stopped-spines that
\begin{align}\label{Rec1}
    &\Q^{(\underl)}_{\theta,\lambda,T}\left[\un_{\{\bm{S}_i\in(s_i,s_i+h_i)\;\forall\; 1\leq i\leq l,\;\Spines(\underline{s})\in\prod_{i=1}^{l+\lstar}\mathcal{E}_i\}}\prod_{i=1}^lG_i\Big(\big(N^{\bm{\xi}_i}_s\big)_{s\in[\bm{S}_i,T]}\Big)\right]\nonumber \\ & =\Q^{(\underline{0}_{\lstar})}_{\theta,\lambda,T-s_{l}}\left(\Spines_{T-s_l}\in\prod_{i=l+1}^{l+\lstar}\mathcal{E}_{i,l+1}\cap\mathcal{E}^{\star}_i\right)\nonumber \\ & \times\prod_{i=0}^{l-1}\Q^{((l-i,\lstar))}_{\theta,\lambda,T-s_i}\left(\Spines(\underline{s}_i)\in\prod_{q=i+1}^{l+\lstar}\mathcal{E}_{q,i+1}\right)\Q^{(\underline{0}^1)}_{\theta,\lambda,T-s_{i+1}}\left[\un_{\{\bm{S}_1<h_{i+1}\}}G_{i+1}\Big(\big(N^{\bm{\xi}_1}_s\big)_{s\in[\bm{S}_1,T-s_{i+1}]}\Big)\right],
\end{align}
where for any $0\leq i\leq l-1$, $\underline{s}_i:=(s_{i+1}-s_i,\ldots,s_l-s_i)\in(0,T)^{l-i}$. Indeed, assume we assume that $l=1$. The event $\{\Spines(\underline{s})\in\prod_{i=1}^{1+\lstar}\mathcal{E}_i\}$ can be decomposed as follows
\begin{align*}
    \left\{\Spines(\underline{s})\in\prod_{i=1}^{1+\lstar}\mathcal{E}_i\right\}=\left\{\Spines(\underline{s})\in\prod_{i=1}^{1+\lstar}\mathcal{E}_{i,1}\right\}\bigcap\left\{\big((\bm{\xi}_2(s))_{s\in[s_1,T]},\ldots,(\bm{\xi}_{1+\lstar}(s))_{s\in[s_1,T]}\big)\in\prod_{i=2}^{1+\lstar}\mathcal{E}^{\star}_i\right\}.
\end{align*}
In particular, the event $\{\Spines(\underline{s})\in\prod_{i=1}^{1+\lstar}\mathcal{E}_{i,1}\}$ is $\mathcal{F}^{(\underl)}_{s_1}$-measurable and thanks to the branching Markov property in Lemma \ref{LemmaMarkovBranching} at time $s_1$, we have
\begin{align*}
    &\Q^{((1,\lstar))}_{\theta,\lambda,T}\left[\un_{\{S_1\in(s_1,s_1+h_1),\;\Spines(\underline{s})\in\prod_{i=1}^{1+\lstar}\mathcal{E}_i\}}G_1\Big(\big(N^{\bm{\xi}_1}_s\big)_{s\in[\bm{S}_1,T]}\Big)\Big|\mathcal{F}^{(\underl)}_{s_1}\right] \\ & =\Q^{(\underline{0}_{\lstar})}_{\theta,\lambda,T-s_1}\left(\Spines_{T-s_1}\in\prod_{i=2}^{1+\lstar}\mathcal{E}^{\star}_i\right)\un_{\big\{\Spines(\underline{s})\in\prod_{i=1}^{1+\lstar}\mathcal{E}_{i,1}\big\}}\Q^{(\underline{0}^1)}_{\theta,\lambda,T-s_1}\left[\un_{\{\bm{S}_1<h_1\}}G_1\Big(\big(N^{\bm{\xi}_1}_s\big)_{s\in[\bm{S}_1,T-s_1]}\Big)\right],
\end{align*}
thus giving
\begin{align*}
    &\Q^{((1,\lstar))}_{\theta,\lambda,T}\left[\un_{\{S_1\in(s_1,s_1+h_1),\;\Spines(\underline{s})\in\prod_{i=1}^{1+\lstar}\mathcal{E}_i\}}G_1\Big(\big(N^{\bm{\xi}_1}_s\big)_{s\in[\bm{S}_1,T]}\Big)\Big|\mathcal{F}^{(\underl)}_{s_1}\right] \\ & =\Q^{(\underline{0}_{\lstar})}_{\theta,\lambda,T-s_1}\left(\Spines_{T-s_1}\in\prod_{i=2}^{1+\lstar}\mathcal{E}^{\star}_i\right)\Q^{((1,\lstar))}_{\theta,\lambda,T}\left(\Spines(\underline{s})\in\prod_{i=1}^{1+\lstar}\mathcal{E}_{i,1}\right)\Q^{(\underline{0}^1)}_{\theta,\lambda,T-s_1}\left[\un_{\{\bm{S}_1<h_1\}}G_1\Big(\big(N^{\bm{\xi}_1}_s\big)_{s\in[\bm{S}_1,T-s_1]}\Big)\right],
\end{align*}
which is exactly what we wanted. Now assume that the result holds for $l-1$ stopped-spines. The event $\{\Spines(\underline{s})\in\prod_{i=1}^{l+\lstar}\mathcal{E}_i\}$ can be decomposed as follows
\begin{align*}
    \left\{\Spines(\underline{s})\in\prod_{i=1}^{l+\lstar}\mathcal{E}_i\right\}&=\left\{\Spines(\underline{s})\in\prod_{i=1}^{l+\lstar}\mathcal{E}_{i,1}\right\} \\ & \bigcap\left\{\big((\bm{\xi}_2(s))_{s\in[s_1,s_2]},\ldots,(\bm{\xi}_l(s))_{s\in[s_1,s_l]},(\bm{\xi}_{l+1}(s))_{s\in[s_1,T]},\ldots,(\bm{\xi}_{l+\lstar}(s))_{s\in[s_1,T]}\big)\in\prod_{i=2}^{l+\lstar}\Tilde{\mathcal{E}}_i\right\},
\end{align*}
where $\Tilde{\mathcal{E}}_i=\cap_{j=2}^i\mathcal{E}_{i,j}$ if $2\leq i\leq l$ and $\Tilde{\mathcal{E}}_i=\cap_{j=2}^l\mathcal{E}_{i,j}\cap\mathcal{E}^{\star}_i$ if $l+1\leq i\leq l+\lstar$. In particular, the event $\{\Spines(\underline{s})\in\prod_{i=1}^{l+\lstar}\mathcal{E}_i\}$ is $\mathcal{F}^{(\underl)}_{s_1}$-measurable and thanks to the branching Markov property in Lemma \ref{LemmaMarkovBranching} at time $s_1$, we have
\begin{align*}
    &\Q^{(\underl)}_{\theta,\lambda,T}\left[\un_{\{\bm{S}_i\in(s_i,s_i+h_i)\;\forall\; 1\leq i\leq l,\;\Spines(\underline{s})\in\prod_{i=1}^{l+\lstar}\mathcal{E}_i\}}\prod_{i=1}^lG_i\Big(\big(N^{\bm{\xi}_i}_s\big)_{s\in[\bm{S}_i,T]}\Big)\right] \\ & =\Q^{((l-1,\lstar))}_{\theta,\lambda,T-s-1}\left[\un_{\big\{\bm{S}_i\in(s_{i+1}-s_1,s_{i+1}-s_1+h_{i+1})\;\forall\; 1\leq i\leq l-1,\;\Spines(\underline{s}_1)\in\prod_{i=2}^{l+\lstar}\Tilde{\mathcal{E}}_i\big\}}\prod_{i=1}^{l-1}G_{i+1}\Big(\big(N^{\bm{\xi}_i}_s\big)_{s\in[\bm{S}_i,T-s_1]}\Big)\right] \\ & \times\un_{\big\{\Spines(\underline{s})\in\prod_{i=1}^{l+\lstar}\mathcal{E}_{i,1}\big\}}\Q^{(\underline{0}^1)}_{\theta,\lambda,T-s_1}\left[\un_{\{\bm{S}_1<h_1\}}G_1\Big(\big(N^{\bm{\xi}_1}_s\big)_{s\in[\bm{S}_1,T-s_1]}\Big)\right],
\end{align*}
thus giving
\begin{align}\label{Rec2}
    &\Q^{(\underl)}_{\theta,\lambda,T}\left[\un_{\{\bm{S}_i\in(s_i,s_i+h_i)\;\forall\; 1\leq i\leq l,\;\Spines(\underline{s})\in\prod_{i=1}^{l+\lstar}\mathcal{E}_i\}}\prod_{i=1}^lG_i\Big(\big(N^{\bm{\xi}_i}_s\big)_{s\in[\bm{S}_i,T]}\Big)\right]\nonumber \\ & =\Q^{((l-1,\lstar))}_{\theta,\lambda,T-s_1}\left[\un_{\big\{\bm{S}_i\in(s_{i+1}-s_1,s_{i+1}-s_1+h_{i+1})\;\forall\; 1\leq i\leq l-1,\;\Spines(\underline{s}_1)\in\prod_{i=2}^{l+\lstar}\Tilde{\mathcal{E}}_i\big\}}\prod_{i=1}^{l-1}G_{i+1}\Big(\big(N^{\bm{\xi}_i}_s\big)_{s\in[\bm{S}_i,T-s_1]}\Big)\right]\nonumber \\ & \times\Q^{(\underl)}_{\theta,\lambda,T}\left(\Spines(\underline{s})\in\prod_{i=1}^{l+\lstar}\mathcal{E}_{i,1}\right)\Q^{(\underline{0}^1)}_{\theta,\lambda,T-s_1}\left[\un_{\{\bm{S}_1<h_1\}}G_1\Big(\big(N^{\bm{\xi}_1}_s\big)_{s\in[\bm{S}_1,T-s_1]}\Big)\right].
\end{align}
We can now apply the induction hypothesis: 
\begin{align*}
    &\Q^{((l-1,\lstar))}_{\theta,\lambda,T-s_1}\left[\un_{\big\{\bm{S}_i\in(s_{i+1}-s_1,s_{i+1}-s_1+h_{i+1})\;\forall\; 1\leq i\leq l-1,\;\Spines(\underline{s}_1)\in\prod_{i=2}^{l+\lstar}\Tilde{\mathcal{E}}_i\big\}}\prod_{i=1}^{l-1}G_{i+1}\Big(\big(N^{\bm{\xi}_i}_s\big)_{s\in[\bm{S}_i,T-s_1]}\Big)\right] \\ & =\Q^{((l-1,\lstar))}_{\theta,\lambda,T-s_1}\left[\un_{\big\{\bm{S}_i\in(s_{i+1}-s_1,s_{i+1}-s_1+h_{i+1})\;\forall\; 1\leq i\leq l-1,\;\Spines(\underline{s}_1)\in\prod_{i=1}^{l-1+\lstar}\Tilde{\mathcal{E}}_{i+1}\big\}}\prod_{i=1}^{l-1}G_{i+1}\Big(\big(N^{\bm{\xi}_i}_s\big)_{s\in[\bm{S}_i,T-s_1]}\Big)\right] \\ & =\Q^{(\underline{0}_{\lstar})}_{\theta,\lambda,T-s_{l}}\left(\Spines_{T-s_l}\in\prod_{i=l}^{l-1+\lstar}\mathcal{E}_{i+1,l+1}\cap\mathcal{E}^{\star}_{i+1}\right)\nonumber\prod_{i=0}^{l-2}\Q^{((l-1-i,\lstar))}_{\theta,\lambda,T-s_1-(s_{i+1}-s_1)}\left(\Spines(\Tilde{\underline{s}}_i\big)\in\prod_{q=i+1}^{l-1+\lstar}\mathcal{E}_{q+1,i+2}\right) \\ & \times\Q^{(\underline{0}^1)}_{\theta,\lambda,T-s_1-(s_{i+2}-s_1)}\left[\un_{\{\bm{S}_1<h_{i+2}\}}G_{i+2}\Big(\big(N^{\bm{\xi}_1}_s\big)_{s\in[\bm{S}_1,T-s_{i+2}]}\Big)\right],
\end{align*}
where for any $0\leq i\leq l-2$, $\Tilde{\underline{s}}_i:=(s_{i+2}-s_1-(s_{i+1}-s_1),\ldots,s_l-s_1-(s_{i+1}-s_1))$. One can see that $\Tilde{\underline{s}}_i=\underline{s}_{i+1}$ so after re-indexing, we obtain
\begin{align*}
    &\Q^{((l-1,\lstar))}_{\theta,\lambda,T-s_1}\left[\un_{\big\{\bm{S}_i\in(s_{i+1}-s_1,s_{i+1}-s_1+h_{i+1})\;\forall\; 1\leq i\leq l-1,\;\Spines(\underline{s}_1)\in\prod_{i=2}^{l+\lstar}\Tilde{\mathcal{E}}_i\big\}}\prod_{i=1}^{l-1}G_{i+1}\Big(\big(N^{\bm{\xi}_i}_s\big)_{s\in[\bm{S}_i,T-s_1]}\Big)\right] \\ & =\Q^{(\underline{0}_{\lstar})}_{\theta,\lambda,T-s_{l}}\left(\Spines_{T-s_l}\in\prod_{i=l+1}^{l+\lstar}\mathcal{E}_{i,l+1}\cap\mathcal{E}^{\star}_i\right)\nonumber\prod_{i=1}^{l-1}\Q^{((l-i,\lstar))}_{\theta,\lambda,T-s_i}\left(\Spines(\underline{s}_i\big)\in\prod_{q=i+1}^{l+\lstar}\mathcal{E}_{q,i+1}\right) \\ & \times\Q^{(\underline{0}^1)}_{\theta,\lambda,T-s_{i+1}}\left[\un_{\{\bm{S}_1<h_{i+1}\}}G_{i+1}\Big(\big(N^{\bm{\xi}_1}_s\big)_{s\in[\bm{S}_1,T-s_{i+1}]}\Big)\right].
\end{align*}
Combining this equality with \eqref{Rec2} yields \eqref{Rec1}. Let us now prove that for any $0\leq i\leq l-1$ and $t>0$
\begin{align}\label{Deriv1}
    \lim_{h\to 0}\;\frac{1}{h}\Q^{(\underline{0}^1)}_{\theta,\lambda,t}\left[\un_{\{\bm{S}_1<h\}}G_{i+1}\Big(\big(N^{\bm{\xi}_1}_s\big)_{s\in[\bm{S}_1,t]}\Big)\right]=\frac{\Q^{(\underline{0})}_{\theta,\lambda,t}\left[G_{i+1}\Big(\big(N_s\big)_{s\in[0,t]}\Big)\right]}{q^{(\underline{0}^1)}_{\theta,\lambda,t}}.
\end{align}
For that, we first use the definition of $\Q^{(\underline{0}^1)}_{\theta,\lambda,t}$: if $h<t$ then
\begin{align*}
    &\Q^{(\underline{0}^1)}_{\theta,\lambda,t}\left[\un_{\{\bm{S}_1<h\}}G_{i+1}\Big(\big(N^{\bm{\xi}_1}_s\big)_{s\in[\bm{S}_1,t]}\Big)\right] \\ & =\frac{1}{q^{(\underline{0}^1)}_{\theta,\lambda,t}}\E^{(\underline{0}^1)}\left[e^{-\theta\int_0^tN_s\mathrm{d}s}\lambda^{N_t}G_{i+1}\Big(\big(N^{\bm{\xi}_1}_s\big)_{s\in[\bm{S}_1,t]}\Big)\un_{\{\bm{S}_1<h,\;\bm{\xi}_1\in\mathcal{N}_{\bm{S}_1}\}}\frac{e^{\alpha\bm{S}_1}}{\alpha}\prod_{z<\bm{\xi}_1}L_z\right] \\ & =\frac{1}{q^{(\underline{0}^1)}_{\theta,\lambda,t}}\int_0^h\E\left[\sum_{u\in\mathcal{N}_y}e^{-\theta\int_0^tN_s\mathrm{d}s}\lambda^{N_t}G_{i+1}\Big(\big(N^u_s\big)_{s\in[y,t]}\Big)\right]\mathrm{d}y,
\end{align*}
where have used the definition of the reference measure $\P^{(\underline{0}^1)}$ for the last equality. We decompose as follows: for any $u\in\mathcal{N}_y$
\begin{align*}
   e^{-\theta\int_0^tN_s\mathrm{d}s}\lambda^{N_t}G_{i+1}\Big(\big(N^u_s\big)_{s\in[y,t]}\Big)&=e^{-\theta\int_0^yN_s\mathrm{d}s}e^{-\theta\int_y^tN_s\mathrm{d}s}\lambda^{N_t}G_{i+1}\Big(\big(N^u_s\big)_{s\in[y,t]}\Big) \\ & =e^{-\theta\int_0^yN_s\mathrm{d}s}\left(\prod_{z\in\mathcal{N}_y}e^{-\theta\int_y^tN^z_s\mathrm{d}s}\lambda^{N^z_t}\right)G_{i+1}\Big(\big(N^u_s\big)_{s\in[y,t]}\Big) \\ & =e^{-\theta\int_0^yN_s\mathrm{d}s}\left(\underset{z\not=u}{\prod_{z\in\mathcal{N}_y}}e^{-\theta\int_y^tN^z_s\mathrm{d}s}\lambda^{N^z_t}\right)e^{-\theta\int_y^tN^u_s\mathrm{d}s}\lambda^{N^u_t}G_{i+1}\Big(\big(N^u_s\big)_{s\in[y,t]}\Big).
\end{align*}
Thanks to the branching Markov property under $\P$ at time $y$, we obtain
\begin{align*}
    &\E\left[\sum_{u\in\mathcal{N}_y}e^{-\theta\int_0^tN_s\mathrm{d}s}\lambda^{N_t}G_{i+1}\Big(\big(N^u_s\big)_{s\in[y,t]}\Big)\right] \\ & =\E\left[e^{-\theta\int_0^yN_s\mathrm{d}s}N_y\E\left[e^{-\theta\int_0^{t-y}N_s\mathrm{d}s}\lambda^{N_{t-y}}\right]^{N_y-1}\right]\E\left[e^{-\theta\int_0^{t-y}N_s\mathrm{d}s}\lambda^{N_{t-y}}G_{i+1}\Big(\big(N^u_s\big)_{s\in[y,t]}\Big)\right] \\ & =\E\left[e^{-\theta\int_0^yN_s\mathrm{d}s}N_y\E\left[e^{-\theta\int_0^{t-y}N_s\mathrm{d}s}\lambda^{N_{t-y}}\right]^{N_y}\right]\Q^{(\underline{0})}_{\theta,\lambda,T-y}\left[G_{i+1}\Big(\big(N^u_s\big)_{s\in[y,t]}\Big)\right],
\end{align*}
thus giving
\begin{align*}
    &\lim_{h\to\infty}\frac{1}{h}\Q^{(\underline{0}^1)}_{\theta,\lambda,t}\left[\un_{\{\bm{S}_1<h\}}G_{i+1}\Big(\big(N^{\bm{\xi}_1}_s\big)_{s\in[\bm{S}_1,t]}\Big)\right] \\ & =\frac{1}{q^{(\underline{0}^1)}_{\theta,\lambda,t}}\lim_{h\to0}\frac{1}{h}\int_0^h\E\left[\sum_{u\in\mathcal{N}_y}e^{-\theta\int_0^tN_s\mathrm{d}s}\lambda^{N_t}G_{i+1}\Big(\big(N^u_s\big)_{s\in[y,t]}\Big)\right]\mathrm{d}y \\ & =\frac{1}{q^{(\underline{0}^1)}_{\theta,\lambda,t}}\E\left[e^{-\theta\int_0^0N_s\mathrm{d}s}N_0\E\left[e^{-\theta\int_0^{t}N_s\mathrm{d}s}\lambda^{N_{t}}\right]^{N_0}\right]\Q^{(\underline{0})}_{\theta,\lambda,T}\left[G_{i+1}\Big(\big(N^u_s\big)_{s\in[0,t]}\Big)\right] \\ & =\frac{\Q^{(\underline{0})}_{\theta,\lambda,t}\left[G_{i+1}\Big(\big(N_s\big)_{s\in[0,t]}\Big)\right]}{q^{(\underline{0}^1)}_{\theta,\lambda,t}},
\end{align*}
where we have used that $N_0=1$ $\P$-almost surely, and \eqref{Deriv1} is proved. We are now ready to end the proof of the lemma. Indeed, \eqref{Rec1} in a first time and \eqref{Deriv1} in a second time yields
\begin{align*}
   &\lim_{h_1,,\ldots,h_l\to 0}\frac{1}{h_1\times\cdots\times h_l}\Q^{(\underl)}_{\theta,\lambda,T}\left[\un_{\{\bm{S}_i\in(s_i,s_i+h_i)\;\forall\; 1\leq i\leq l,\;\Spines(\underline{s})\in\prod_{i=1}^{l+\lstar}\mathcal{E}_i\}}\prod_{i=1}^lG_i\Big(\big(N^{\bm{\xi}_i}_s\big)_{s\in[\bm{S}_i,T]}\Big)\right] \\ & =\Q^{(\underline{0}_{\lstar})}_{\theta,\lambda,T-s_{l}}\left(\Spines_{T-s_l}\in\prod_{i=l+1}^{l+\lstar}\mathcal{E}_{i,l+1}\cap\mathcal{E}^{\star}_i\right)\prod_{i=0}^{l-1}\Q^{((l-i,\lstar))}_{\theta,\lambda,T-s_i}\left(\Spines(\underline{s}_i)\in\prod_{q=i+1}^{l+\lstar}\mathcal{E}_{q,i+1}\right) \\ & \times\prod_{i=0}^{l-1}\lim_{h_{i+1}\to0}\frac{1}{h_{i+1}}\Q^{(\underline{0}^1)}_{\theta,\lambda,T-s_{i+1}}\left[\un_{\{\bm{S}_1<h_{i+1}\}}G_{i+1}\Big(\big(N^{\bm{\xi}_1}_s\big)_{s\in[\bm{S}_1,T-s_{i+1}]}\Big)\right] \\ & =\Q^{(\underline{0}_{\lstar})}_{\theta,\lambda,T-s_{l}}\left(\Spines_{T-s_l}\in\prod_{i=l+1}^{l+\lstar}\mathcal{E}_{i,l+1}\cap\mathcal{E}^{\star}_i\right)\prod_{i=0}^{l-1}\Q^{((l-i,\lstar))}_{\theta,\lambda,T-s_i}\left(\Spines(\underline{s}_i)\in\prod_{q=i+1}^{l+\lstar}\mathcal{E}_{q,i+1}\right) \\ & \times\prod_{i=0}^{l-1}\frac{\Q^{(\underline{0})}_{\theta,\lambda,T-{s_{i+1}}}\left[G_{i+1}\Big(\big(N_s\big)_{s\in[0,T-{s_{i+1}}]}\Big)\right]}{q^{(\underline{0}^1)}_{\theta,\lambda,T-{s_{i+1}}}}.
\end{align*}
Therefore, using the latter equality with $G_i=F_i$ for the numerator and with $G_i=1$ for the denominator gives
\begin{align*}
    &\frac{\lim_{h_1,,\ldots,h_l\to 0}\frac{1}{h_1\times\cdots\times h_l}\Q^{(\underl)}_{\theta,\lambda,T}\left[\un_{\{\bm{S}_i\in(s_i,s_i+h_i)\;\forall\; 1\leq i\leq l,\;\Spines(\underline{s})\in\prod_{i=1}^{l+\lstar}\mathcal{E}_i\}}\prod_{i=1}^lF_i\Big(\big(N^{\bm{\xi}_i}_s\big)_{s\in[\bm{S}_i,T]}\Big)\right]}{\lim_{h_1,,\ldots,h_l\to 0}\frac{1}{h_1\times\cdots\times h_l}\Q^{(\underl)}_{\theta,\lambda,T}\left(\bm{S}_i\in(s_i,s_i+h_i)\;\forall\; 1\leq i\leq l,\;\Spines(\underline{s})\in\prod_{i=1}^{l+\lstar}\mathcal{E}_i\right)} \\ & =\frac{\Q^{(\underline{0}_{\lstar})}_{\theta,\lambda,T-s_{l}}\left(\Spines_{T-s_l}\in\prod_{i=l+1}^{l+\lstar}\mathcal{E}_{i,l+1}\cap\mathcal{E}^{\star}_i\right)\prod_{i=0}^{l-1}\Q^{((l-i,\lstar))}_{\theta,\lambda,T-s_i}\left(\Spines(\underline{s}_i)\in\prod_{q=i+1}^{l+\lstar}\mathcal{E}_{q,i+1}\right)}{\Q^{(\underline{0}_{\lstar})}_{\theta,\lambda,T-s_{l}}\left(\Spines_{T-s_l}\in\prod_{i=l+1}^{l+\lstar}\mathcal{E}_{i,l+1}\cap\mathcal{E}^{\star}_i\right)\prod_{i=0}^{l-1}\Q^{((l-i,\lstar))}_{\theta,\lambda,T-s_i}\left(\Spines(\underline{s}_i)\in\prod_{q=i+1}^{l+\lstar}\mathcal{E}_{q,i+1}\right)} \\ & \times\prod_{i=0}^{l-1}\frac{\Q^{(\underline{0})}_{\theta,\lambda,T-{s_{i+1}}}\left[G_{i+1}\Big(\big(N_s\big)_{s\in[0,T-{s_{i+1}}]}\Big)\right]/q^{(\underline{0}^1)}_{\theta,\lambda,T-{s_{i+1}}}}{1/q^{(\underline{0}^1)}_{\theta,\lambda,T-{s_{i+1}}}} \\ & =\prod_{i=0}^{l-1}\Q^{(\underline{0})}_{\theta,\lambda,T-{s_{i+1}}}\left[G_{i+1}\Big(\big(N_s\big)_{s\in[0,T-{s_{i+1}}]}\Big)\right],
\end{align*}
which is exactly what we wanted to prove and this concludes the proof of the lemma.
\end{proof}

The next lemma provides a description of the Galton-Watson tree together with the $l+\lstar$ spines under the probability measure $\Q^{(\underl)}_{\theta,\lambda,T}$.

\begin{lemm}[Galton-Watson process with $l+\lstar$ spines under $\Q^{(\underline{l})}_{\theta,\lambda,T}$]\label{DescriptionQ} 
Under the probability measure $\Q^{(\underline{l})}_{\theta,\lambda,T}$, the Galton-Watson tree with $l+l^{\star}$ spines evolves as follows:
\begin{enumerate}
    \item\label{Rate1} The process starts at time $0$ with one particle carrying the $l+\lstar$ spines, that is $N_0=1$ and $\bm{\xi}_i(0)=\varnothing$ for any $1\leq i\leq l+\lstar$ and satisfies a branching Markov property.
    \item\label{Rate2} \textbf{Particles carrying no spines.}
    Any particle $z$, which is alive at time $t$ and carries no spines, behaves independently of the remainder of the process and undergoes branching into $\ell$ offspring that carry no spines at rate
    \begin{align}\label{RateOffSpine00}
        r\E\left[p_{\theta,\lambda}(T-t)^{L-1}\right]\frac{p_{\theta,\lambda}(T-t)^{\ell}p_{\ell}}{\E\left[p_{\theta,\lambda}(T-t)^L\right]}
    \end{align}
    \item \textbf{Particles carrying at least one spine .}\label{Rate3} A particle $z$ carrying $0\leq j\leq k$ stopped-spines and $0\leq j^{\star}\leq\kstar$ $\star$-spines with $2\leq j+j^{\star}\leq k+\kstar$ at time $t$ branches into $\ell$ offspring, and the $j+j^{\star}$ split into $g\in\{2,\ldots,j+j^{\star}\}$ groups composed of respectively $a_1,\ldots,a_g\geq 0$ stopped-spines and $a^{\star}_1,\ldots,a^{\star}_g\geq 0$ $\star$-spines (that is groups of size $a_1+a^{\star}_1,\ldots,a_g+a^{\star}_g\geq 1$) with $\sum_{i=1}^ga_i=j$ and $\sum_{i=1}^ga^{\star}_i=j^{\star}$ at rate
    \begin{align}
    &\frac{j!\;j^{\star}!\;r\ell^{(g)}\E\left[L^{(g)}p_{\theta,\lambda}(T-t)^{L-g}\right]}{\prod_{i=1}^ga_ia^{\star}_i\prod_{q=1,q^{\star}=1}^{j,j^{\star}}h_{q,q^{\star}}}\frac{\prod_{i=1}^gq^{(\underline{b}_i)}_{\theta,\lambda}(T-t)}{q^{(\underline{j})}_{\theta,\lambda}(T-t)}\frac{p_{\theta,\lambda}(T-t)^{\ell-g}p_{\ell}}{\E\left[L^{(g)}p_{\theta,\lambda}(T-t)^{L-g}\right]},
    \end{align}
    where $h_{q,q^{\star}}:=|\{1\leq i\leq g;\; (a_i,a^{\star}_i)=(q,q^{\star})\}|$ and $\underline{b}_i=(a_i,a^{\star}_i)$.
\end{enumerate}
\end{lemm}

The proof Lemma \ref{DescriptionQ} requires several intermediate results. Point \ref{Rate1}. comes from Lemma \ref{LemmaMarkovBranching}, while Point \ref{Rate2}. is a consequence of Lemma \ref{OffSpine00} and point \ref{Rate3}. follows from \eqref{Rate3proof}.

The next lemma focuses on "off-spines individuals" at time $t$, that is individuals that do not carry any spine at time $t$.

\begin{lemm}\label{OffSpine00}
Let $(\ell_u)_{u\in\mathcal{U}}$ be a collection of elements of $\N$ and $(h_u)_{u\in\mathcal{U}}$ be a collection of numbers such that $h_u\in(0,T-t)$. For any $u\in\mathcal{N}_t$, let $d_u$ be the death time of $u$. We have 
\begin{align*}
    \Q^{(\underline{l})}_{\theta,\lambda,T}\left[\prod_{u\in\mathcal{N}_t;\;\underline{K}^u_t=\underline{0}}\un_{\{d_u\in(t,t+h_u),\; L_u=\ell_u\}}\bigg|\mathcal{F}^{(\underline{k})}_t\right]=\prod_{u\in\mathcal{N}_t;\;\underline{K}^u_t=\underline{0}}\Big(rp_{\ell_u}\E\Big[e^{-\theta\int_0^{T-t}N_s\mathrm{d}s}\lambda^{N_{T-t}}\Big]^{\ell_u-1}\varepsilon(h_u)\Big),
\end{align*}
where $\varepsilon(\cdot)$ is a deterministic positive function such that $\lim_{h\to\infty}\frac{\varepsilon(h)}{h}=1$.
\end{lemm}
\begin{proof}
Thanks to the branching Markov property in Lemma \ref{LemmaMarkovBranching}
\begin{align*}
    &\Q^{(\underline{l})}_{\theta,\lambda,T}\left[\prod_{u\in\mathcal{N}_t;\;\underline{K}^u_t=\underline{0}}\un_{\{d_u\in(t,t+h_u),\; L_u=\ell_u\}}\bigg|\mathcal{F}^{(\underline{l})}_t\right]=\prod_{u\in\mathcal{N}_t;\;\underline{K}^u_t=\underline{0}}\Q^{(\underline{0})}_{\theta,\lambda,T-t}\big(d_{\varnothing}<h_u,\; L_{\varnothing}=\ell_u\big).
\end{align*}
By definition, we have
\begin{align*}
    \Q^{(\underline{0})}_{\theta,\lambda,T-t}\big(d_{\varnothing}<h_u,\; L_{\varnothing}=\ell_u\big)=\frac{\E\Big[\un_{\{d_{\varnothing}<h_u,\; L_{\varnothing}=\ell_u\}}e^{-\theta\int_0^{T-t} N_s\mathrm{d}s}\lambda^{N_{T-t}}\Big]}{\E\Big[e^{-\theta\int_0^{T-t} N_s\mathrm{d}s}\lambda^{N_{T-t}}\Big]}.
\end{align*}
Thanks to the stong branching Markov property under $\P$, on can see that
\begin{align*}
    &\E\Big[\un_{\{d_{\varnothing}<h_u,\; L_{\varnothing}=\ell_u\}}e^{-\theta\int_0^{T-t} N_s\mathrm{d}s}\lambda^{N_{T-t}}\Big|\mathcal{F}_{d_{\varnothing}}\Big] \\ & =\un_{\{d_{\varnothing}<h_u,\; L_{\varnothing}=\ell_u\}}e^{-\theta d_{\varnothing}}\E\Big[\prod_{v\in\mathcal{N}_{d_{\varnothing}}}e^{-\theta\int_{d_{\varnothing}}^{T-t} N^{v}_s\mathrm{d}s}\lambda^{N_{T-t}^{v}}\Big|\mathcal{F}_{d_{\varnothing}}\Big] \\ & =\un_{\{d_{\varnothing}<h_u,\; L_{\varnothing}=\ell_u\}}e^{-\theta d_{\varnothing}}\E\Big[e^{-\theta\int_0^{T-t-w} N_s\mathrm{d}s}\lambda^{N_{T-t-w}}\Big]^{L_{\varnothing}}\Big|_{w=d_{\varnothing}},
\end{align*}
where we have used the natural decomposition $N_s=\sum_{v=1}^{\ell_u} N^{v}_{s-d_{\varnothing}}$,  under the event $\{d_{\varnothing}<h_u,\; L_{\varnothing}=\ell_u\}$. Hence
\begin{align*}
    &\E\Big[\un_{\{d_{\varnothing}<h_u,\; L_{\varnothing}=\ell_u\}}e^{-\theta\int_0^{T-t} N_s\mathrm{d}s}\lambda^{N_{T-t}}\Big] \\ & =\E\Big[\un_{\{d_{\varnothing}<h_u,\; L_{\varnothing}=\ell_u\}}e^{-\theta d_{\varnothing}}\E\Big[e^{-\theta\int_0^{T-t-w} N_s\mathrm{d}s}\lambda^{N_{T-t-w}}\Big]^{\ell_u}\Big|_{w=d_{\varnothing}}\Big].
\end{align*}
For $p_{\ell_u}>0$, define
\begin{align*}
    \varepsilon(h):=\frac{\E\Big[\un_{\{d_{\varnothing}<h,\; L_{\varnothing}=\ell_u\}}e^{-\theta d_{\varnothing}}\E\Big[e^{-\theta\int_0^{T-t-w} N_s\mathrm{d}s}\lambda^{N_{T-t-w}}\Big]^{\ell_u}\Big|_{w=d_{\varnothing}}\Big]}{rp_{\ell_u}\E\Big[e^{-\theta\int_0^{T-t} N_s\mathrm{d}s}\lambda^{N_{T-t}}\Big]^{\ell_u}}.
\end{align*}
We have just proved that 
\begin{align*}
    \Q^{(\underline{l})}_{\theta,\lambda,T}\left[\prod_{u\in\mathcal{N}_t;\;\underline{K}^u_t=\underline{0}}\un_{\{d_u\in(t,t+h_u),\; L_u=\ell_u\}}\bigg|\mathcal{F}^{(\underline{k})}_t\right]=\prod_{u\in\mathcal{N}_t;\;\underline{K}^u_t=\underline{0}}\Big(rp_{\ell_u}\E\Big[e^{-\theta\int_0^{T-t} N_s\mathrm{d}s}\lambda^{N_{T-t}}\Big]^{\ell_u-1}\varepsilon(h_u)\Big).
\end{align*}
In order to complete our argument, we require  to show that $\lim_{h\to\infty}\frac{\varepsilon(h)}{h}=1$. First note that
\begin{align*}
    \varepsilon(h)\geq e^{-\theta h}\frac{\E\Big[\un_{\{d_{\varnothing}<h,\; L_{\varnothing}=\ell_u\}}\E\Big[e^{-\theta\int_0^{T-t-h} N_s\mathrm{d}s}\lambda^{N_{T-t-w}}\Big]^{\ell_u}\Big|_{w=d_{\varnothing}}\Big]}{rp_{\ell_u}\E\Big[e^{-\theta\int_0^{T-t} N_s\mathrm{d}s}\lambda^{N_{T-t}}\Big]^{\ell_u}},
\end{align*}
and
\begin{align*}
    \varepsilon(h)\leq\frac{\E\Big[\un_{\{d_{\varnothing}<h,\; L_{\varnothing}=\ell_u\}}\E\Big[e^{-\theta\int_0^{T-t} N_s\mathrm{d}s}\lambda^{N_{T-t-w}}\Big]^{\ell_u}\Big|_{w=d_{\varnothing}}\Big]}{rp_{\ell_u}\E\Big[e^{-\theta\int_0^{T-t} N_s\mathrm{d}s}\lambda^{N_{T-t}}\Big]^{\ell_u}}.
\end{align*}
By definition of the Galton-Watson process $N$, there exists $\delta_{T-t}>0$ such that for any $w\in(0,\delta_{T-t})$, $N_{T-t-w}=N_{T-t}$. In particular, for any $h\in(0,\delta_{T-t})$, we have
\begin{align*}
    \frac{e^{-\theta h}\E\Big[e^{-\theta\int_0^{T-t-h} N_s\mathrm{d}s}\lambda^{N_{T-t}}\Big]^{\ell_u}}{rp_{\ell_u}\E\Big[e^{-\theta\int_0^{T-t} N_s\mathrm{d}s}\lambda^{N_{T-t}}\Big]^{\ell_u}}\P\big(d_{\varnothing}<h,\; L_{\varnothing}=\ell_u\big)\leq\varepsilon(h)\leq\frac{1}{rp_{\ell_u}}\P\big(d_{\varnothing}<h,\; L_{\varnothing}=\ell_u\big).
\end{align*}
Moreover, $\P(d_{\varnothing}<h,\; L_{\varnothing}=\ell_u)=(1-e^{-rh})p_{\ell_u}$, thus giving $\lim_{h\to 0}\frac{1}{h}\P(d_{\varnothing}<h,\; L_{\varnothing}=\ell_u)=rp_{\ell_u}$. Thanks to the dominated convergence theorem, $\lim_{h\to 0}\E[e^{-\theta\int_0^{T-t-h} N_s\mathrm{d}s}\lambda^{N_{T-t}}]^{\ell_u}=\E[e^{-\theta\int_0^{T-t} N_s\mathrm{d}s}\lambda^{N_{T-t}}]^{\ell_u}$, thus proving that $\lim_{h\to 0}\frac{\varepsilon(h)}{h}=1$.
\end{proof}

The next collection of results concerns the genealogy of the spines. Let us first give a formula for the tail probability of the the first split time $\bm{\tau}_1$ under $\Q_{\theta,\lambda,T}^{(\underline{l})}$.

Let $t\in[0,T]$. For any $u\in\mathbfcal{N}_t$ and any $s\in[t,T]$, denote by $N^{(u,j)}_s$ the contribution of the $j$-th child of $u$ to $N_s$ with $1\leq j\leq L_u$. In particular, $\sum_{j=1}^{L_u}N^{(u,j)}_s=N^u$. Introduce
\begin{align}
    C_{\theta,\lambda,T,t}:=\E\left[\sum_{z\in\mathcal{N}_t}\prod_{u<z}\prod_{z\in\mathcal{C}^u\setminus\{\bm{\rho}^u_1\}}e^{-\theta\int_{b_u}^TN^{(u,j)}_s\mathrm{d}s}\lambda^{N^{(u,i)}_T}\right].
\end{align}

\begin{lemm}[Tail probability of $\bm{\tau}_1$ under $\Q_{\theta,\lambda,T}^{(\underline{l})}$]\label{TailProba}
For any $t\in(0,T)$
\begin{align*}
    \Q_{\theta,\lambda,T}^{(\underline{l})}\big(\bm{\tau}_1>t\big)=e^{-\theta t}C_{\theta,\lambda,t,T}\frac{q_{\theta,\lambda}(T-t)}{q_{\theta,\lambda}(T)}.
\end{align*}
\end{lemm}
\begin{proof}
From the definition of $\Q_{\psi,\rho,T}^{(\underline{l})}$, we have that $\Q_{\theta,\lambda,T}^{(\underline{l})}(\bm{\tau}_1>t)$ is equal to
\begin{align*}
    \frac{1}{\E\Big[e^{-\psi\int_0^TN_s\mathrm{d}s}\lambda^{N_T}I_{\underl,T}\Big]}\E^{(\underl)}\Bigg[&e^{-\psi\int_0^TN_s\mathrm{d}s}\lambda^{N_T}
    \un_{\{\bm{\tau}_1>t,\;\Spines_T\in\mathcal{V}_{\underl}\}}\left(\prod_{i=1}^l\un_{\mathcal{A}_{i,T}}\frac{e^{\alpha \bm{S}_i}}{\alpha}\prod_{z<\bm{\xi}_i}L_z\right) \\ & \times\prod_{i=l+1}^{l+\lstar}\un_{\{\bm{\xi}_{i}(T)\in\mathcal{N}_T\}}\prod_{z<\bm{\xi}_{i}(T)}L_z\Bigg].
\end{align*}
Note that $\bm{\tau}_1>t$ if and only $\bm{S}_i>t$ and $\xi_1(t)=\xi_{i}(t)=\xi_{i}(t)$ for any $1\leq i\leq l$ and any $l+1\leq i\leq l+\lstar$, which is actually equivalent to $\xi_1(s)=\xi_{i}(s)$ for any $1\leq i\leq l$, any $l+1\leq i\leq l+\lstar$ and any $s\in[0,t]$. In particular
\begin{align*}
    \prod_{i=1}^l\prod_{z<\bm{\xi}_i}L_z=\prod_{z<\bm{\xi}_1(t)}(L_z)^l\prod_{i=1}^l\prod_{\bm{\xi}_i(t)\leq z<\bm{\xi}_i}L_z,
\end{align*}
and
\begin{align*}
    \prod_{i=l+1}^{l+\lstar}\prod_{z<\bm{\xi}_{i}(T)}L_z=\prod_{z<\bm{\xi}_1(t)}(L_z)^{\lstar}\prod_{i=l+1}^{l+\lstar}\prod_{\bm{\xi}_{i}(t)\leq z<\bm{\xi}_{i}(T)}L_z.
\end{align*}
Recall that $N^{\bm{\xi}_1(t)}_T$ denote the contribution from $\bm{\xi}_1(t)$ to $N_T$. One can see that on the event $\{\bm{\tau}_1>t\}$
\begin{align*}
    N_T=N^{\bm{\xi}_1(t)}_T+\sum_{u<\bm{\xi}_1(t)}\;\sum_{z\in\mathcal{C}^u\setminus\{\bm{\rho}^u_1\}}N^z_T.
\end{align*}
Indeed, the population at time $T$ is made up of the contribution from $\xi_1(t)$ (corresponding to the term $N^{\bm{\xi}_1(t)}_T$ in the formula) and of the contribution from particles born off the spine $\bm{\xi}_1$ (corresponding to the term $\sum_{u<\bm{\xi}_1(t)}\;\sum_{z\in\mathcal{C}^u\setminus\{\bm{\rho}^u_1\}}N^z_T$ in the formula). Similarly
\begin{align*}
    \int_0^TN_s\mathrm{d}s=t+\int_t^TN_s^{\bm{\xi}_1(t)}\mathrm{d}s+\sum_{u<\bm{\xi}_1(t)}\;\sum_{z\in\mathcal{C}^u\setminus\{\bm{\rho}^u_1\}}\int_{b_u}^TN^z_s\mathrm{d}s.
\end{align*}
Indeed, $\int_0^TN_s\mathrm{d}s$ is made up of contribution from ancestor along the spine $\bm{\xi}_1$ before time $t$ (which corresponds to $t$ in the formula), of the contribution of descendants on the spine $\bm{\xi}_1$ after time $t$ (which corresponds to $\int_t^TN_s^{\bm{\xi}_1(t)}\mathrm{d}s$ in the formula) and of the contribution from particles born off the spine $\bm{\xi}_1$ (which corresponds to $\sum_{u<\bm{\xi}_1(t)}\;\sum_{z\in\mathcal{C}^u\setminus\{\bm{\rho}^u_1\}}\int_{b_u}^tN^z_s\mathrm{d}s$ in the formula). 

Hence
\begin{align*}
    \E^{(\underl)}\Bigg[e^{-\theta\int_0^TN_s\mathrm{d}s}\lambda^{N_T}
    \un_{\{\bm{\tau}_1>t,\;\Spines_T\in\mathcal{V}_{\underl}\}}\left(\prod_{i=1}^l\un_{\mathcal{A}_{i,T}}\frac{e^{\alpha \bm{S}_i}}{\alpha}\prod_{z<\bm{\xi}_i}L_z\right)\prod_{i=l+1}^{l+\lstar}\un_{\{\bm{\xi}_{i}(T)\in\mathcal{N}_T\}}\prod_{z<\bm{\xi}_{i}(T)}L_z\Bigg]
\end{align*}
is equal to
\begin{align*}
    e^{-\theta t}\E^{(\underl)}\Bigg[&\prod_{u<\bm{\xi}_1(t)}(L_u)^{l+\lstar}\prod_{z\in\mathcal{C}^u\setminus\{\bm{\rho}^u_1\}}e^{-\theta\int_{b_u}^TN^z_s\mathrm{d}s}\lambda^{N^z_T}\un_{\{\bm{\tau}_1>t\}}\un_{\{\bm{\xi}_T\in\mathcal{V}_{\underl}\}}e^{-\theta\int_t^TN_s^{\bm{\xi}_1(t)}\mathrm{d}s}\lambda^{N^{\bm{\xi}_1(t)}_T} \\ & \times\bigg(\prod_{i=1}^l\un_{\{t<\bm{S}_i<T,\;\bm{\xi}_i\in\mathcal{N}_{\bm{S}_i}\}}\frac{e^{\alpha \bm{S}_i}}{\alpha}\prod_{\bm{\xi}_i(t)\leq z<\bm{\xi}_i}L_z\bigg)\prod_{i=l+1}^{l+\lstar}\un_{\{\bm{\xi}_{i}(T)\in\mathcal{N}_T\}}\prod_{\bm{\xi}_{i}(t)\leq z<\bm{\xi}_{i}(T)}L_z\Bigg],
\end{align*}
which, by the branching Markov property under $\P^{(\underl)}$ is equal to
\begin{align*}
    e^{-\theta t}C_{\theta,\lambda,t,T}\E^{(\underl)}\Bigg[e^{-\theta\int_0^{T-t}N_s\mathrm{d}s}\lambda^{N_{T-t}}\un_{\{\Spines_{T-t}\in\mathcal{V}_{\underl}\}}\left(\prod_{i=1}^l\un_{\mathcal{A}_{i,T-t}}\frac{e^{\alpha \bm{S}_i}}{\alpha}\prod_{z<\bm{\xi}_i}L_z\right)\prod_{i=l+1}^{l+\lstar}&\un_{\{\bm{\xi}_i(T-t)\in\mathcal{N}_{T-t}\}} \\ & \times\prod_{z<\bm{\xi}_{i}(T-t)}L_z\Bigg].
\end{align*}
Note that
\begin{align*}
    &\E^{(\underl)}\Bigg[e^{-\theta\int_0^{T-t}N_s\mathrm{d}s}\lambda^{N_{T-t}}\un_{\{\Spines_{T-t}\in\mathcal{V}_{\underl}\}}\left(\prod_{i=1}^l\un_{\mathcal{A}_{i,T-t}}\frac{e^{\alpha \bm{S}_i}}{\alpha}\prod_{z<\bm{\xi}_i}L_z\right)\prod_{i=l+1}^{l+\lstar}\un_{\{\bm{\xi}_{i^{\star(T-t)}}\in\mathcal{N}_{T-t}\}}\prod_{z<\bm{\xi}_{i}(T-t)}L_z\Bigg] \\ & =\E\left[e^{-\theta\int_0^{T-t}N_s\mathrm{d}s}\lambda^{N_{T-t}}I_{\underl,T-t}\right],
\end{align*}
so we have just proved that
\begin{align*}
    \Q_{\theta,\lambda,T}^{(\underline{l})}\big(\bm{\tau}_1>t\big)=e^{-\theta t}C_{\theta,\lambda,t,T}\frac{\E\Big[e^{-\theta\int_0^{T-t}N_s\mathrm{d}s}\lambda^{N_{T-t}}I_{\underl,T-t}\Big]}{\E\Big[e^{-\theta\int_0^TN_s\mathrm{d}s}\lambda^{N_T}I_{\underl,T}\Big]}=e^{-\theta t}C_{\theta,\lambda,t,T}\frac{q_{\theta,\lambda}(T-t)}{q_{\theta,\lambda}(T)},
\end{align*}
which yields the result.
\end{proof}

One can obtain a slightly more convenient expression of $e^{-\theta t}C_{\theta,\lambda,T,t}$.

\begin{lemm}\label{CRatio}
We have
\begin{align*}
    e^{-\theta t}C_{\theta,\lambda,T,t}=\frac{q_{\theta,\lambda}(T)}{q_{\psi,\lambda}(T-t)}.
\end{align*}
\end{lemm}
Combining Lemma \ref{TailProba} with Lemma \ref{CRatio} yields
\begin{align}\label{TailBis}
    \Q_{\rho,\lambda,T}^{(\underline{l})}\big(\bm{\tau}_1>t\big)=\frac{q_{\theta,\lambda}(T)}{q_{(\theta,\lambda}(T-t)}\frac{q^{(\underl)}_{\theta,\lambda}(T-t)}{q^{(\underl)}_{\theta,\lambda}(T)}.
\end{align}

\begin{proof}[Proof of Lemma \ref{CRatio}]
We consider the case of a single $\star$-spine. By definition
\begin{align*}
    q_{\theta,\lambda}(T)=\E^{(\underline{0}_1)}\left[e^{-\theta\int_0^TN_s\mathrm{d}s}\lambda^{N_T}\un_{\{\bm{\xi}_1(T)\in\mathcal{N}_T\}}\prod_{z<\bm{\xi}_1(T)}L_z\right],
\end{align*}
Similarly as in the proof of Lemma \ref{TailProba}, we have
\begin{align*}
    N_T=N^{\bm{\xi}_1(t)}_T+\sum_{u<\bm{\xi}_1(t)}\;\sum_{z\in\mathcal{C}^u\setminus\{\bm{\rho}^u_1\}}N^z_T\;\textrm{ and }\int_0^TN_s\mathrm{d}s=t+\int_t^TN_s^{\bm{\xi}_1(t)}\mathrm{d}s+\sum_{u<\bm{\xi}_1(t)}\;\sum_{z\in\mathcal{C}^u\setminus\{\bm{\rho}^u_1\}}\int_{b_u}^TN^z_s\mathrm{d}s.
\end{align*} 
Hence
\begin{align*}
    e^{\theta t}\E^{(\underline{0}_1)}\left[e^{-\theta\int_0^TN_s\mathrm{d}s}\lambda^{N_T}\un_{\{\bm{\xi}_1(T)\in\mathcal{N}_T\}}\prod_{z<\bm{\xi}_1(T)}L_z\right]
\end{align*}
is equal to
\begin{align*}
    \E^{(\underline{0}_1)}\Bigg[\prod_{u<\bm{\xi}_1(t)}L_u\prod_{z\in\mathcal{C}^u\setminus\{\bm{\rho}^u_1\}}e^{-\theta \int_{b_u}^TN^z_s\mathrm{d}s}\lambda^{N^z_T}e^{-\theta\int_t^TN_s^{\bm{\xi}_1(t)}\mathrm{d}s}\lambda^{N^{\bm{\xi}_1(t)}_T}\un_{\{\bm{\xi}_1(T)\in\mathcal{N}_T\}}\prod_{\bm{\xi}_1(t)\leq z<\bm{\xi}_1(T)}L_z\Bigg],
\end{align*}
which, thanks to the branching Markov property under $\P^{(\underline{0}_1)}$, is nothing but
\begin{align*}
    &\E^{(\underline{0}_1)}\left[\prod_{u<\bm{\xi}_1(t)}\un_{\{\bm{\xi}_1(t)\in\mathcal{N}_t\}}L_u\prod_{z\in\mathcal{C}^u\setminus\{\bm{\rho}^u_1\}}e^{-\theta\int_{b_u}^TN^{(u,j)}_s\mathrm{d}s}\lambda^{N^{(u,j)}_T}\right] \\ & \times\E^{(\underline{0}_1)}\left[e^{-\theta\int_0^{T-t}N_s\mathrm{d}s}\lambda^{N_{T-t}}\un_{\{\bm{\xi}_1(T-t)\in\mathcal{N}_{T-t}\}}\prod_{z<\bm{\xi}_1(T-t)}L_z\right].
\end{align*}
Moreover, by definition of $\P^{(\underline{0}_1)}$, we have
\begin{align*}
    \E^{(\underline{0}_1)}\left[\prod_{u<\bm{\xi}_1(t)}\un_{\{\bm{\xi}_1(t)\in\mathcal{N}_t\}}L_u\prod_{z\in\mathcal{C}^u\setminus\{\bm{\rho}^u_1\}}e^{-\theta\int_{b_u}^TN^{(u,j)}_s\mathrm{d}s}\lambda^{N^{(u,j)}_T}\right]=C_{\theta,\lambda,t,T},
\end{align*}
and
\begin{align*}
    \E^{(\underline{0}_1)}\left[e^{-\theta\int_0^{T-t}N_s\mathrm{d}s}\lambda^{N_{T-t}}\un_{\{\bm{\xi}_1(T-t)\in\mathcal{N}_{T-t}\}}\prod_{z<\bm{\xi}_1(T-t)}L_z\right]=q_{T-t}(\psi,\rho).
\end{align*}
Therefore, we have just proved that $e^{\theta t}q_{\theta,\lambda}(T)=C_{\theta,\lambda,t,T}\times q_{T-t}(\psi,\rho)$ and this yields the result.
\end{proof}

The next lemma allows to describe precisely what happens at the first split of the spines. Before that, we need to introduce further definitions. Let $E$ be a subset of $[l+\lstar]$, and denote by the $e$ the cardinality of the $E\cap[l]$, and by $e^{\star}$ the cardinality of $E\cap[l+\lstar]\setminus[l]$. If $e\geq 1$, we rewrite $E=\{q_1,\ldots,q_e,q_{e+1},\ldots,q_{e+e^{\star}}\}$, with $q_i\in E\cap[l]$ for any $1\leq i\leq e$ and $q_i\in E\cap[l+\lstar]\setminus[l]$ for any $e+1\leq i\leq e+e^{\star}$. 

Let $\underline{s}=(s_1,\ldots,s_l)\in(0,T)^l$. If $e\geq 1$, then define $\underline{s}_E:=(s_{q_1},\ldots,s_{q_e})\in(0,T)^e$.  Let $\underline{e}=(e,e^{\star})$ and introduce
\begin{align}\label{ModifiedN}
    N_{T}(\underline{s}_E,E):=\sum_{\underu\in\mathcal{V}_{\underline{e}}}\left(\prod_{i=1}^{e}\un_{\{u_i\in\mathcal{N}_{s_{q_i}}\}}\right)\prod_{i=e+1}^{e+e^{\star}}\un_{\{u_i\in\mathcal{N}_T\}}.
\end{align}
If $qe=0$, then $s_E=\emptyset$ and we have
\begin{align}\label{ModifiedNBis}
    N_T(\emptyset,E):=\sum_{\underu\in\mathcal{V}_{\underline{0}_{e^{\star}}}}\prod_{i=1}^{e^{\star}}\un_{\{u_i\in\mathcal{N}_T\}}.
\end{align}

We can state our next result. Let $2\leq g\leq l+\lstar$ and let $\beta=(B_1,\ldots,B_g)$ be a partition of $[l+\lstar]$ such that $|\beta|=g$, with bocks composed of respectively $a_1,\ldots,a_g\geq 0$ elements of $\{1,\ldots,l\}$ and $a^{\star}_1,\ldots,a^{\star}_g\geq 0$ elements of $\{l+1,\ldots,l+\lstar\}$, that is block of size $a_1+a^{\star}_1,\ldots,a_g+a^{\star}_g\geq 1$.

\begin{lemm}[Joint law of the first split and the stopping times under $\Q_{\theta,\lambda,T}^{(\underline{l})}$]\label{FirstBranching}
Let $t\in(0,T)$ and $s_1,\ldots,s_l\in(t,T)$.  Let $\underline{s}_{B_q}=(s_i;\; i\in B_q)$ and $\underline{s}_{B_q}-t=(s_i-t;\; i\in B_q)$. If $L_{\bm{\tau}_1}$ denotes the number of offspring at time $\bm{\tau}_1$, then for any $\ell\geq g$
    \begin{align*}
        &\Q_{\theta,\lambda,T}^{(\underline{l})}\big(\bm{S}_1\in\mathrm{d}s_1,\ldots,\bm{S}_l\in\mathrm{d}s_l,\;\bm{\tau}_1\in\mathrm{d}t,\;\mathbfcal{P}_1=\beta,\; L_{\bm{\tau}_1}=\ell\big) \\ & =r\ell^{(g)}p_{\ell}\frac{q_{\theta,\lambda}(T)}{q^{(\underl)}_{\theta,\lambda}(T)}\frac{p_{\theta,\lambda}(T-t)^{\ell-g}}{q_{\theta,\lambda}(T-t)}\mathrm{d}t\left(\prod_{i=1}^l\mathrm{d}s_i\right)\prod_{q=1}^g\E\Big[e^{-\theta\int_0^{T-t}N_s\mathrm{d}s}\lambda^{N_{T-t}}N_{T-t}(\underline{s}_{B_q}-t,B_q)\Big].
    \end{align*}
\end{lemm} 

By summing over all the possible values of $L_{\bm{\tau_1}}$, one can deduce from Lemma \ref{FirstBranching} that
\begin{align}\label{LawFirstSplit}
    &\Q_{\theta,\lambda,T}^{(\underline{l})}\big(\bm{S}_1\in\mathrm{d}s_1,\ldots,\bm{S}_l\in\mathrm{d}s_l,\;\bm{\tau}_1\in\mathrm{d}t,\;\mathbfcal{P}_1=\beta\big)\nonumber \\ & =r\frac{q_{\theta,\lambda}(T)}{q^{(\underl)}_{\theta,\lambda}(T)}\frac{G^{(g)}\big(p_{\theta,\lambda}(T-t)\big)}{q_{\theta,\lambda}(T-t)}\mathrm{d}t\left(\prod_{i=1}^l\mathrm{d}s_i\right)\prod_{q=1}^g\E\Big[e^{-\theta\int_0^{T-t}N_s\mathrm{d}s}\lambda^{N_{T-t}}N_{T-t}(\underline{s}_{B_q}-t,B_q)\Big],
\end{align}
and by integrating in $s_1,\ldots,s_l$ on $(t,T)$ and rearranging the terms in the product, one can get
\begin{align}\label{LawFirstSplitBis}
    \Q_{\psi,\rho,T}^{(\underline{l})}\big(\bm{\tau}_1\in\mathrm{d}t,\;\mathbfcal{P}_1=\beta\big)=\frac{rq_{\theta,\lambda}(T)}{q_{\theta,\lambda}(T-t)}G^{(g)}\big(p_{\theta,\lambda}(T-t)\big)\mathrm{d}t\frac{\prod_{q=1}^gq^{(\underline{b}_q)}_{\theta,\lambda}(T-t)}{q^{(\underl)}_{\theta,\lambda}(T)},
\end{align}
where $\underline{b}_q=(a_q,a^{\star}_q)$.

If now $\mathcal{C}^{(\underline{l})}_{g,\underline{b}}$ is the event that the $l+l^{\star}$ split into $2\leq g\leq l+\lstar$ groups composed of respectively $a_1,\ldots,a_g\geq 0$ stopped-spines and $a^{\star}_1,\ldots,a^{\star}_g\geq 0$ $\star$-spines, that is groups of size $a_1+a^{\star}_1,\ldots,a_g+a^{\star}_g\geq 1$, with $\sum_{i=1}^ga_i=l$ and $\sum_{i=1}^ga^{\star}_i=l^{\star}$, then by summing over all the possible partitions $\beta$ in the latter formula, one can obtain
\begin{align*}
    &\Q_{\theta,\lambda,T}^{(\underline{l})}\Big(\bm{\tau}_1\in\mathrm{d}t,\mathcal{C}^{(\underline{l})}_{g,\underline{b}},\; L_{\bm{\tau}_1}=\ell\Big) \\ & =\frac{l!\;\lstar!\;r\ell^{(g)}p_{\ell}\;p_{\theta,\lambda}(T-t)^{\ell-g}}{\prod_{i=1}^ga_ia^{\star}_i\prod_{q=1,q^{\star}=1}^{l,\lstar}h_{q,q^{\star}}}\frac{q_{\theta,\lambda}(T)}{q_{\theta,\lambda}(T-t)}\mathrm{d}t\frac{\prod_{i=1}^gq^{(\underline{b}_i)}_{\theta,\lambda}(T-t)}{q^{(\underl)}_{\theta,\lambda}(T)},
\end{align*}
where $h_{q,q^{\star}}=|\{1\leq i\leq g;\; (a_i,a^{\star}_i)=(q,q^{\star})\}|$. Combining the latter formula with  Lemma \ref{TailProba} yields
\begin{align}\label{Rate3proof}
    \Q_{\theta,\lambda,T}^{(\underline{l})}\Big(\bm{\tau}_1\in\mathrm{d}t,\;\mathcal{C}^{(\underline{k})}_{g,\underline{b}},\; L_{\bm{\tau}_1}=\ell\big|\bm{\tau}_1>t\Big)=\frac{l!\;\lstar!\;r\ell^{(g)}p_{\ell}\;p_{\theta,\lambda}(T-t)^{\ell-g}}{\prod_{i=1}^ga_ia^{\star}_i\prod_{q=1,q^{\star}=1}^{l,\lstar}h_{q,q^{\star}}}\mathrm{d}t\frac{\prod_{i=1}^gq^{(\underline{b}_i)}_{\theta,\lambda}(T-t)}{q^{(\underl)}_{\theta,\lambda}(T-t)}.
\end{align}

\begin{proof}[Proof of Lemma \ref{FirstBranching}]
Let $h,h_1,\ldots,h_l>0$. By definition
\begin{align*}
    &\Q_{\theta,\lambda,T}^{(\underline{l})}\big(\bm{S}_1\in(s_1,s_1+h_1),\ldots,\bm{S}_l\in(s_l,s_l+h_l),\;\bm{\tau}_1\in(t,t+h),\;\mathbfcal{P}_1=\beta,\; L_{\bm{\tau}_1}=\ell\big) \\ & =\frac{1}{q^{(\underl)}_{\theta,\lambda}(T)}\E^{(\underl)}\Bigg[e^{-\theta\int_0^TN_s\mathrm{d}s}\lambda^{N_T}
    \un_{\{\bm{\tau}_1\in(t,t+h),\;\mathbfcal{P}_1=\beta,\; L_{\bm{\tau}_1}=\ell,\;\Spines_T\in\mathcal{V}_{\underl}\}} \\ & \times\left(\prod_{i=1}^l\un_{\mathcal{A}_{i,T}\cap\{\bm{S}_i\in(s_i,s_i+h_i)\}}\frac{e^{\alpha \bm{S}_i}}{\alpha}\prod_{z<\bm{\xi}_i}L_z\right)\prod_{i=l+1}^{l+\lstar}\un_{\{\bm{\xi}_{i}(T)\in\mathcal{N}_T\}}\prod_{z<\bm{\xi}_{i}(T)}L_z\Bigg].
\end{align*}
As in the proof of Lemma \ref{TailProba}, this is nothing but
\begin{align*}
    \frac{1}{q^{(\underl)}_{\theta,\lambda}(T)}e^{-\theta t}\E^{(\underl)}\Bigg[&\prod_{u<\bm{\xi}_1(t)}(L_u)^{l+\lstar}\prod_{z\in\mathcal{C}^u\setminus\{\bm{\rho}^u_1\}}e^{-\theta \int_{b_u}^TN^z_s\mathrm{d}s}\lambda^{N^z_T}\un_{\{\bm{\tau}_1\in(t,t+h),\;\mathbfcal{P}_1=\beta,\; L_{\bm{\tau}_1}=\ell,\;\Spines_T\in\mathcal{V}_{\underl}\}} \\ & \times e^{-\theta\int_t^TN_s^{\bm{\xi}_1(t)}\mathrm{d}s}\lambda^{N^{\bm{\xi}_1(t)}_T}\un_{\{\bm{\xi}_T\in\mathcal{V}_{\underl}\}}\bigg(\prod_{i=1}^l\un_{\{\bm{S}_i\in(s_i,s_i+h_i),\;\bm{\xi}_i\in\mathcal{N}_{\bm{S}_i}\}}\frac{e^{\alpha \bm{S}_i}}{\alpha}\prod_{\bm{\xi}_i(t)\leq z<\bm{\xi}_i}L_z\bigg) \\ & \times\prod_{i=l+1}^{l+\lstar}\un_{\{\bm{\xi}_{i}(T)\in\mathcal{N}_T\}}\prod_{\bm{\xi}_{i}(t)\leq z<\bm{\xi}_{i}(T)}L_z\Bigg].
\end{align*}
Let $s\in(t,T]$. For $h$ small enough, on the event $\{\bm{\tau}_1\in(t,t+h)\}$, we have $$N_s^{\bm{\xi}_1(t)}=\sum_{v\in\mathcal{C}^{\bm{\xi}_1(t)}_{\mathrm{spines}}}N^v_s+\sum_{v\in\mathcal{C}^{\bm{\xi}_1(t),\mathrm{c}}_{\mathrm{spines}}}N^v_s.$$ Hence
\begin{align*}
    e^{-\theta\int_t^TN_s^{\bm{\xi}_1(t)}\mathrm{d}s}\lambda^{N^{\bm{\xi}_1(t)}_T}=\left(\prod_{v\in\mathcal{C}^{\bm{\xi}_1(t)}_{\mathrm{spines}}}e^{-\theta\int_t^TN_s^v\mathrm{d}s}\lambda^{N^v_T}\right)\prod_{v\in\mathcal{C}^{\bm{\xi}_1(t),\mathrm{c}}_{\mathrm{spines}}}e^{-\theta\int_t^TN_s^v\mathrm{d}s}\lambda^{N^v_T}.
\end{align*}
Besides, on the event $\{\mathbfcal{P}_1=\beta,\; L_{\bm{\tau}_1}=\ell\}$, the cardinal of $\mathcal{C}^{\bm{\xi}_1(t)}_{\mathrm{spines}}$ is equal to $g$ and the cardinal of $\mathcal{C}^{\bm{\xi}_1(t),\mathrm{c}}_{\mathrm{spines}}$, is equal to $\ell-g$. Recall that $B_q$ is the $q$-th block of $\beta$. By definition, $|B_q|=a_q+a^{\star}_q$, $B_q$ contains $a_q$ elements of $[l]$ and $a^{\star}_q$ elements of $[l+\lstar]\setminus[l]$. Let $B_q=\{j_1,\ldots,j_{a_q},j_{a_q+1},\ldots,j_{a_q+a_{q^{\star}}}\}$. The idea is to decompose 
\begin{align*}
    &\un_{\{\bm{\xi}_T\in\mathcal{V}_{\underl}\}}\bigg(\prod_{i=1}^l\un_{\{\bm{S}_i\in(s_i,s_i+h_i),\;\bm{\xi}_i\in\mathcal{N}_{\bm{S}_i}\}}\frac{e^{\alpha \bm{S}_i}}{\alpha}\prod_{\bm{\xi}_i(t)\leq z<\bm{\xi}_i}L_z\bigg)\prod_{i=l+1}^{l+\lstar}\un_{\{\bm{\xi}_{i}(T)\in\mathcal{N}_T\}}\prod_{\bm{\xi}_1(t)\leq z<\bm{\xi}_{i}(T)}L_z
\end{align*}
over the different blocks of the partition $\beta$. Let $\Spines_{B_q}:=(\bm{\xi}_i;\; i\in B_q)$. On the event $\{\mathbfcal{P}_1=\beta\}$, one can see that the latter expression is nothing more than
\begin{align*}
    \prod_{q=1}^g\un_{\{\Spines_{B_q}\in\mathcal{V}_{\underline{b}_q}\}}\left(\underset{i\in[l]}{\prod_{i\in B_q}}\un_{\{\bm{S}_i\in(s_i,s_i+h_i),\;\bm{\xi}_i\in\mathcal{N}_{\bm{S}_i}\}}\frac{e^{\alpha \bm{S}_i}}{\alpha}\prod_{\bm{\xi}_i(t)\leq z<\bm{\xi}_i}L_z\right)\underset{i\in[l+\lstar]\setminus[l]}{\prod_{i\in B_q}}\un_{\{\bm{\xi}_{i}(T)\in\mathcal{N}_T\}}\prod_{\bm{\xi}_{i}(t)\leq z<\bm{\xi}_{i}(T)}L_z.
\end{align*}
Given the information of the Galton-Watson tree and the $l+\lstar$ spines before the first split, on the event $\{\mathbfcal{P}_1=\beta\}$, we have that the $\Spines_{B_1},\ldots,\Spines_{B_q}$ are independent collections of spines under $\P^{(\underl)}$. Hence, thanks to the branching Markov property under $\P^{(\underl)}$, for $h\to 0$
\begin{align*}
    &\Q_{\theta,\lambda,T}^{(\underline{l})}\Big(\bm{S}_1\in(s_1,s_1+h_1),\ldots,\bm{S}_l\in(s_l,s_l+h_l),\;\bm{\tau}_1\in(t,t+h),\;\mathbfcal{P}_1=\beta,\; L_{\bm{\tau}_1}=\ell\Big) \\ & =rh(1+o(1))p_{\ell}\ell^{(g)}\frac{e^{-{\theta t}}C_{\theta,\lambda,t,T}}{q^{(\underl)}_{\theta,\lambda}(T)}p_{\theta,\lambda}(T-t)^{\ell-g} \\ & \times\prod_{q=1}^g\E^{(\underline{b}_q)}\Bigg[e^{-\theta\int_0^{T-t}N_s\mathrm{d}s}\lambda^{N_{T-t}}\un_{\{\Spines_{T-t}\in\mathcal{V}_{\underline{b}_q}\}}\left(\prod_{i=1}^{a_q}\un_{\{\bm{S}_{j_i}\in(s_{j_i},s_{j_i}+h_{j_i}),\;\bm{\xi}_{j_i}(\bm{S}_{j_i}-t)\in\mathcal{N}_{\bm{S}_{j_i}-t}\}}\frac{e^{\alpha \bm{S}_{j_i}}}{\alpha}\prod_{z<\bm{\xi}_{j_i}}L_z\right) \\ & \times\prod_{i=a_q+1}^{a_a+a_{q^{\star}}}\un_{\{\bm{\xi}_{j_{i}}(T-t)\in\mathcal{N}_{T-t}\}}\prod_{z<\bm{\xi}_{j_{i}}(T-t)}L_z\Bigg],
\end{align*}
which, by definition, is nothing but
\begin{align*}
    &rh(1+o(1))p_{\ell}\ell^{(g)}\frac{e^{-{\theta t}}C_{\theta,\lambda,t,T}}{q^{(\underl)}_{\theta,\lambda}(T)}p_{\theta,\lambda}(T-t)^{\ell-g}\\ & \times\prod_{q=1}^g\E^{(\underline{b}_q)}\Bigg[e^{-\theta\int_0^{T-t}N_s\mathrm{d}s}\lambda^{N_{T-t}}\sum_{\underu\in\mathcal{V}_{\underline{b}_q}}\left(\prod_{i=1}^{a_q}\int_{s_{j_i}}^{s_{j_i}+h_{j_i}}\un_{\{u_i\in\mathcal{N}_{s-t}\}}\mathrm{d}s\right)\prod_{i=a_q+1}^{a_a+a_{q^{\star}}}\un_{\{\bm{\xi}_{j_{i}}(T-t)\in\mathcal{N}_{T-t}\}}\Bigg].
\end{align*}
By Fubini–Tonelli theorem, we finally obtain
\begin{align*}
    &\lim_{h,h_1,\ldots,h_l\to 0}\frac{1}{h h_1\cdots h_l}\Q_{\theta,\lambda,T}^{(\underline{l})}\big(\bm{S}_1\in(s_1,s_1+h_1),\ldots,\bm{S}_l\in(s_l,s_l+h_l),\;\bm{\tau}_1\in(t,t+h),\;\mathbfcal{P}_1=\beta,\; L_{\bm{\tau}_1}=\ell\big) \\ & =rp_{\ell}\ell^{(g)}\frac{e^{-{\theta t}}C_{\theta,\lambda,t,T}}{q^{(\underl)}_{\theta,\lambda}(T)}p_{\theta,\lambda}(T-t)^{\ell-g}\\ & \times\prod_{q=1}^g\E^{(\underline{b}_q)}\Bigg[e^{-\theta\int_0^{T-t}N_s\mathrm{d}s}\lambda^{N_{T-t}}\sum_{\underu\in\mathcal{V}_{\underline{b}_q}}\left(\prod_{i=1}^{a_q}\un_{\{u_i\in\mathcal{N}_{s_{j_i-t}}\}}\right)\prod_{i=a_q+1}^{a_a+a_{q^{\star}}}\un_{\{\bm{\xi}_{j_{i}}(T-t)\in\mathcal{N}_{T-t}\}}\Bigg] \\ & =rp_{\ell}\ell^{(g)}\frac{e^{-{\theta t}}C_{\theta,\lambda,t,T}}{q^{(\underl)}_{\theta,\lambda}(T)}p_{\theta,\lambda}(T-t)^{\ell-g}\prod_{q=1}^g\E\Big[e^{-\theta\int_0^{T-t}N_s\mathrm{d}s}\lambda^{N_{T-t}}N_{T-t}(\underline{s}_{B_q}-t,B_q)\Big],
\end{align*}
and the proof is completed.

\subsection{Proof of Proposition \ref{ThLawGen1}}\label{ProofOfProp}

In this section, we prove our crucial proposition. Before that, let us introduce some definitions. Recall that $m\geq 1$, $\underline{H}=(H_1,\ldots,H_m)$ is a partition of $[l]$ and $\underline{\beta}=(\beta_1,\ldots,\beta_m)$ is an increasing collection of partitions of $[l+\lstar]$ such that  for any $1\leq i\leq m$ and any $j\in H_i$, $\{j\}\in\beta_i$. Also recall that $g_i=|\beta_i|-|\beta_{i-1}|+1$.

For any  $1\leq i\leq g_1$, denote by $B_{1,i}$ the $i$-th block of the partition $\beta_1$. Let $0\leq m_i\leq m-1$ be the number of times a sub-set of $B_{1,i}$ breaks into two or more sub-blocks in $(\beta_2,\ldots,\beta_m)$. If $m_i\geq 1$, there exists $2\leq\ell_{1,i}<\cdots<\ell_{m_i,i}\leq m$ such that for any $1\leq n\leq m_i$, a sub-set $B\in\beta_{\ell_{n,i}-1}$ of $B_{1,i}$ breaking into two or more sub-sets in $\beta_{\ell_{n,i}}$. We set $\ell_{m_i+1,i}:=m+1$. Note that $\sum_{i=1}^{g_1}m_i=m-1$ and $\{\ell_{1,i},\ldots,\ell_{m_i,i}\}$, $i=1,\ldots,g_1$ form a partition of $\{2,\ldots,m\}$. Let us take an example. \\
Take $m=4$ and consider the collection $\underline{\beta}=(\beta_0,\beta_1,\beta_2,\beta_3,\beta_4)$ such that $\beta_0=\{\{1,2,3,4,5,6,7\}\}$, $\beta_1=\{\{1,3,5,6\},\{2\},\{4,7\}\}$, $\beta_2=\{\{1,3,5,6\},\{2\},\{4\},\{7\}\}$, $\beta_3=\{\{1\},\{3,5,6\},\{2\},\{4\},\{7\}\}$ and $\beta_4=\{\{1\},\{2\},\{3\},\{4\},\{5\},\{6\}\}$. We have
\begin{itemize}
    \item $B_{1,1}=\{1,3,5,6\}$, $m_1=2$, $\ell_{1,1}=3$ and $\ell_{1,2}=4$.
    \item $B_{1,2}=\{2\}$, $m_2=0$.
    \item $B_{1,3}=\{4,7\}$, $m_3=1$ and $\ell_{1,3}=2$.
\end{itemize}

For any $1\leq i\leq g_1$, define $\gamma_{0,i}=\{B_{1,i}\}$ and for any $1\leq n\leq m_i$, $\gamma_{n,i}:=\{B\in\beta_{\ell_{n,i}};\; B\subset B_{1,i}\}$. Note that $\underline{\gamma}_i=(\gamma_{0,i},\ldots,\gamma_{m_i,i})$ is an increasing collection of partitions of $B_{i,1}$. For example, take $\underline{\beta}$ as previously. We have
\begin{itemize}
    \item $\gamma_{0,1}=\{\{1,3,5,6\}\}$, $\gamma_{1,1}=\{\{1\},\{3,5,6\}\}$ and $\gamma_{1,2}=\{\{1\},\{3\},\{5\},\{6\}\}$.
    \item $\gamma_{0,2}=\{\{2\}\}$.
    \item $\gamma_{0,3}=\{\{4,7\}\}$, $\gamma_{1,3}=\{\{4\},\{7\}\}$.
\end{itemize}

We finally build a new collection a partitions $\underline{\beta}_i=(\beta_{0,i},\ldots,\beta_{m_i,i})$ as follows: $\beta_{0,i}=\{\{1,\ldots,|B_{1,i}|\}\}$ and for any $1\leq n\leq m_i$ and any $1\leq j\leq |\gamma_{n,i}|$, the $j$-th block of $\beta_{n,i}$ is obtained by replacing each element of the $j$-th block of $\gamma_i$ by their position number in $B_{i,1}$. Note that $\underline{\beta}_i$ is an increasing collection of partitions of $\{1,\ldots,|B_{1,i}|\}$. For example, take $\underline{\beta}$ as previously. We have
\begin{itemize}
    \item $\beta_{0,1}=\{\{1,2,3,4\}\}$, $\beta_{1,1}=\{\{1\},\{2,3,4\}\}$ and $\beta_{1,2}=\{\{1\},\{2\},\{3\},\{4\}\}$.
    \item $\beta_{0,2}=\{\{1\}\}$.
    \item $\beta_{0,3}=\{\{1,2\}\}$, $\beta_{1,3}=\{\{1\},\{2\}\}$.
\end{itemize}

We are ready to prove Proposition \ref{ThLawGen1}. We proceed by induction on $m$. 

\textbf{Step 1}: Assume that $m=1$. Let $\beta_1=\{\{1\},\ldots,\{l+\lstar\}\}$ and let $B_q=\{q\}$, $1\leq q\leq l+\lstar$. Let $t_1\in(0,T)$ and $s_1,\ldots,s_l\in(t_1,T)$. Recall the definition of $N_{T-t_1}(\underline{s}_{B_q}-t_1,B_q)$ in \eqref{ModifiedN}. Note that 
$$ N_{T-t_1}(\underline{s}_{B_q},B_q)=N_{s_q-t_1}\textrm{ if } q\in[l]\;\;\textrm{ and }N_{T-t_1}(\underline{s}_{B_q},B_q)=N_{T-t_1}(\emptyset,B_q)=N_{T-s_1}\;\textrm{ if }q\in[l+\lstar]\setminus[l].$$
Hence, taking $\underline{\beta}=(\beta_0,\beta_1)$, $\underline{H}=([l])$ and $g_1=l+\lstar$, we have thanks to \eqref{LawFirstSplit}
\begin{align*}
    &\Q_{\theta,\lambda,T}^{(\underline{l})}\Big(\bm{S}_1\in\mathrm{d}s_1,\ldots,\bm{S}_l\in\mathrm{d}s_l,\; \mathbfcal{D}\big(m,\underline{\beta}\big),\; \bm{\tau}_1\in\mathrm{d}t_1\Big) \\ & =r\frac{q_{\theta,\lambda}(T)}{q^{(\underl)}_{\theta,\lambda}(T)}\frac{G^{(g)}\big(p_{\theta,\lambda}(T-t_1)\big)}{q_{\theta,\lambda}(T-t_1)}\mathrm{d}t\left(\prod_{q=1}^l\mathrm{d}s_q\E\Big[e^{-\theta\int_0^{T-t_1}N_s\mathrm{d}s}\lambda^{N_{T-t_1}}N_{s_q-t_1}\Big]\right) \\ & \times\E\Big[e^{-\theta\int_0^{T-t_1}N_s\mathrm{d}s}\lambda^{N_{T-t_1}}N_{T-t_1}\Big]^{\lstar} \\ & =r\frac{q_{\theta,\lambda}(T)}{q^{(\underl)}_{\theta,\lambda}(T)}\frac{G^{(g)}\big(p_{\theta,\lambda}(T-t_1)\big)}{q_{\theta,\lambda}(T-t_1)}\mathrm{d}t\left(\prod_{q=1}^l\mathrm{d}s_qq_{\theta,\lambda}(T-t_1,s_q-t_1)\right)q_{\theta,\lambda}(T-t_1)^{\lstar} \\ & =r\frac{q_{\theta,\lambda}(T)}{q^{(\underl)}_{\theta,\lambda}(T)}G^{(g)}\big(p_{\theta,\lambda}(T-t_1)\big)\mathrm{d}t\left(\prod_{q=1}^l\mathrm{d}s_qq_{\theta,\lambda}(T-t_1,s_q-t_1)\right)q_{\theta,\lambda}(T-t_1)^{\lstar-1} \\ & =r\frac{q_{\theta,\lambda}(T)}{q^{(\underl)}_{\theta,\lambda}(T)}G^{(g)}\big(p_{\theta,\lambda}(T-t_1)\big)\mathrm{d}t\left(\prod_{q=1}^l\mathrm{d}s_q\frac{q_{\theta,\lambda}(T-t_1,s_q-t_1)}{q_{\theta,\lambda}(T-t_1)}\right)q_{\theta,\lambda}(T-t_1)^{g_1-1},
\end{align*}
which, by rearranging the terms, is exactly what we wanted.

\textbf{Step 2}: Now assume that the result holds for any $1\leq q\leq m-1$ splits. Let us prove it holds for $m$ splits. For any $1\leq i\leq g_1$, denote by $\mathcal{B}_{1,i}$ the $i$-th block of the partition $\mathbfcal{P}_1$. Let $\Spines_i:=(\bm{\xi}_q;\; q\in \mathcal{B}_{1,i})$ be the sub-system of spines resulting from $\mathcal{B}_{1,i}$. Denote by $\bm{M}_i$ the number of splits of $\Spines_i$ and let $\mathbfcal{P}^i=(\mathcal{P}_{0,i},\ldots,\mathcal{P}_{\bm{M}_i,i})$ be the spine partition associated to $\Spines_i$. Note that $\mathbfcal{P}_{0,i}=\{\mathcal{B}_{1,i}\}$ and for any $1\leq n\leq\bm{M}_i$, $\mathcal{P}_{n,i}$ is a partition of $\mathcal{B}_{1,i}$. Define
\begin{align*}
    \mathbfcal{D}_i\big(m_i,\underline{\beta}_i\big):=\big\{\bm{M}_i=m_i,\; \mathbfcal{P}^i=\underline{\gamma}_i\big\}.
\end{align*}
Introduce
\begin{align*}
    \big\{\ell_{j,i};\; 1\leq j\leq\bm{M}_i\big\}=\big\{1\leq q\leq m;\;\textrm{ a new partition of }\mathbfcal{P}^i\textrm{ is created at time }\bm{\tau}_q\big\}.
\end{align*}
Let $B^1_{1,i}:=B_{1,i}\cap\{1,\ldots,l\}$ and $B^{\star}_{1,i}:=B_{1,i}\cap\{l+1,\ldots,l+\lstar\}$. Let $b_{1,i}:=|B^1_{1,i}|$ and $b^{\star}_{1,i}:=|B^{\star}_{1,i}|$ and define $\underline{b}^1_i:=(|B^1_{1,i}|,|B^{\star}_{1,i}|)$. We also write $B^1_{1,i}=\{k_{1,i},\ldots,k_{b_{1,i},i}\}$. We write $k_{b_{1,i}}$ instead of $k_{b_{1,i},i}$ to simplify. Note that
\begin{align*}
    &\Big\{\bm{S}_1\in\mathrm{d}s_1,\ldots,\bm{S}_l\in\mathrm{d}s_l,\; \mathbfcal{D}\big(m,\underline{\beta}\big),\; \bm{\tau}_1\in\mathrm{d}t_1,\ldots,\tau_m\in\mathrm{d}t_m\Big\} \\ & =
    \bigcap_{i=1}^{g_1}\Big\{\bm{S}_{k_{1,i}}\in\mathrm{d}s_{k_{1,i}},\ldots, \bm{S}_{k_{b_{1,i}}}\in\mathrm{d}s_{k_{b_{1,i}}},\mathbfcal{D}_i\big(m_i,\underline{\gamma}_i\big), \tau_{\ell_{1,i}}\in\mathrm{d}t_{\ell_{1,i}},\ldots,\tau_{\ell_{m_i,i}}\in\mathrm{d}t_{\ell_{m_i,i}}\Big\},
\end{align*}
so the branching Markov property in Lemma \ref{LemmaMarkovBranching} gives
\begin{align*}
    &\Q_{\theta,\lambda,T}^{(\underline{l})}\Big(\bm{S}_1\in\mathrm{d}s_1,\ldots,\bm{S}_l\in\mathrm{d}s_l,\; \mathbfcal{D}\big(m,\underline{\beta}\big),\; \bm{\tau}_1\in\mathrm{d}t_1,\ldots,\tau_m\in\mathrm{d}t_m\Big|\mathbfcal{P}=\beta_1,\bm{\tau}_1\in\mathrm{d}t_1\Big) \\ & =\prod_{i=1}^{g_1}\Q_{\theta,\lambda,T-t_1}^{(\underline{b}^1_i)}\left(\bm{S}_1\in\mathrm{d}s_{k_{1,i}},\ldots,\bm{S}_{b_{1,i}}\in\mathrm{d}s_{k_{b_{1,i}}},\;\mathbfcal{D}\big(m_i,\underline{\beta}_i\big),\;\bm{\tau}_1\in\mathrm{d}t_{\ell_{1,i}},\ldots,\tau_{m_i}\in\mathrm{d}t_{\ell_{m_i,i}}\right).
\end{align*}
Assume that $m_i\geq 1$. Let $1\leq n\leq m_i$ and define $H_{n,i}:=\{k_{1,i}\leq j\leq k_{b_{1,i}};\; s_j\in(t_{\ell_{n,i}},t_{\ell_{n+1,i}})\}$. Note that the collection $(H_{1,i},\ldots,H_{1,m_i})$ forms a partition of $\{k_{1,i},\ldots,k_{1,b_{1,i}}\}$. We can now apply the induction hypothesis: for any $1\leq i\leq g_1$
\begin{align*}
    &\Q_{\theta,\lambda,T-t_1}^{(\underline{b}^1_i)}\left(\bm{S}_1\in\mathrm{d}s_{k_{1,i}},\ldots,\bm{S}_{b_{1,i}}\in\mathrm{d}s_{k_{b_{1,i}}},\;\mathbfcal{D}\big(m_i,\underline{\beta}_i\big),\;\bm{\tau}_1\in\mathrm{d}t_{\ell_{1,i}},\ldots,\tau_{m_i}\in\mathrm{d}t_{\ell_{m_i,i}}\right) \\ & =\frac{q_{\theta,\lambda}(T-t_1)}{q^{(\underline{b}^1_i)}_{\theta,\lambda}(T-t_1)} \\ & \times
    \prod_{n=1}^{m_i}\left(\mathrm{d}t_{\ell_{n,i}}\; rG^{(g_{n,i})}\Big(p_{T-t_{\ell_{n,i}}}(\theta,\lambda)\Big)q_{T-t_{\ell_{n,i}}}(\theta,\lambda)^{g_{n,i}-1}\prod_{j\in H_{n,i}}\mathrm{d}s_j\frac{q_{\theta,\lambda}(s_j-t_{\ell_{n,i}},T-t_{\ell_{n,i}})}{q_{\theta,\lambda}(T-t_{\ell_{n,i}})}\right), 
\end{align*}
where $g_{n,i}:=|\beta_{n,i}|-|\beta_{n-1,i}|+1$ is the number of new blocks created at the $i$-th split of $\underline{\beta}_i$. We either have $m_i\geq 1$ or $m_i=0$. Let us first deal with the case $m_i\geq 1$. Note that for any $j\in H_{n,i}$, there exists a unique $\ell_{n,i}\leq w_{j,n}\leq k$ such that $j\in H_{w_{j,n}}$, that is $s_j\in(t_{w_{j,n}},t_{w_{j,n}+1})$. Let us prove that
\begin{align}\label{ChangeOfInterval}
    \mathrm{d}s_jq_{\theta,\lambda}(s_j-t_{\ell_{n,i}},T-t_{\ell_{n,i}})=\mathrm{d}s_j\frac{q_{\theta,\lambda}(T-t_{\ell_{n,i}})}{q_{\theta,\lambda}(T-t_{w_{j,n}})}q_{\theta,\lambda}(s_j-t_{w_{j,n}},T-t_{w_{j,n}}).
\end{align}
Indeed, by definition, we have on the one hand
\begin{align*}
    \Q_{\theta,\lambda,T-t_{\ell_{n,i}}}^{(\underline{0}^1)}\big(\bm{S}_1\in\mathrm{d}s_j\big)=\mathrm{d}s_j\frac{q_{\theta,\lambda}(s_j-t_{\ell_{n,i}},T-t_{\ell_{n,i}})}{q_{\theta,\lambda}(T-t_{\ell_{n,i}})}.
\end{align*}
Thanks to the branching Markov property under $\E^{(\underline{0}^1)}$, we have on the other hand
\begin{align*}
    \Q_{\theta,\lambda,T-t_{\ell_{n,i}}}^{(\underline{0}^1)}(\bm{S}_1\in\mathrm{d}s_j)=\mathrm{d}s_je^{-\theta(t_{w_{j,n}}-t_{\ell_{n,i}})}C_{\theta,\lambda,t_{w_{j,n}}-t_{\ell_{n,i}},T-t_{\ell_{n,i}}}\frac{q_{\theta,\lambda}(s_j-t_{w_{j,n}},T-t_{w_{j,n}})}{q_{\theta,\lambda}(T-t_{\ell_{n,i}})}.
\end{align*}
Therefore
\begin{align*}
    \mathrm{d}s_jq_{\theta,\lambda}(s_j-t_{\ell_{n,i}},T-t_{\ell_{n,i}})=\mathrm{d}s_je^{-\theta(t_{w_{j,n}}-t_{\ell_{n,i}})}C_{\theta,\lambda,t_{w_{j,n}}-t_{\ell_{n,i}},T-t_{\ell_{n,i}}}q_{\theta,\lambda}(s_j-t_{w_{j,n}},T-t_{w_{j,n}}),
\end{align*}
and thanks to Lemma \ref{CRatio}
\begin{align*}
   e^{-\theta(t_{w_{j,n}}-t_{\ell_{n,i}})}C_{\theta,\lambda,t_{w_{j,n}}-t_{\ell_{n,i}},T-t_{\ell_{n,i}}}=\frac{q_{\theta,\lambda}(T-t_{\ell_{n,i}})}{q_{\theta,\lambda}(T-t_{w_{j,n}})},
\end{align*}
thus giving \eqref{ChangeOfInterval}. Replacing $\mathrm{d}s_jq_{\theta,\lambda}(s_j-t_{\ell_{n,i}},T-t_{\ell_{n,i}})$ with its expression in equation \eqref{ChangeOfInterval}, yields
\begin{align*}
    &\Q_{\theta,\lambda,T-t_1}^{(\underline{b}^1_i)}\left(\bm{S}_1\in\mathrm{d}s_{k_{1,i}},\ldots,\bm{S}_{b_{1,i}}\in\mathrm{d}s_{k_{b_{1,i}}},\;\mathbfcal{D}\big(m_i,\underline{\beta}_i\big),\;\bm{\tau}_1\in\mathrm{d}t_{\ell_{1,i}},\ldots,\bm{\tau}_{m_i}\in\mathrm{d}t_{\ell_{m_i,i}}\right) \\ & =\frac{q_{\theta,\lambda}(T-t_1)}{q^{(\underline{b}^1_i)}_{\theta,\lambda}(T-t_1)}
    \\ & \times\prod_{n=1}^{m_i}\left(\mathrm{d}t_{\ell_{n,i}}\; rG^{(g_{n,i})}\Big(p_{T-t_{\ell_{n,i}}}(\theta,\lambda)\Big)q_{T-t_{\ell_{n,i}}}(\theta,\lambda)^{g_{n,i}-1}\prod_{j\in H_{n,i}}\mathrm{d}s_j\frac{q_{\theta,\lambda}(s_j-t_{w_{j,n}},T-t_{w_{j,n}})}{q_{T-t_{w_{j,n}}}(\theta,\lambda)}\right).
\end{align*}
By definition of a given increasing collection of partition $\underline{\sigma}=(\sigma_1,\ldots,\sigma_{\mathfrak{m}})$, only a single block of $\sigma_{\mathfrak{j}-1}$ for $1\leq\mathfrak{j}\leq\mathfrak{m}$ breaks into two or more sub-blocks in $\sigma_{\mathfrak{j}}$. This implies in particular $g_{n,i}=g_{\ell_{n,i}}$ and we have
\begin{align*}
    &\Q_{\theta,\lambda,T-t_1}^{(\underline{b}^1_i)}\left(\bm{S}_1\in\mathrm{d}s_{k_{1,i}},\ldots,\bm{S}_{b_{1,i}}\in\mathrm{d}s_{k_{b_{1,i}}},\;\mathbfcal{D}\big(m_i,\underline{\beta}_i\big),\;\bm{\tau}_1\in\mathrm{d}t_{\ell_{1,i}},\ldots,\bm{\tau}_{m_i}\in\mathrm{d}t_{\ell_{m_i,i}}\right) \\ & =\frac{q_{\theta,\lambda}(T-t_1)}{q^{(\underline{b}^1_i)}_{\theta,\lambda}(T-t_1)} \\ & \times\prod_{n=1}^{m_i}\left(\mathrm{d}t_{\ell_{n,i}}\; rG^{(g_{n,i})}\Big(p_{T-t_{\ell_{n,i}}}(\theta,\lambda)\Big)q_{T-t_{\ell_{n,i}}}(\theta,\lambda)^{g_{\ell_{n,i}}-1}\prod_{j\in H_{n,i}}\mathrm{d}s_j\frac{q_{\theta,\lambda}(s_j-t_{w_{j,n}},T-t_{w_{j,n}})}{q_{T-t_{w_{j,n}}}(\theta,\lambda)}\right).
\end{align*}
Let's now deal with the case $m_i=0$. If $m_i=0$, then either $\underline{b}_i^1=\underline{0}_1=(0,1)$ and we have
\begin{align*}
    &\Q_{\theta,\lambda,T-t_1}^{(\underline{b}^1_i)}\left(\bm{S}_1\in\mathrm{d}s_{k_{1,i}},\ldots,\bm{S}_{b_{1,i}}\in\mathrm{d}s_{k_{b_{1,i}}},\;\mathbfcal{D}\big(m_i,\underline{\beta}_i\big),\;\bm{\tau}_1\in\mathrm{d}t_{\ell_{1,i}},\ldots,\tau_{m_i}\in\mathrm{d}t_{\ell_{m_i,i}}\right)=1=\frac{q_{\theta,\lambda}(T-t_1)}{q^{(\underline{0}_1)}_{\theta,\lambda}(T-t_1)}.
\end{align*}
Otherwise, $\underline{b}^1_i=\underline{0}^1=(1,0)$ and we have
\begin{align*}
    &\Q_{\theta,\lambda,T-t_1}^{(\underline{b}^1_i)}\left(\bm{S}_1\in\mathrm{d}s_{k_{1,i}},\ldots,\bm{S}_{b_{1,i}}\in\mathrm{d}s_{k_{b_{1,i}}},\;\mathbfcal{D}\big(m_i,\underline{\beta}_i\big),\;\bm{\tau}_1\in\mathrm{d}t_{\ell_{1,i}},\ldots,\tau_{m_i}\in\mathrm{d}t_{\ell_{m_i,i}}\right) \\ & =\Q_{\theta,\lambda,T-t_1}^{(\underline{0}^1)}\big(\bm{S}_1\in\mathrm{d}s_{k_{1,i}}\big).
\end{align*}
In that case, there exists a unique $1\leq w_{k_{1,i}}\leq m$ such that $k_{1,i}\in H_{w_{k_{1,i}}}$ and we have
\begin{align*}
    &\Q_{\theta,\lambda,T-t_1}^{(\underline{b}^1_i)}\left(\bm{S}_1\in\mathrm{d}s_{k_{1,i}},\ldots,\bm{S}_{b_{1,i}}\in\mathrm{d}s_{k_{b_{1,i}}},\;\mathbfcal{D}\big(m_i,\underline{\beta}_i\big),\;\bm{\tau}_1\in\mathrm{d}t_{\ell_{1,i}},\ldots,\bm{\tau}_{m_i}\in\mathrm{d}t_{\ell_{m_i,i}}\right) \\ & =\Q_{\theta,\lambda,T-t_1}^{(\underline{0}^1)}\big(\bm{S}_1\in\mathrm{d}s_{k_{1,i}}\big)=\mathrm{d}s_{k_{1,i}}\frac{q_{\theta,\lambda}(T-t_1)}{q^{(\underline{0}^1)}_{\theta,\lambda}(T-t_1)}\frac{q_{\theta,\lambda}(s_{k_{1,i}}-t_{w_{k_{1,i}}},T-t_{w_{k_{1,i}}})}{q_{\theta,\lambda}(T-t_{w_{k_{1,i}}})}.
\end{align*}
In particular, when $w_{k_{1,i}}=1$, that is the stopped-spine stops between the first and the second split, we have
\begin{align*}
    \Q_{\theta,\lambda,T-t_1}^{(\underline{0}^1)}\big(\bm{S}_1\in\mathrm{d}s_{k_{1,i}}\big)=\mathrm{d}s_{k_{1,i}}\frac{q_{\theta,\lambda}(s_{k_{1,i}}-t_1)}{q^{(\underline{0}^1)}_{\theta,\lambda}(s_{k_{1,i}}-t_1)}.
\end{align*}
Re-aggregating all of the indices, one can see that
\begin{align*}
    &\Q_{\theta,\lambda,T}^{(\underline{l})}\Big(\bm{S}_1\in\mathrm{d}s_1,\ldots,\bm{S}_l\in\mathrm{d}s_l,\; \mathbfcal{D}\big(m,\underline{\beta}\big),\; \bm{\tau}_2\in\mathrm{d}t_1,\ldots,\bm{\tau}_m\in\mathrm{d}t_m\Big|\mathbfcal{P}_1=\beta_1,\bm{\tau}_1\in\mathrm{d}t_1\Big) \\ & =\prod_{i=1}^{g_1}\Q_{\theta,\lambda,T-t_1}^{(\underline{b}^1_i)}\left(\bm{S}_1\in\mathrm{d}s_{k_{1,i}},\ldots,\bm{S}_{b_{1,i}}\in\mathrm{d}s_{k_{b_{1,i}}},\;\mathbfcal{D}\big(m_i,\underline{\beta}_i\big),\;\bm{\tau}_1\in\mathrm{d}t_{\ell_{1,i}},\ldots,\bm{\tau}_{m_i}\in\mathrm{d}t_{\ell_{m_i,i}}\right) \\ & =\frac{q_{\theta,\lambda}(T-t_1)^{r_1}}{\prod_{i=1}^{g_1}q^{(\underline{b}^1_i)}_{\theta,\lambda}(T-t_1)}\prod_{i=2}^m\left(\mathrm{d}t_i\; rG^{(g_i)}\Big(p_{\theta,\lambda}(T-t_i)\Big)q_{\theta,\lambda}(T-t_i)^{g_i-1}\prod_{j\in H_i}\mathrm{d}s_j\frac{q_{\theta,\lambda}(s_j-t_i,T-t_i)}{q_{\theta,\lambda}(T-t_i)}\right) \\ & \times\prod_{j\in H_1}\mathrm{d}s_jq_{\theta,\lambda}(s_j-t_1,T-t_1),
\end{align*}
where $r_1:=r_{1,1}+r_{1,2}+r_{1,3}$,
with
\begin{itemize}
    \item $r_{1,1}$ is the number of blocks of $\beta_1$ with at least two elements. By definition, $r_{1,1}=\sum_{i=1}^{g_1}\un_{\{m_i\geq 1\}}$;
    \item $r_{1,2}$ is the number of singleton $\{j\}$ of $\beta_1$ such that $j\in\cup_{i=2}^mH_i$;
    \item $r_{1,3}$ is the number of singleton $\{j\}$ of $\beta_1$ such that $j\in[l+\lstar]\setminus[l]$.
\end{itemize}

Recall that $\underline{H}=(H_1,\ldots,H_m)$ is a partition of $[l]$, one can see that $r_{1,1}=g_1-r'_{1,2}-r_{1,3}$, where $r'_{1,2}$ is the number of singleton $\{j\}$ of $\beta_1$ such that $j\in\cup_{i=1}^mH_i$ and since $r'_{1,2}-r_{1,2}=|H_1|$, we obtain $r_1=g_1-|H_1|$. Therefore
\begin{align}\label{FormulaProba1}
    &\Q_{\theta,\lambda,T}^{(\underline{l})}\Big(\bm{S}_1\in\mathrm{d}s_1,\ldots,\bm{S}_l\in\mathrm{d}s_l,\; \mathbfcal{D}\big(m,\underline{\beta}\big),\; \bm{\tau}_2\in\mathrm{d}t_1,\ldots,\bm{\tau}_m\in\mathrm{d}t_m\Big|\mathbfcal{P}_1=\beta_1,\bm{\tau}_1\in\mathrm{d}t_1\Big)\nonumber \\ &  =\frac{q_{\theta,\lambda}(T-t_1)^{g_1-|H_1|}}{\prod_{i=1}^{g_1}q^{(\underline{b}^1_i)}_{\theta,\lambda}(T-t_1)}\prod_{i=2}^m\left(\mathrm{d}t_i\; rG^{(g_i)}\Big(p_{\theta,\lambda}(T-t_i)\Big)q_{\theta,\lambda}(T-t_i)^{g_i-1}\prod_{j\in H_i}\mathrm{d}s_j\frac{q_{\theta,\lambda}(s_j-t_i,T-t_i)}{q_{\theta,\lambda}(T-t_i)}q_{s_j-t_i}\right)\nonumber \\ & \times\prod_{j\in H_1}\mathrm{d}s_jq_{\theta,\lambda}(s_j-t_1,T-t_1)\nonumber \\ & =\prod_{i=2}^m\left(\mathrm{d}t_i\; rG^{(g_i)}\Big(p_{\theta,\lambda}(T-t_i)\Big)q_{\theta,\lambda}(T-t_i)^{g_i-1}\prod_{j\in H_i}\mathrm{d}s_j\frac{q_{\theta,\lambda}(s_j-t_i,T-t_i)}{q_{\theta,\lambda}(T-t_i)}\right) \\ & \times \frac{q_{\theta,\lambda}(T-t_1)^{g_1}}{\prod_{i=1}^{g_1}q^{(\underline{b}^1_i)}_{\theta,\lambda}(T-t_1)}\prod_{j\in H_1}\mathrm{d}s_j\frac{q_{\theta,\lambda}(s_j-t_1,T-t_1)}{q_{\theta,\lambda}(T-t_1)}\nonumber.
\end{align}
Now, \eqref{LawFirstSplitBis} yields
\begin{align}\label{FormulaProba2}
    \Q^{(\underl)}_{\theta,\lambda,T}\big(\mathbfcal{P}_1=\beta_1,\bm{\tau}_1\in\mathrm{d}t_1\big)=\frac{rq_{\theta,\lambda}(T)}{q_{\theta,\lambda}(T-t_1)}G^{(g_1)}\Big(p_{\theta,\lambda}(T-t_1)\Big)\mathrm{d}t_1\frac{\prod_{i=1}^{g_1}q^{(\underline{b}^1_i)}_{\theta,\lambda}(T-t_1)}{q^{(\underl)}_{\theta,\lambda}(T)}.
\end{align}
By multiplying \eqref{FormulaProba1} by $\Q^{(\underl)}_{\theta,\lambda,T}(\mathbfcal{P}_1=\beta_1,\bm{\tau}_1\in\mathrm{d}t_1)$ in a first time and using the expression of $\Q^{(\underl)}_{\theta,\lambda,T}(\mathbfcal{P}_1=\beta_1,\bm{\tau}_1\in\mathrm{d}t_1)$ in a second time, we obtain
\begin{align*}
    &\Q_{\theta,\lambda,T}^{(\underline{l})}\Big(\bm{S}_1\in\mathrm{d}s_1,\ldots,\bm{S}_l\in\mathrm{d}s_l,\; \mathbfcal{D}\big(m,\underline{\beta}\big),\; \bm{\tau}_1\in\mathrm{d}t_1,\ldots,\bm{\tau}_m\in\mathrm{d}t_m\Big) \\ & =\prod_{i=2}^m\left(\mathrm{d}t_i\; rG^{(g_i)}\Big(p_{\theta,\lambda}(T-t_i)\Big)q_{\theta,\lambda}(T-t_i)^{g_i-1}\prod_{j\in H_i}\mathrm{d}s_j\frac{q_{\theta,\lambda}(s_j-t_i,T-t_i)}{q_{\theta,\lambda}(T-t_i)}\right) \\ & \times\frac{q_{\theta,\lambda}(T)}{q^{(\underl)}_{\theta,\lambda}(T)}\mathrm{d}t_1\;rG^{(g_1)}\Big(p_{\theta,\lambda}(T-t_1)\Big)q_{\theta,\lambda}(T-t_1)^{g_1-1}\prod_{j\in H_1}\mathrm{d}s_j\frac{q_{\theta,\lambda}(s_j-t_1,T-t_1)}{q_{\theta,\lambda}(T-t_1)} \\ & =\prod_{i=1}^m\left(\mathrm{d}t_i\; rG^{(g_i)}\Big(p_{\theta,\lambda}(T-t_i)\Big)q_{\theta,\lambda}(T-t_i)^{g_i-1}\prod_{j\in H_i}\mathrm{d}s_j\frac{q_{\theta,\lambda}(s_j-t_i,T-t_i)}{q_{\theta,\lambda}(T-t_i)}\right),
\end{align*}
which is exactly what we wanted.
\end{proof}

\section{Proofs of the main results}\label{PMainRes}

In this section, we prove Theorem \ref{LawSample} and Corollaries \ref{MeasSample} and \ref{MeasSampleCondi}. Before that, we state two preliminary results establishing a link between the probability measures $\P_{\kappa}$ and $\Q^{(\underk')}_{\psi,1-\rho,T}$, where we recall that $\underline{k}'=(k',\kstar)$.

\begin{lemm}\label{PQcoincide}
If $\kappa\in(0,1]$ or $\kappa=0$ and $k'=k$ then for any $\underline{s}=(s_1,\ldots,s_k)\in(0,T)^k$ and $\underu\in\mathcal{W}$
\begin{align*}
    &\Q^{(\underk')}_{\psi,1-\rho,T}\left[\un_{\big\{\underline{\bm{S}}\in\mathrm{d}\underline{s}',\;\Spines_T=\underu'\big\}}\left(\prod_{i=1}^{k'}\Big(\kappa+(1-\kappa) e^{\psi\int_{\bm{S}_i}^TN^{\bm{\xi}_i}_s\mathrm{d}s}(1-\rho)^{-N^{\bm{\xi}_i}_T}\Big)\right)\prod_{i=1}^{k'+\kstar}\;\prod_{q\in A_{k-k'+i}}\un_{\big\{\bm{\xi}_i(s_q)=u_q\big\}}\right]\prod_{i=1}^{k-k'}\mathrm{d}s_i \\ & =\frac{p_{\kappa}}{q^{(\underk')}_{\psi,1-\rho}(T)}\P_{\kappa}\big(\underline{S}\in\mathrm{d}\underline{s},\;\underline{U}=\underu\big),
\end{align*}
where $\underline{s}'=(s_{k-k'+1},\ldots,s_k)\in(0,T)^{k'}$ and $\underu'=(u_{k-k'+1},\ldots,u_{k+\kstar})\in\mathcal{V}_{\underk'}$.
\end{lemm}
\begin{proof}
First, recall that 
\begin{align*}
    p_{\kappa}\P_{\kappa}\big(\underline{S}\in\mathrm{d}\underline{s},\;\underline{U}=\underu\big)=\frac{k!\kstar!}{\kappa^{k-k'}\psi^k}\left(\frac{1}{\rho}-1\right)^{\kstar}\Lambda_{\kappa}\big(\underline{S}\in\mathrm{d}\underline{s},\;\underline{U}=\underu\big),
\end{align*}
where
\begin{align*}
    \Lambda_{\kappa}(E)=\E\left[\un_{\{\underline{K}=\underk,\;\underline{U}\in\mathcal{W}\}\cap E}\left(\prod_{i=1}^{k-k'}\varepsilon_i\right)\prod_{i=k-k'+1}^k\Big(\varepsilon_i+(1-\varepsilon_i) e^{\psi\int_{S_i}^TN^{U_i}_s\mathrm{d}s}(1-\rho)^{-N^{U_i}_T}\Big)\right].
\end{align*}
Using that $(\varepsilon_i;\; 1\leq i\leq k)$ is, under $\P$, independent of $\sigma((\underline{K},\underline{S},\underline{U}),\mathcal{F}_T)$, we have
\begin{align*}
    \Lambda_{\kappa}\big(\underline{S}\in\mathrm{d}\underline{s},\;\underline{U}=\underu\big) =\kappa^{k-k'}\E\Big[\un_{\{\underline{S}\in\mathrm{d}\underline{s},\;\underline{U}=\underu,\;\underline{K}=\underk\}}\prod_{i=k-k'+1}^k\Big(\kappa+(1-\kappa) e^{\psi\int_{S_i}^TN^{U_i}_s\mathrm{d}s}(1-\rho)^{-N^{U_i}_T}\Big)\Big],
\end{align*}
One can see that
\begin{align*}
    &\E\left[\un_{\{\underline{S}\in\mathrm{d}\underline{s},\;\underline{U}=\underu,\;\underline{K}=\underk\}}\prod_{i=k-k'+1}^k\Big(\kappa+(1-\kappa) e^{\psi\int_{S_i}^TN^{U_i}_s\mathrm{d}s}(1-\rho)^{-N^{U_i}_T}\Big)\right] \\ & =\E\left[\P\big(\underline{K}=\underk|\mathcal{F}_T\big)\E\left[\un_{\{\underline{S}\in\mathrm{d}\underline{s},\;\underline{U}=\underu\}}\prod_{i=k-k'+1}^k\Big(\kappa+(1-\kappa) e^{\psi\int_{S_i}^TN^{U_i}_s\mathrm{d}s}(1-\rho)^{-N^{U_i}_T}\Big)\right]\Bigg|\mathcal{F}_T,\;\underline{K}=\underk\right].
\end{align*}
By \eqref{DefK}, we have
\begin{align*}
    \P\big(\underline{K}=\underline{k}|\mathcal{F}_T\big)=\frac{\psi^k}{k!\kstar!}\left(\frac{\rho}{1-\rho}\right)^{\kstar}\left(\int_0^TN_s\mathrm{d}s\right)^kN_T^{\lfloor\kstar\rfloor}e^{-\psi\int_0^TN_s\mathrm{d}s}(1-\rho)^{N_T},
\end{align*}
and \eqref{DefUnifSamp} yields
\begin{align*}
    &\E\left[\E\left[\un_{\{\underline{S}\in\mathrm{d}\underline{s},\;\underline{U}=\underu\}}\prod_{i=k-k'+1}^k\Big(\kappa+(1-\kappa) e^{\psi\int_{S_i}^TN^{U_i}_s\mathrm{d}s}(1-\rho)^{-N^{U_i}_T}\Big)\right]\Bigg|\mathcal{F}_T,\;\underline{K}=\underk\right] \\ &  =\E\left[\frac{N_T(\underline{s},\underline{u})\mathrm{d}\underline{s}}{(\int_0^TN_s\mathrm{d}s)^kN_T^{(\kstar)}}\prod_{i=k-k'+1}^k\Big(\kappa+(1-\kappa) e^{\psi\int_{s_i}^TN^{u_i}_s\mathrm{d}s}(1-\rho)^{-N^{u_i}_T}\Big)\right],
\end{align*}
where $N_T(\underline{s},\underu):=(\prod_{i=1}^k \mathbf{1}_{\{u_i\in\mathcal{N}_{s_i}\}}\mathrm{d}s_i)\prod_{i=k+1}^{k+k^\star} \mathbf{1}_{\{u_i\in\mathcal{N}_T\}}$. Hence
\begin{align*}
    &\E\left[\un_{\{\underline{S}\in\mathrm{d}\underline{s},\;\underline{U}=\underu,\;\underline{K}=\underk\}}\prod_{i\in I}\Big(\kappa+(1-\kappa) e^{\psi\int_{S_i}^TN^{U_i}_s\mathrm{d}s}(1-\rho)^{-N^{U_i}_T}\Big)\right] \\ & =\frac{\psi^k}{k!\kstar!}\left(\frac{\rho}{1-\rho}\right)^{\kstar}\E\Bigg[e^{-\psi\int_0^TN_s\mathrm{d}s}(1-\rho)^{N_T}N_T(\underline{s},\underline{u})\mathrm{d}\underline{s}\prod_{i=k-k'+1}^k\Big(\kappa+(1-\kappa) e^{\psi\int_{s_i}^TN^{u_i}_s\mathrm{d}s}(1-\rho)^{-N^{u_i}_T}\Big)\Bigg] \\ & =\frac{\psi^k}{k!\kstar!}\left(\frac{\rho}{1-\rho}\right)^{\kstar}\E\Bigg[e^{-\psi\int_0^TN_s\mathrm{d}s}(1-\rho)^{N_T}N'_T(\underline{s}',\underu')\mathrm{d}\underline{s}'\left(\prod_{i=k-k'+1}^k\Big(\kappa+(1-\kappa) e^{\psi\int_{s_i}^TN^{u_i}_s\mathrm{d}s}(1-\rho)^{-N^{u_i}_T}\Big)\right) \\ & \times\prod_{i=1}^{k-k'}\un_{\{u_i\in\mathcal{N}_{s_i}\}}\mathrm{d}s_i\Bigg],
\end{align*}
where $N'_T(\underline{s}',\underu'):=(\prod_{i=k-k'+1}^k \mathbf{1}_{\{u_i\in\mathcal{N}_{s_i}\}}\mathrm{d}s_i)\prod_{i=k+1}^{k+k^\star} \mathbf{1}_{\{u_i\in\mathcal{N}_T\}}$, that is
\begin{align*}
    &\Lambda_{\kappa}\big(\underline{S}\in\mathrm{d}\underline{s},\;\underline{U}=\underu\big) \\ & =\frac{\psi^k}{k!\kstar!}\left(\frac{\rho}{1-\rho}\right)^{\kstar}\E\Bigg[e^{-\psi\int_0^TN_s\mathrm{d}s}(1-\rho)^{N_T}N'_T(\underline{s}',\underu')\mathrm{d}\underline{s}'\left(\prod_{i=k-k'+1}^k\Big(\kappa+(1-\kappa) e^{\psi\int_{s_i}^TN^{u_i}_s\mathrm{d}s}(1-\rho)^{-N^{u_i}_T}\Big)\right) \\ & \times\prod_{i=1}^{k-k'}\un_{\{u_i\in\mathcal{N}_{s_i}\}}\mathrm{d}s_i\Bigg].
\end{align*}
Therefore, on the one hand
\begin{align}\label{Coincide1}
    &\P_{\kappa}\big(\underline{S}\in\mathrm{d}\underline{s},\;\underline{U}=\underu\big)\nonumber \\ & =\E\Bigg[e^{-\psi\int_0^TN_s\mathrm{d}s}(1-\rho)^{N_T}N'_T(\underline{s}',\underu')\mathrm{d}\underline{s}'\left(\prod_{i=k-k'+1}^k\Big(\kappa+(1-\kappa) e^{\psi\int_{s_i}^TN^{u_i}_s\mathrm{d}s}(1-\rho)^{-N^{u_i}_T}\Big)\right)\frac{\prod_{i=1}^{k-k'}\un_{\{u_i\in\mathcal{N}_{s_i}\}}\mathrm{d}s_i}{p^{\kappa}_{\underk,\underk'}}\Bigg].
\end{align}
On the other hand
\begin{align*}
    &\Q^{(\underk')}_{\psi,1-\rho,T}\left[\un_{\big\{\underline{\bm{S}}\in\mathrm{d}\underline{s}',\;\Spines_T=\underu'\big\}}\left(\prod_{i=1}^{k'}\Big(\kappa+(1-\kappa) e^{\psi\int_{\bm{S}_i}^TN^{\bm{\xi}_i}_s\mathrm{d}s}(1-\rho)^{-N^{\bm{\xi}_i}_T}\Big)\right)\prod_{i=1}^{k-k'}\un_{\{u_i\in\mathcal{N}_{s_i}\}}\mathrm{d}s_i\right] \\ & =\E^{(\underk')}\Bigg[e^{-\psi\int_0^TN_s\mathrm{d}s}(1-\rho)^{N_T}\un_{\big\{\underline{\bm{S}}\in\mathrm{d}\underline{s}',\;\Spines_T=\underu'\big\}}\left(\prod_{i=1}^{k'}\Big(\kappa+(1-\kappa) e^{\psi\int_{\bm{S}_i}^TN^{\bm{\xi}_i}_s\mathrm{d}s}(1-\rho)^{-N^{\bm{\xi}_i}_T}\Big)\right) \\ &  \times\frac{\prod_{i=1}^{k-k'}\un_{\{u_i\in\mathcal{N}_{s_i}\}}\mathrm{d}s_i}{q^{(\underk')}_{\psi,1-\rho}(T)}\left(\prod_{i=1}^{k'}\un_{\mathcal{A}_{i,T}}\frac{e^{\alpha \bm{S}_i}}{\alpha}\prod_{z<\bm{\xi}_i}L_z\right)\prod_{i=k'+1}^{k'+\kstar}\un_{\{\bm{\xi}_{i}(T)\in\mathcal{N}_T\}}\prod_{z<\bm{\xi}_{i}(T)}L_z\Bigg],
\end{align*}
where we have used that $\underu\in\mathcal{W}$ implies $\underu'\in\mathcal{V}_{\underk'}$. By \eqref{FormulaProbaPk1}, we finally obtain
\begin{align}\label{Coincide2}
    &\Q^{(\underk')}_{\psi,1-\rho,T}\left[\un_{\big\{\underline{\bm{S}}\in\mathrm{d}\underline{s}',\;\Spines_T=\underu'\big\}}\left(\prod_{i=1}^{k'}\Big(\kappa+(1-\kappa) e^{\psi\int_{\bm{S}_i}^TN^{\bm{\xi}_i}_s\mathrm{d}s}(1-\rho)^{-N^{\bm{\xi}_i}_T}\Big)\right)\prod_{i=1}^{k-k'}\un_{\{u_i\in\mathcal{N}_{s_i}\}}\mathrm{d}s_i\right]\nonumber \\ & =\E\Bigg[e^{-\psi\int_0^TN_s\mathrm{d}s}(1-\rho)^{N_T}N'_T(\underline{s}',\underu')\mathrm{d}\underline{s}'\left(\prod_{i=k-k'+1}^k\Big(\kappa+(1-\kappa) e^{\psi\int_{s_i}^TN^{u_i}_s\mathrm{d}s}(1-\rho)^{-N^{u_i}_T}\Big)\right)\frac{\prod_{i=1}^{k-k'}\un_{\{u_i\in\mathcal{N}_{s_i}\}}\mathrm{d}s_i}{q^{(\underk')}_{\psi,1-\rho}(T)}\Bigg].
\end{align}
Equations \eqref{Coincide1} and \eqref{Coincide2} yield
\begin{align*}
   &\Q^{(\underk')}_{\psi,1-\rho,T}\left[\un_{\big\{\underline{\bm{S}}\in\mathrm{d}\underline{s}',\;\Spines_T=\underu'\big\}}\left(\prod_{i=1}^{k'}\Big(\kappa+(1-\kappa) e^{\psi\int_{\bm{S}_i}^TN^{\bm{\xi}_i}_s\mathrm{d}s}(1-\rho)^{-N^{\bm{\xi}_i}_T}\Big)\right)\prod_{i=1}^{k-k'}\un_{\{u_i\in\mathcal{N}_{s_i}\}}\mathrm{d}s_i\right] \\ & =\frac{p_{\kappa}}{q^{(\underk')}_{\psi,1-\rho}(T)}\P_{\kappa}\big(\underline{S}\in\mathrm{d}\underline{s},\;\underline{U}=\underu\big).
\end{align*}
To conclude, we have to prove that $\prod_{i=1}^{k-k'}\un_{\{u_i\in\mathcal{N}_{s_i}\}}=\prod_{i=1}^{k'+\kstar}\;\prod_{q\in A_{k-k'+i}}\un_{\{\bm{\xi}_i(s_q)=u_q\}}$. Indeed, since $\cup_{i=1}^{k'+\kstar}A_{k-k'+i}=[k-k']$, one can see that
\begin{align*}
    \prod_{i=1}^{k-k'}\un_{\{u_i\in\mathcal{N}_{s_i}\}}=\prod_{i=1}^{k'+\kstar}\;\prod_{q\in A_{k-k'+i}}\un_{\{u_q\in\mathcal{N}_{s_q}\}}.
\end{align*}
Moreover, we have $\underu\in\mathcal{W}$ thus implying that $u_q\leq u_{k-k'+i}$ for any $1\leq i\leq k'+\kstar$ and any $q\in A_{k-k'+1}$. In particular, on the event $\{\Spines_T=\underu'\}$, the condition $u_q\in\mathcal{N}_{s_q}$ is equivalent to $\bm{\xi}_i(s_q)=u_q$ and this ends the proof of the lemma. 
\end{proof}

We then deduce the following crucial lemma:
\begin{lemm}\label{PQcoindice}
If $\kappa\in(0,1]$ or $\kappa=0$ and $k'=k$ then for any $\underline{s}=(s_1,\ldots,s_k)\in(0,T)^k$ and $\underu\in\mathcal{W}$
\begin{align*}
    &\Q^{(\underk')}_{\psi,1-\rho,T}\left(\underline{\bm{S}}\in\mathrm{d}\underline{s}',\;\Spines_T=\underu',\; \bm{\xi}_i(s_q)=u_q\;\forall\;i\in[k'+\kstar]\; \forall\;q\in A_{k-k'+i}\right)\prod_{i=1}^{k-k'}\mathrm{d}s_i \\ & =\frac{p_{\kappa}}{q^{(\underk')}_{\psi,1-\rho}(T)}\left(\prod_{i=k-k'+1}^k\frac{p(T-s_i)}{\kappa p(T-s_i)+1-\kappa}\right)\P_{\kappa}\big(\underline{S}\in\mathrm{d}\underline{s},\;\underline{U}=\underu\big),
\end{align*}
where $\underline{s}'=(s_{k-k'+1},\ldots,s_k)\in(0,T)^{k'}$ and $\underu'=(u_{k-k'+1},\ldots,u_{k+\kstar})\in\mathcal{V}_{\underk'}$.
\end{lemm}
\begin{proof}
Lemma \ref{PQcoincide} yields
\begin{align}\label{EqualQP}
    \Q^{(\underk')}_{\psi,1-\rho,T}\left[\un_{\big\{\underline{\bm{S}}\in\mathrm{d}\underline{s}',\;\Spines(\underline{\bm{S}})\in\mathcal{E}\big\}}\prod_{i=1}^{k'}F_i\Big(\big(N^{\bm{\xi}_i}_s\big)_{s\in[\bm{S}_i,T]}\Big)\right]\prod_{i=1}^{k-k'}\mathrm{d}s_i=\frac{p_{\kappa}}{q^{(\underk')}_{\psi,1-\rho}(T)}\P_{\kappa}\big(\underline{S}\in\mathrm{d}\underline{s},\;\underline{U}=\underu\big),
\end{align}
where for any $g=(g(s))_{s\in[0,T]}\in D^+([0,T])$
\begin{align*}
    F_i(g)=\kappa+(1-\kappa)e^{\theta\int_0^{T-s_i}g(s)\mathrm{d}s}(1-\rho)^{-g_{T-s_i}},
\end{align*}
and
\begin{align*}
    \mathcal{E}=&\{\bm{f}=(f_1,\ldots,f_{k'+\kstar})\in D_{\mathcal{U}}([0,T])^{k'+\kstar};\; f_i(s_q)=u_q\;\forall\;i\in[k'+\kstar]\; \forall\;q\in A_{k-k'+i}\} \\ & \cap\{\bm{f}=(f_1,\ldots,f_{k'+\kstar})\in D_{\mathcal{U}}([0,T])^{k'+\kstar};\; f_i(s_{k-k'+i})=u_{k-k'+i}\;\forall\; i\in[k']\} \\ & \cap\{\bm{f}=(f_1,\ldots,f_{k'+\kstar})\in D_{\mathcal{U}}([0,T])^{k'+\kstar};\; f_i(T)=u_{k-k'+i}\;\forall\; i\in[k'+\kstar]\setminus[k']\}.
\end{align*}
Thanks to Lemma \ref{BranchingMarkovBis}, we have
\begin{align*}
    \Q^{(\underk')}_{\psi,1-\rho,T}\left[\prod_{i=1}^{k'}F_i\Big(\big(N^{\bm{\xi}_i}_s\big)_{s\in[\bm{S}_i,T]}\Big)\Big|\underline{\bm{S}}\in\mathrm{d}\underline{s}',\;\Spines(\underline{\bm{S}})\in\mathcal{E}\right]=\prod_{i=k-k'+1}^k\Q^{(\underline{0})}_{\psi,1-\rho,T}\left[F_i\Big(\big(N_s\big)_{s\in[0,T-s_i]}\Big)\right].
\end{align*}
Noticing that $p_{\psi,1-\rho}(T-s_i)=p(T-s_i)$, we get
\begin{align*}
    \Q^{(\underline{0})}_{\psi,1-\rho,T}\left[F_i\Big(\big(N_s\big)_{s\in[0,T-s_i]}\Big)\right]&=\frac{\E\left[\kappa e^{-\psi\int_0^{T-s_i}N_s\mathrm{d}s}(1-\rho)^{N_{T-s_i}}+1-\kappa\right]}{p_{\psi,1-\rho}(T-s_i)} \\ & =\kappa +\frac{1-\kappa}{p_{\psi,1-\rho}(T-s_i)}=\frac{\kappa p(T-s_i)+1-\kappa}{p(T-s_i)}.
\end{align*}
We have just proved that
\begin{align*}
   &\Q^{(\underk')}_{\psi,1-\rho,T}\left[\un_{\big\{\underline{\bm{S}}\in\mathrm{d}\underline{s}',\;\Spines(\underline{\bm{S}})\in\mathcal{E}\big\}}\prod_{i=1}^{k'}F_i\Big(\big(N^{\bm{\xi}_i}_s\big)_{s\in[\bm{S}_i,T]}\Big)\right] \\ & =\Q^{(\underk')}_{\psi,1-\rho,T}\left(\underline{\bm{S}}\in\mathrm{d}\underline{s}',\;\Spines(\underline{\bm{S}})\in\mathcal{E}\right)\prod_{i=k-k'+1}^k\frac{\kappa p(T-s_i)+1-\kappa}{p(T-s_i)},
\end{align*}
which, together with \eqref{EqualQP}, yields
\begin{align*}
    &\Q^{(\underk')}_{\psi,1-\rho,T}\left(\underline{\bm{S}}\in\mathrm{d}\underline{s}',\;\Spines_T=\underu',\; \bm{\xi}_i(s_q)=u_q\;\forall\;i\in[k'+\kstar]\; \forall\;q\in A_{k-k'+i}\right)\prod_{i=1}^{k-k'}\mathrm{d}s_i \\ & =\Q^{(\underk')}_{\psi,1-\rho,T}\left(\underline{\bm{S}}\in\mathrm{d}\underline{s}',\;\Spines(\underline{\bm{S}})\in\mathcal{E}\right)\prod_{i=1}^{k-k'}\mathrm{d}s_i \\ & =\frac{p_{\kappa}}{q^{(\underk')}_{\psi,1-\rho}(T)}\left(\prod_{i=k-k'+1}^k\frac{p(T-s_i)}{\kappa p(T-s_i)+1-\kappa}\right)\P_{\kappa}\big(\underline{S}\in\mathrm{d}\underline{s},\;\underline{U}=\underu\big),
\end{align*}
and the proof is completed.
\end{proof}

\noindent Note that the left-hand site of the formula in Lemma \ref{PQcoindice} does not depend on $\kappa$. In particular, we deduce from Lemma \ref{PQcoindice} that if $\kappa\in(0,1]$ or $\kappa=0$ and $k=k'$, then $\P_{\kappa}\big(\underline{S}\in\mathrm{d}\underline{s},\;\underline{U}=\underu\big)$ and $\P_1\big(\underline{S}\in\mathrm{d}\underline{s},\;\underline{U}=\underu\big)$ satisfy the following simple equation:
\begin{align}\label{EqPkappa1}
    \P_{\kappa}\big(\underline{S}\in\mathrm{d}\underline{s},\;\underline{U}=\underu\big)=\frac{p_1}{p_{\kappa}}\left(\prod_{i=k-k'+1}^k\Big(\kappa+\frac{1-\kappa}{p(T-s_i)}\Big)\right)\P_1\big(\underline{S}\in\mathrm{d}\underline{s},\;\underline{U}=\underu\big).
\end{align}

We are now ready to prove Theorem \ref{LawSample}.

\begin{proof}[Proof of Theorem \ref{LawSample}]
Let $0=t_0<t_1<\cdots<t_m<t_{m+1}=T$ and $s_1,\ldots,s_k\in(0,T)$. Let $s_i=T$ for any $k+1\leq i\leq k+\kstar$, and assume that for any $1\leq i\leq m$, $s_j\in(t_i,t_{i+1})$ for all $j\in H_i$. One can note that if the condition - for any $k-k'+1\leq l\leq k+\kstar$, 
$s_{\ell}< s_q$ for any $\ell,q\in A_l\cup\{l\}$ such that $\ell< q$ and for any $1\leq \ell\leq k-k'$, $s_{\ell}<t_{d_{K_{\ell}}}$ - then 
$\P_{\kappa}(S_1\in\mathrm{d}s_1,\ldots,S_k\in\mathrm{d}s_k,\; \mathcal{D}\big(m,\underline{\beta}\big),\; \tau_1\in\mathrm{d}t_1,\ldots,\tau_m\in\mathrm{d}t_m)=0$, as it contradict the condition - $\underline{K}=\underk,\;\underline{U}\in\mathcal{W}$ - occurring $\P_{\kappa}$-almost surely. 

Assume that for any $k-k'+1\leq l\leq k+\kstar$, 
$s_{\ell}< s_q$ for any $\ell,q\in A_l\cup\{l\}$ such that $\ell< q$ and for any $1\leq \ell\leq k-k'$, $s_{\ell}<t_{d_{K_{\ell}}}$. We have
\begin{align*}
    &\P_{\kappa}\Big(S_1\in\mathrm{d}s_1,\ldots,S_k\in\mathrm{d}s_k,\; \mathcal{D}\big(m,\underline{\beta}\big),\; \tau_1\in\mathrm{d}t_1,\ldots,\tau_m\in\mathrm{d}t_m\Big) \\ & \sum_{\underu\in\mathcal{W}}\P_{\kappa}\Big(S_1\in\mathrm{d}s_1,\ldots,S_k\in\mathrm{d}s_k,\; \mathcal{D}\big(m,\underline{\beta}\big),\; \tau_1\in\mathrm{d}t_1,\ldots,\tau_m\in\mathrm{d}t_m,\; \underline{U}=\underu\Big),
\end{align*}
which, thanks to Lemma \ref{PQcoindice}, is nothing but
\begin{align*}
    &\frac{q^{(\underk')}_{\psi,1-\rho}(T)}{p_{\kappa}}\sum_{\underu\in\mathcal{W}}\Q^{(\underk')}_{\psi,1-\rho,T}\left(\underline{\bm{S}}\in\mathrm{d}\underline{s}',\;\Spines_T=\underu',\; \bm{\xi}_i(s_q)=u_q\;\forall\;i\in[k'+\kstar]\; \forall\;q\in A_{k-k'+i},\;\mathbfcal{S}\right)\prod_{i=1}^{k-k'}\mathrm{d}s_i \\ & \times\prod_{i=k-k'+1}^k\Big(\kappa+\frac{1-\kappa}{p(T-s_i)}\Big) \\ & =\frac{q^{(\underk')}_{\psi,1-\rho}(T)}{p_{\kappa}}\sum_{\underu\in\mathcal{W}}\Q^{(\underk')}_{\psi,1-\rho,T}\left(\underline{\bm{S}}\in\mathrm{d}\underline{s}',\;\Spines_T=\underu',\; u_{\ell}\in\mathcal{N}_{s_{\ell}}\;\forall\; \ell\in[k-k'],\;\mathbfcal{S}\right)\prod_{i=1}^{k-k'}\mathrm{d}s_i \\ & \times\prod_{i=k-k'+1}^k\Big(\kappa+\frac{1-\kappa}{p(T-s_i)}\Big)
\end{align*}
where $\mathbfcal{S}:=\{\mathbfcal{D}\big(m,\underline{\beta}\big),\; \bm{\tau}_1\in\mathrm{d}t_1,\ldots,\bm{\tau}_m\in\mathrm{d}t_m\}$. Now, for any $\underu\in\mathcal{W}$ and on the event $\{\underline{\bm{S}}\in\mathrm{d}\underline{s}',\;\Spines_T=\underu',\;\mathbfcal{S}\}$, we have that $u_{\ell}$ is an ancestor of $u_i$ for all $i\in K_{\ell}$, where we recall the definition of $K_{\ell}$ in \eqref{DefKj}. Moreover, $s_{\ell}<t_{d_{K_{\ell}}}$. In particular, we have
\begin{align*}
    u_{\ell}\leq u_i\;\forall\;i\in K_{\ell}\;\;\textrm{ if and only if}\;\; u_i\leq u_{q_{\ell}},
\end{align*}
where $q_{\ell}:=\min K_{\ell}$, and this holds for any $\ell\in[k-k']$. From this, we deduce that
\begin{align*}
    \sum_{\underu\in\mathcal{W}}\Q^{(\underk')}_{\psi,1-\rho,T}\left(\underline{\bm{S}}\in\mathrm{d}\underline{s}',\;\Spines_T=\underu',\; u_{\ell}\in\mathcal{N}_{s_{\ell}}\;\forall\; \ell\in[k-k'],\;\mathbfcal{S}\right)&=\sum_{\underu\in\mathcal{V}_{\underk'}}\Q^{(\underk')}_{\psi,1-\rho,T}\left(\underline{\bm{S}}\in\mathrm{d}\underline{s}',\;\Spines_T=\underu',\;\mathbfcal{S}\right) \\ & = \Q^{(\underk')}_{\psi,1-\rho,T}\left(\underline{\bm{S}}\in\mathrm{d}\underline{s}',\;\mathbfcal{S}\right).
\end{align*}
Using Proposition \ref{ThLawGen1}, we obtain
\begin{align*}
    &\Q^{(\underk')}_{\psi,1-\rho,T}\left(\underline{\bm{S}}\in\mathrm{d}\underline{s}',\;\mathbfcal{S}\right)=\frac{q(T)}{q^{(\underk')}_{\psi,1-\rho}(T)}\prod_{i=1}^m\left(\mathrm{d}t_i\; rG^{(g_i)}\Big(p(T-t_i)\Big)q(T-t_i)^{g_i-1}\prod_{j\in H_i}\mathrm{d}s_j\frac{q(s_j-t_i,T-t_i)}{q(T-t_i)}\right),
\end{align*}
thus giving
\begin{align*}
    &\P_{\kappa}\Big(S_1\in\mathrm{d}s_1,\ldots,S_k\in\mathrm{d}s_k,\; \mathcal{D}\big(m,\underline{\beta}\big),\; \tau_1\in\mathrm{d}t_1,\ldots,\tau_m\in\mathrm{d}t_m\Big) \\ & =\frac{q(T)}{p_{\kappa}}\prod_{i=1}^m\left(\mathrm{d}t_i\; rG^{(g_i)}\Big(p(T-t_i)\Big)q(T-t_i)^{g_i-1}\prod_{j\in H_i}\mathrm{d}s_j\frac{q(s_j-t_i,T-t_i)}{q(T-t_i)}\right)\prod_{i=1}^{k-k'}\mathrm{d}s_i \\ & \times\prod_{i=k-k'+1}^k\Big(\kappa+\frac{1-\kappa}{p(T-s_i)}\Big).
\end{align*}
We conclude the proof by recalling that $\underline{H}=(H_1,\ldots,H_m)$ forms a partition of $[k]\setminus[k-k']$, thus giving in particular
\begin{align*}
    \prod_{i=k-k'+1}^k\Big(\kappa+\frac{1-\kappa}{p(T-s_i)}\Big)=\prod_{i=1}^m\;\prod_{j\in H_i}\Big(\kappa+\frac{1-\kappa}{p(T-s_j)}\Big).
\end{align*}
\end{proof}

For Corollary \ref{MeasSample}, one can see it is an immediate consequence of Theorem \ref{LawSample} and equation \eqref{DefPkappaE1}, while Corollary \ref{MeasSampleCondi} follows from Corollary \ref{MeasSample}, together with the fact that $\P(\mathcal{S})=1-p(T)$.

\vspace{0.5cm}

\begin{merci}
The authors gratefully acknowledge support from the New Zealand Aotearoa Royal Society Te Apārangi Marsden Fund (22-UOA-052). This work was carried out during A.K.’s Research Fellowship at the University of Auckland, which was fully supported by this grant. This research was initiated while JCP was visiting the University of Auckland, whose hospitality he gratefully acknowledges. Part of this work was carried out during a sabbatical visit by JCP to the University of Warwick, supported by the EPSRC Programme Grant EP/W026899/2 (MaThRad). JCP also gratefully acknowledges the support of SECIHTI, Mexico, through grant CF-2023-I-2566.
\end{merci}

\textbf{AI Disclosure.} The authors declare that generative artificial intelligence tools were not used in the development of the mathematical arguments, proofs, results, or scientific conclusions presented in this work. Such tools were used solely for limited language editing and stylistic refinement of the manuscript.

\bibliographystyle{alpha}
\bibliography{BiblioSampling}

@article{StadlerEtal2013,
author = {Tanja Stadler  and Denise Kühnert  and Sebastian Bonhoeffer  and Alexei J. Drummond },
title = {Birth–death skyline plot reveals temporal changes of epidemic spread in HIV and hepatitis C virus (HCV)},
journal = {Proceedings of the National Academy of Sciences},
volume = {110},
number = {1},
pages = {228-233},
year = {2013},
doi = {10.1073/pnas.1207965110},
URL = {https://www.pnas.org/doi/abs/10.1073/pnas.1207965110},
eprint = {https://www.pnas.org/doi/pdf/10.1073/pnas.1207965110}}

@article{StadlerEtal2011,
author = {Stadler, Tanja and Kouyos, Roger and von Wyl, Viktor and Yerly, Sabine and Böni, Jürg and Bürgisser, Philippe and Klimkait, Thomas and Joos, Beda and Rieder, Philip and Xie, Dong and Günthard, Huldrych F. and Drummond, Alexei J. and Bonhoeffer, Sebastian and the Swiss HIV Cohort Study},
title = {Estimating the Basic Reproductive Number from Viral Sequence Data},
journal = {Molecular Biology and Evolution},
volume = {29},
number = {1},
pages = {347-357},
year = {2011},
month = {09}}

@article{Stadler2010,
title = {Sampling-through-time in birth–death trees},
journal = {Journal of Theoretical Biology},
volume = {267},
number = {3},
pages = {396-404},
year = {2010},
issn = {0022-5193},
doi = {https://doi.org/10.1016/j.jtbi.2010.09.010},
url = {https://www.sciencedirect.com/science/article/pii/S0022519310004765},
author = {Tanja Stadler}}

@article{HarrisJohnstonRoberts1,
author = {Harris, Simon C. and Johnston, Samuel and Roberts, Matthew},
year = {2020},
month = {03},
pages = {},
title = {The coalescent structure of continuous-time {G}alton-{W}atson trees},
volume = {30},
journal = {Annals of Applied Probability},
doi = {10.1214/19-AAP1532}
}

@article{Johnston1,
author = {Johnston, Samuel},
year = {2019},
month = {01},
pages = {},
title = {The genealogy of {G}alton-{W}atson trees},
volume = {24},
journal = {Electronic Journal of Probability},
doi = {10.1214/19-EJP355}
}

@article{HarrisJohnstonPardo,
author = {Simon C. Harris and Samuel G. G. Johnston and Juan Carlos Pardo},
title = {{Universality classes for the coalescent structure of heavy-tailed Galton–Watson trees}},
volume = {52},
journal = {The Annals of Probability},
number = {2},
publisher = {Institute of Mathematical Statistics},
pages = {387 -- 433},
year = {2024},
doi = {10.1214/23-AOP1664},
URL = {https://doi.org/10.1214/23-AOP1664}
}

@article{MultiTypeGWSampling,
    author = {Osvaldo Angtuncio Hernández and Simon C. Harris and Juan Carlos Pardo},
    title = {{The coalescent structure of multitype continuous-time Bienaymé-Galton-Watson trees}},
    journal = {preprint},
    year = {2026}
}

@article{SamplingMultiFixed,
    author = {Simon C. Harris and Sandra Palau and Juan Carlos Pardo},
    title = {{Sampling at multiple fixed times in Galton-Watson trees}},
    year = {2026+}
}

@article{CoaVaryingEnv,
author = {Simon C. Harris and Sandra Palau and Juan Carlos Pardo},
title = {{The coalescent structure of Galton–Watson trees in varying environments}},
volume = {34},
journal = {The Annals of Applied Probability},
number = {6},
publisher = {Institute of Mathematical Statistics},
pages = {5388 -- 5425},
year = {2024},
doi = {10.1214/24-AAP2094},
URL = {https://doi.org/10.1214/24-AAP2094}
}

@article{CoaSmallGenAK,
author = {Alexis Kagan},
title = {{Coalescence in small generations for the diffusive randomly biased walk on Galton-Watson trees}},
volume = {30},
journal = {Electronic Journal of Probability},
number = {none},
publisher = {Institute of Mathematical Statistics and Bernoulli Society},
pages = {1 -- 50},
year = {2025},
doi = {10.1214/25-EJP1318},
URL = {https://doi.org/10.1214/25-EJP1318}
}

@article{CoaCriticalGenAK,
author = {Alexis Kagan},
title = {{Genealogy in critical generations of a diffusive random walk in random environment on trees}},
journal = {Preprint},
year={2024}
}

@article{Athreya_SUPER_CT,
author = {Athreya, K.B.},
year = {2012},
month = {11},
pages = {3757–3766},
title = {Coalescence in the recent past in rapidly growing populations},
volume = {122},
journal = {Stochastic Processes and their Applications},
doi = {10.1016/j.spa.2012.06.015}
}

@article{Athreya_SUB_CT,
author = {Athreya, K.},
year = {2012},
month = {09},
pages = {},
title = {Coalescence in Critical and Subcritical {G}alton-{W}atson Branching Processes},
volume = {49},
journal = {Journal of Applied Probability},
doi = {10.1239/jap/1346955322}
}

@article{LambertBernoulli,
title = {The coalescent of a sample from a binary branching process},
journal = {Theoretical Population Biology},
volume = {122},
pages = {30-35},
year = {2018},
note = {Paul Joyce},
issn = {0040-5809},
doi = {https://doi.org/10.1016/j.tpb.2018.04.005},
url = {https://www.sciencedirect.com/science/article/pii/S0040580918300753},
author = {Amaury Lambert},
}

@article{LambertStadlerBernoulli,
title = {Birth–death models and coalescent point processes: The shape and probability of reconstructed phylogenies},
journal = {Theoretical Population Biology},
volume = {90},
pages = {113-128},
year = {2013},
issn = {0040-5809},
doi = {https://doi.org/10.1016/j.tpb.2013.10.002},
url = {https://www.sciencedirect.com/science/article/pii/S0040580913001056},
author = {Amaury Lambert and Tanja Stadler}
}

@article{SampleLimit,
    author = {Simon. C Harris and Alexis Kagan and Juan Carlos Pardo},
    title = {Scaling limit of the $(\psi,\rho)$-sample in {G}alton-{W}atson trees},
    journal = {Work in progress},
    year = {2026+}
}

@article{YaglomLimit,
    author = {Simon. C Harris and Alexis Kagan and Juan Carlos Pardo},
    title = {Yaglom-type limit theorems for branching processes and their total progeny},
    journal = {Work in progress},
    year = {2026+}
}

@article{SubSamplingBD1,
    doi = {10.1371/journal.pcbi.1003919},
    author = {Gavryushkina, Alexandra AND Welch, David AND Stadler, Tanja AND Drummond, Alexei J.},
    journal = {PLOS Computational Biology},
    publisher = {Public Library of Science},
    title = {Bayesian Inference of Sampled Ancestor Trees for Epidemiology and Fossil Calibration},
    year = {2014},
    month = {12},
    volume = {10},
    url = {https://doi.org/10.1371/journal.pcbi.1003919},
    pages = {1-15},
    number = {12},
}

@article{StoppingLinesPaper,
author = {Brigitte Chauvin},
title = {{Product Martingales and Stopping Lines for Branching Brownian Motion}},
volume = {19},
journal = {The Annals of Probability},
number = {3},
publisher = {Institute of Mathematical Statistics},
pages = {1195 -- 1205},
year = {1991},
doi = {10.1214/aop/1176990340},
URL = {https://doi.org/10.1214/aop/1176990340}
}

\vspace{1cm}

\noindent Department of Statistics, University of Auckland, Auckland, New Zealand \\
\textit{Email address}: \href{mailto:simon.harris@auckland.ac.nz}{simon.harris@auckland.ac.nz}

\vspace{0.3cm}

\noindent Department of Statistics, University of Auckland, Auckland, New Zealand \\
\textit{Email address}: \href{mailto:alexis.kagan.maths@gmail.com}{alexis.kagan.maths@gmail.com}

\vspace{0.3cm}

\noindent Centro de Investigación en Matemáticas (CIMAT), Guanajuato, Mexico \\
\textit{Email address}: \href{mailto:jcpardo@cimat.mx}{jcpardo@cimat.mx}

\end{document}